\documentclass[10pt]{amsart}

\usepackage{etoolbox}
\patchcmd{\section}{\scshape}{}{}{}

\usepackage[margin=1.5in]{geometry}
\usepackage{amsmath}
\usepackage{amssymb}
\usepackage{amsfonts}
\usepackage{amsthm}
\usepackage{mathtools}
\usepackage{mathrsfs}
\allowdisplaybreaks[1]
\usepackage{enumitem}
\usepackage{tikz}

\usepackage[pagebackref=true,colorlinks=true,linkcolor=blue,citecolor=blue,urlcolor=blue]{hyperref}
\usepackage[noabbrev]{cleveref}

\usepackage{aliascnt}
\theoremstyle{plain}
\newtheorem{theorem}{Theorem}[section]
\newaliascnt{lemma}{theorem}
\newtheorem{lemma}[lemma]{Lemma}
\aliascntresetthe{lemma}
\newaliascnt{proposition}{theorem}
\newtheorem{proposition}[proposition]{Proposition}
\aliascntresetthe{proposition}
\newaliascnt{corollary}{theorem}
\newtheorem{corollary}[corollary]{Corollary}
\aliascntresetthe{corollary}
\theoremstyle{definition}
\newaliascnt{definition}{theorem}
\newtheorem{definition}[definition]{Definition}
\aliascntresetthe{definition}
\newaliascnt{example}{theorem}
\newtheorem{example}[example]{Example}
\aliascntresetthe{example}
\theoremstyle{remark}
\newaliascnt{remark}{theorem}
\newtheorem{remark}[remark]{Remark}
\aliascntresetthe{remark}

\numberwithin{equation}{section}

\newcommand{\Area}{\mathscr A}                 
\newcommand{\Wn}{\mathcal W}                   
\newcommand{\Htot}{\widetilde{\mathscr H}}      
\newcommand{\Hc}{\mathscr H_c}                 
\newcommand{\hull}{\operatorname{conv}}
\newcommand{\sgn}{\operatorname{sgn}}
\newcommand{\Gs}{\ensuremath{(\mathrm G^\sharp)}}

\makeatletter
\renewcommand{\paragraph}{\@startsection{paragraph}{4}{0pt}{\medskipamount}{-0.5em}{\bfseries}}
\makeatother

\title[Minkowski inequality for surfaces]{Minkowski inequality for surfaces}
\author[Junfang Li]{Junfang Li}
\address{Department of Mathematics, University of Alabama at Birmingham, Birmingham, AL 35294, USA}
\email{jfli@uab.edu}
\author[Xiaolong Li]{Xiaolong Li}
\address{Department of Mathematics and Statistics, Auburn University, Auburn, AL, 36849, USA}
\email{xil0005@auburn.edu}
\thanks{The second author was partially supported by NSF-DMS \#2553660 and a start-up grant at Auburn University.}
\date{}

\begin{document}

\begin{abstract}
We prove that every smooth closed embedded surface $\Sigma\subset\mathbb R^3$, of arbitrary genus and possibly disconnected, satisfies
$\bigl(\int_\Sigma|H|\,dA\bigr)^2-16\pi|\Sigma|\ge\bigl(\int_\Sigma H^-\,dA\bigr)^2$, where $H$ is the mean curvature, computed with each component oriented by the outward normal of the domain it bounds, and $H^-$ is its negative part. In particular $\bigl(\int_\Sigma|H|\,dA\bigr)^2\ge16\pi|\Sigma|$, with equality only for round spheres.
The inequality $\int_\Sigma|H|\,dA\ge\sqrt{16\pi|\Sigma|}$ was proved by Dalphin, Henrot, Masnou and Takahashi for axisymmetric surfaces of genus zero and left open in general; here it holds for all smooth embedded surfaces, and, without the equality case, for $C^{1,1}$ surfaces.
As corollaries we obtain Minkowski's inequality $\bigl(\int_\Sigma H\,dA\bigr)^2\ge16\pi|\Sigma|$ for all surfaces with $H\ge0$, a long-standing open question, and in particular for mean-convex spheres, which is treated by an elementary argument in a companion paper.
We work on the sphere of normal directions with the operator $\Delta+2$. The signed support function sums the support function over the preimages of the Gauss map with the sign of the Gauss curvature; in general we replace it by a component function $W$, built from the number of connected components of the height superlevel sets of the enclosed domain, which for generic connected surfaces satisfies $LW\le\nu_\#(H^+dA)$. A spherical obstacle problem, Hilbert's spectral inequality, a circumradius bound and an exact deficit identity complete the argument.
We give an application to Penrose-type inequalities.
\end{abstract}


\maketitle

\section{Introduction}\label{sec:introduction}

Minkowski's inequality is a sharp lower bound for the total mean curvature of a surface in terms of its area. Let $\Omega\subset\mathbb R^3$ be a bounded domain with smooth boundary $\Sigma=\partial\Omega$ and outward unit normal $\nu$, and let $H=\kappa_1+\kappa_2$ be the mean curvature, the sum of the principal curvatures (so $H=2$ on the unit sphere). Write
\[
 |\Sigma|:=\text{area of }\Sigma,\qquad \mathscr H:=\int_\Sigma H\,dA .
\]
Minkowski~\cite{Minkowski1903} proved that for every convex body
\begin{equation}\label{eq:mink}
 \mathscr H^2\ \ge\ 16\pi\,|\Sigma| ,
\end{equation}
with equality only for round spheres; in terms of $H_m=\frac12H$ it reads $(\int_\Sigma H_m\,dA)^2\ge4\pi|\Sigma|$. Both sides scale like length squared, so~\eqref{eq:mink} is scale invariant, and it fails for some non-convex surfaces. The question behind this paper is which curvature condition on $\Sigma$ can replace convexity, and what remains of~\eqref{eq:mink} when no condition is imposed.

For convex surfaces~\eqref{eq:mink} belongs to the theory of mixed volumes developed by Minkowski, Alexandrov and Fenchel; see~\cite{Schneider2014,BonnesenFenchel1934,BuragoZalgaller1988}. The quantities in~\eqref{eq:mink} are the coefficients of the Steiner formula. If $C$ is a convex body with smooth boundary, $B$ is the unit ball and $t\ge0$, then
\[
 |C+tB|=|C|+|\partial C|\,t+\frac12\Bigl(\int_{\partial C}H\,dA\Bigr)t^2+\frac{4\pi}3\,t^3 ,
\]
and~\eqref{eq:mink} is the relation $\bigl(\tfrac12\int_{\partial C}H\,dA\bigr)^2\ge3\cdot\tfrac{4\pi}3\,|\partial C|$ between the coefficients of $t$, $t^2$ and $t^3$. It is the case $W_2^2\ge W_1W_3$ of the Alexandrov--Fenchel inequalities for quermassintegrals (\cite[\S7.4, (7.66)]{Schneider2014}, with the equality case in~\cite[\S7.6]{Schneider2014}). A second proof combines Minkowski's integral formula $2|\Sigma|=\int_\Sigma\langle x,\nu\rangle H\,dA$ with Hilbert's spectral argument on the sphere of directions~\cite{ShenfeldVanHandel,BonnesenFenchel1934,LL-sph}; since $\int_{\partial K}H\,dA=4\pi w(K)$ for a convex body $K$ of mean width $w(K)$, it can also be read as an inequality between area and mean width. Both arguments use convexity in an essential way, the first through the Steiner formula and the second through the support function of the body.

Extensions of the Alexandrov--Fenchel inequalities to non-convex domains under curvature positivity assumptions are surveyed in~\cite[\S7.4]{Schneider2014}; see also~\cite{GuanLi2009,Li2026,GuanMaTrudingerZhu2010,ChangWang2011,ChangWang2013}. Some curvature condition is necessary, since~\eqref{eq:mink} is false for general surfaces.
Dalphin, Henrot, Masnou and Takahashi~\cite[Theorem~1.2]{DHMT} showed that, under an area constraint, $\int_\Sigma H\,dA$ is unbounded below on the class of compact simply connected $C^{1,1}$ surfaces. Glaudo~\cite[Appendix~A]{Glaudo} showed that already $C^1$-small perturbations of the round sphere can have $\int H<0$, and Chodosh, Eichmair and Koerber~\cite[Theorem~3]{ChodoshEichmairKoerber2023} constructed smooth axially symmetric surfaces, converging to the round sphere in $W^{2,p}\cap C^1$ for every $p<\infty$ (hence radial graphs), for which~\eqref{eq:mink} fails. All these surfaces have regions with $H<0$.

Near the round sphere, positive results hold if the integral is taken over the positive part $H^+=\max(H,0)$ or if the trace-free second fundamental form is small. Glaudo~\cite{Glaudo} proves the sharp inequality with $H^+$ in place of $H$ for axially symmetric $C^1$-small perturbations of a ball, and an almost sharp one, with arbitrarily small loss in the constant, without symmetry. Kuwert and Scheuer~\cite{KuwertScheuer2019} prove, for immersed surfaces whose trace-free second fundamental form has small $L^2$ energy, stability bounds for the enclosed volume and the total mean curvature with an error controlled by that energy. These results concern surfaces close to a round sphere; they do not apply to a general mean-convex surface, such as a thin torus.

One natural condition is \emph{mean convexity}, $H>0$ (or $H\ge0$). It is the condition under which the integral formula still works: if $H\ge0$, then $2|\Sigma|\le\int_\Sigma u_c(\nu)H\,dA$,
with $u_c$ the support function of the convex hull, with equality if $\Sigma$ is convex. Replacing convexity by $H>0$ nevertheless changes the problem. Taking the convex hull changes the boundary and may discard part of $\Sigma$, so an inequality for the hull does not by itself control $|\Sigma|$, and saddle points and handles of $\Sigma$ have to be accounted for. Whether~\eqref{eq:mink} holds for all mean-convex surfaces has been asked repeatedly, informally since Trudinger's paper~\cite{Trudinger1994}.
Guan posed it as an open problem~\cite{GuanSciLag}, listed it again as open in a recent survey~\cite{GuanSantalo2026} (the case $n=2$ of Problem~1 there), and his lecture notes describe the extension of the Alexandrov--Fenchel inequalities beyond convex bodies as largely unsettled and ask whether the inequality holds without star-shapedness~\cite{Guan2014}.
The argument proposed in~\cite{Trudinger1994} for non-convex domains is incomplete, as observed in~\cite{GuanLi2009} and~\cite[Remark~(4) after Corollary~4.5]{GuanMaTrudingerZhu2010};
the general mean-convex case was recorded as open in the literature on Penrose-type inequalities~\cite{MarsSoria2012} and recently in~\cite{Hong2026}, and it is Conjecture~9 of~\cite{ChodoshEichmairKoerber2023}, stated for $H\ge0$.

\subsection*{Known cases and related results}
\emph{Star-shaped surfaces.} If $\Sigma$ is a radial graph, $x=\rho(\omega)\omega$ with $\rho>0$ smooth, one can expand it by a flow whose speed is the reciprocal of a curvature function and compare it with a sphere. Gerhardt~\cite{Gerhardt1990} and Urbas~\cite{Urbas1990} proved that such flows exist for all time and become round after rescaling, and Guan and the first author~\cite{GuanLi2009} used them to prove the quermassintegral inequalities, in particular~\eqref{eq:mink}, for mean-convex star-shaped domains. The first author~\cite{Li2026} recently extended this to spiral-star-shaped domains. Mean curvature alone does not give the star-shapedness that the smooth flow requires. By this result the examples of Chodosh, Eichmair and Koerber cannot have $H>0$ everywhere.

\emph{Outward-minimizing surfaces.} A domain is outward-minimizing if no domain containing it has smaller boundary area. The weak inverse mean curvature flow of Huisken and Ilmanen~\cite{HuiskenIlmanen2001}, which continues the flow past the singularities of the smooth one by letting the evolving set jump, gives~\eqref{eq:mink} for outward-minimizing mean-convex surfaces by an argument of Huisken (see~\cite[Theorem~6]{GuanLi2009} and~\cite{HuiskenIAS2009}); a published proof, for mean-convex outer-minimizing domains that may be disconnected, is~\cite[Theorem~2(b)]{FreireSchwartz2014}. Agostiniani, Fogagnolo and Mazzieri~\cite{AFM2022} gave an approach through nonlinear potential theory and proved $\int_\Sigma|H|\,dA\ge\sqrt{16\pi|\partial\Omega^*|}$ for every smooth bounded open set, where $\Omega^*$ is the strictly outward-minimizing hull (see~\cite{FogagnoloMazzieri2022} for the hull). The inequality integrates $|H|$ over the original boundary, but uses the area of the hull; for an outward-minimizing mean-convex domain it is~\eqref{eq:mink}. Here the original area has to be retained even when outward minimization is absent.

\emph{Symmetric surfaces.} Dalphin, Henrot, Masnou and Takahashi proved~\eqref{eq:mink} for axially symmetric genus-zero surfaces whose sections orthogonal to the axis are connected~\cite[Theorem~1.1]{DHMT}, and their inequality for $|H|$~\cite[Theorem~1.3]{DHMT} gives it for all axially symmetric genus-zero surfaces with $H\ge0$ (see~\cite[Remark~10]{ChodoshEichmairKoerber2023}). The meridians of these surfaces meet the axis at both ends, so circular tori are not included.

\emph{Mean-convex spheres.} For smooth embedded spheres with $H>0$ the companion paper~\cite[Theorem~1.1]{LL-sph} proves~\eqref{eq:mink}, with equality only for round spheres, through the signed support function (\Cref{subsec:spheres}). This is also a special case of \Cref{cor:intro-meanconvex}.

\emph{Non-sharp bounds.} The first three kinds of hypothesis describe a geometry (star-shapedness, outward minimization, symmetry) that a general mean-convex surface need not have, and the fourth is topological. Without any such hypothesis only non-sharp constants were known. Michael and Simon~\cite{MichaelSimon1973} showed $\int_\Sigma|H_m|\,dA\ge c_0\sqrt{|\Sigma|}$ for closed surfaces in $\mathbb R^3$ with $c_0=\sqrt{4\pi}/64$, and Topping~\cite{Topping2008} improved this to $c_0=\tfrac12\sqrt{2\pi}$ (for the normalization see~\cite{DHMT}). Castillon~\cite{Castillon2010} reproved the Michael--Simon inequality by optimal transport (see also~\cite{ChangWang2011}), which gives~\eqref{eq:mink} with a non-sharp constant for embedded surfaces. Brendle's sharp Michael--Simon--Sobolev inequality~\cite{Brendle2021}, applied to the constant function, gives $\int_\Sigma|H|\,dA\ge2\sqrt{\pi|\Sigma|}$ (see~\cite[Theorem~8]{ChodoshEichmairKoerber2023}); for $H>0$ the target~\eqref{eq:mink} is $\mathscr H\ge4\sqrt{\pi|\Sigma|}$, so this is half the sharp constant. For convex bodies, stability and extremals of~\eqref{eq:mink} and its higher-dimensional analogues were studied in~\cite{Kwong2021,ShenfeldVanHandel}.

\medskip
For a collapsing null shell, Penrose's heuristic argument reduces the question of cosmic censorship to an inequality for a spacelike cross-section of Minkowski spacetime, which in a time slice is~\eqref{eq:mink}.
Gibbons~\cite{Gibbons1997} proposed to reduce the general case to the Minkowski inequality for mean-convex surfaces, by projecting the cross-section to a slice and invoking~\cite{Trudinger1994}. Wan and Wang~\cite{WanWang2026} proved the inequality for cross-sections with nonnegative past null second fundamental form. Our result is the Euclidean statement, not the spacetime one; see \Cref{subsec:graphs}.

\medskip
We now state the main theorems of this paper.  
Each component of $\Sigma$ is oriented by the outward normal of its interior domain, $H^\pm=\max(\pm H,0)$, and $\Sigma$ may have several components, nested or not.

\begin{theorem}[Minkowski's inequality with absolute mean curvature; \Cref{thm:main}]\label{thm:intro-main}
For every smooth closed embedded surface $\Sigma\subset\mathbb R^3$,
\begin{equation}\label{eq:abs-deficit}
 \Bigl(\int_\Sigma|H|\,dA\Bigr)^2-16\pi|\Sigma|\ \ge\ \Bigl(\int_\Sigma H^-\,dA\Bigr)^2 \qquad\text{(inequality with deficit)}.
\end{equation}
In particular
\begin{equation}\label{eq:abs-nodeficit}
 \Bigl(\int_\Sigma|H|\,dA\Bigr)^2\ \ge\ 16\pi|\Sigma| \qquad\text{(inequality without deficit)},
\end{equation}
with equality if and only if $\Sigma$ is a round sphere.
\end{theorem}

The genus of $\Sigma$ is arbitrary, $\Sigma$ may have several components, nested or not, and no sign, convexity, star-shapedness or outward-minimizing condition is assumed. \Cref{thm:intro-main} proves the inequality $\int|H|\ge\sqrt{16\pi|\Sigma|}$ (in the normalization $H_D=H/2$ of Dalphin, Henrot, Masnou and Takahashi~\cite{DHMT}, $\int|H_D|\ge\sqrt{4\pi|\Sigma|}$), with equality only for spheres. For compact simply connected $C^{1,1}$ surfaces it is listed as open in~\cite[Table~1]{DHMT}; \Cref{thm:intro-main} gives it for smooth embedded surfaces and \Cref{prop:C11} for $C^{1,1}$ surfaces. The integral $\int|H|$ does not depend on any orientation, and has no cancellation between $H^+$ and $H^-$.

The two cases that have attracted the most attention are corollaries. The first is the mean-convex case, the long-standing open problem described above.

\begin{corollary}[Minkowski's inequality for mean-convex surfaces; \Cref{cor:meanconvex}]\label{cor:intro-meanconvex}
Let $\Sigma\subset\mathbb R^3$ be a smooth closed embedded surface with $H\ge0$. Then
\[
 \Bigl(\int_\Sigma H\,dA\Bigr)^2\ \ge\ 16\pi|\Sigma| ,
\]
with equality if and only if $\Sigma$ is a round sphere.
\end{corollary}

Here $H$ may vanish on sets with nonempty interior. In particular Conjecture~9 of~\cite{ChodoshEichmairKoerber2023}, which is the case $n=2$ of Problem~1 in Guan's recent survey~\cite{GuanSantalo2026}, holds for embedded surfaces.
The surface may be disconnected, and each component is oriented by its own interior domain (\Cref{subsec:conventions}); for example, the corollary applies to a spherical shell, which would not be mean convex if $H$ were computed with the normal pointing out of the shell along both boundary spheres (\Cref{ex:shell}).
The second is the case of spheres, for which there is a shorter proof, given in the companion paper~\cite{LL-sph}; that paper also proves the inequality between the two top quermassintegrals for $(n-1)$-convex hypersurfaces diffeomorphic to $\mathbb S^n$~\cite[Theorem~1.2]{LL-sph}. The present paper does not use~\cite{LL-sph}.

\begin{corollary}[Mean-convex spheres; \Cref{cor:spheres}]\label{thm:intro-spheres}
If $\Sigma$ is diffeomorphic to $\mathbb S^2$ and $H>0$, then $\bigl(\int_\Sigma H\,dA\bigr)^2\ge16\pi|\Sigma|$, with equality if and only if $\Sigma$ is a round sphere.
\end{corollary}

\Cref{sec:geometry} contains the mean-convex corollary (\Cref{cor:meanconvex}), which includes Conjecture~9 of~\cite{ChodoshEichmairKoerber2023} and Problem~1 of~\cite{GuanSantalo2026} (for $n=2$) for embedded surfaces, and, as an application, the extension of a graphical Penrose inequality of Lam and Huang--Wu in dimension three to horizons of arbitrary genus and with any number of components (\Cref{subsec:graphs}).

\medskip
Next, we give an overview of the proof and the tools.
The proof works on the sphere of normal directions $\mathbb S^2$ with the operator $L=\Delta_{\mathbb S^2}+2$, and has four parts, each with its own tools.

\medskip
\noindent\textbf{The signed support function and the equation $L\widehat u=\mu$.}
For a convex body the support function $u$ satisfies $Lu=\mu$, where $\mu=\nu_\#(H\,dA)$ is the mean area measure, and Minkowski's formula reads $2|\Sigma|=\int u\,d\mu=2\mathcal E(u)$ with $\mathcal E(u)=\int(u^2-\frac12|Du|^2)$;
Hilbert's inequality $\mathcal E(u)\le\frac1{4\pi}(\int u)^2=\frac1{16\pi}\mathscr H^2$ gives~\eqref{eq:mink}. For a general surface the Gauss map is neither injective nor a local diffeomorphism. The area formula
$\int_\Sigma \phi\,K\,dA=\int_{\mathbb S^2}\sum_{\nu(x)=z}\sgn K(x)\,\phi(x)\,dz$ (for every continuous $\phi$ on $\Sigma$), for the Gauss map, motivates replacing $u$ by the \emph{signed support function}
$\widehat u(z)=\sum_{\nu(x)=z}\sgn K(x)\,\langle x,z\rangle$. A divergence identity for the cofactor of the second fundamental form (\Cref{lem:divergence}), together with the area formula, gives $L\widehat u=\mu$ in the sense of distributions (\Cref{lem:mu-distributional}).
Since $\widehat u$ is not twice differentiable, we develop the potential theory on $\mathbb S^2$ that we need, for measures with linear growth, $\mu(B_r)\le Cr$ (\Cref{sec:potential}). The growth bound follows from the absence of flat points: where $H\ne0$ a principal curvature is bounded away from zero (\Cref{lem:growth}).
The potential theory uses the Green function of the Laplacian, mollifiers adapted to $\mathbb S^2$, and the expansion in spherical harmonics. It yields the mass and energy identities for solutions of $Lw=\eta$ (\Cref{lem:identities}) and Hilbert's spectral inequality with its equality case (\Cref{lem:E-inequality}).

\medskip
\noindent\textbf{Height sweeps and the component function.}
The inequality follows once the competitor lies above the support function $u_c$ of the convex hull of $\overline\Omega$. To compare them we use the height filtration $F_t(z)=\overline\Omega\cap\{\langle x,z\rangle\ge t\}$ and boundary Morse theory (\Cref{sec:sweep}):
for almost every $z$ the points with $\nu=z$ are exactly the critical points at which a cell is attached to $F_t(z)$, a $0$-cell at a \emph{birth} ($K>0$, $H>0$), a $1$-cell at a \emph{saddle} ($K<0$), and a $2$-cell at a \emph{cap} ($K>0$, $H<0$).
In the model case of a mean-convex sphere (\Cref{thm:intro-spheres}) there are no caps, a saddle either merges two components or closes a loop, and a degree count (\Cref{lem:count}) shows that every saddle merges. Then $\widehat u-u_c$ is the integral of $\beta_0(F_t(z))-1\ge0$, so $\widehat u\ge u_c$; together with Minkowski's formula and Hilbert's inequality this proves that corollary, as we show in~\cite{LL-sph}.
For higher genus, or when $H$ changes sign, $\widehat u\ge u_c$ can fail (it fails for every torus of revolution). We therefore count only connected components: the \emph{component function}
\[
 W(z)=T_0+\int_{T_0}^\infty\beta_0\bigl(\overline\Omega\cap\{\langle x,z\rangle\ge t\}\bigr)\,dt
\]
satisfies $W\ge u_c$ by construction and $W=\widehat u$ for mean-convex spheres (\Cref{sec:sweep}).

\medskip
\noindent\textbf{$W$ is a supersolution.}
The price is that $LW$ is no longer an explicit measure. Near a generic direction $W$ is a fixed signed sum of heights of births and merging saddles, on which $L$ acts by $H/K$; caps and loop-closing saddles do not enter, a merging saddle with $H<0$ enters with a favourable sign,
and at folds and at ties of heights the corrections have the right sign. We show $LW\le\mu^+=\nu_\#(H^+dA)$ (\Cref{thm:W}). In \Cref{sec:generic} we classify the critical points of the height function by the singularities of the Gauss map (folds and cusps) and show that, after a small perturbation to a polynomial surface,
the surface satisfies a generic-position hypothesis~\Gs; the saddle feet of the sweep are controlled by a Morse lemma with parameters, and the stability of the cell attachments uses Thom's first isotopy lemma. In \Cref{sec:super} we prove the local structure of $W$ and $LW\le\mu^+$ by the isotopy lemma and a removable-singularity argument; the general case follows by approximation.

\medskip
\noindent\textbf{The obstacle problem and the conclusion.}
The function $W$ is only a one-sided competitor: it lies above $u_c$, but $LW$ is not a nonnegative measure. In \Cref{sec:obstacle} we solve a variational obstacle problem on $\mathbb S^2$, of Lewy--Stampacchia type, with obstacles $u_c\le V\le W$, and obtain $V$ with $0\le\eta_V:=LV\le\widetilde\mu$, where
$\widetilde\mu=\widetilde\nu_\#(|H|\,dA)$ is the push-forward of $|H|\,dA$ by $\widetilde\nu=\sgn(H)\nu$ (the direction of $-\vec H$); it dominates $\mu^+$, and Minkowski's formula becomes the exact identity $2|\Sigma|=\int u_c\,d\widetilde\mu-S_1$ with $S_1\ge0$ (\Cref{lem:area}).
Splitting $\widetilde\mu=\eta_V+(\widetilde\mu-\eta_V)$, we estimate $\int u_c\,d\eta_V$ by the energy identity and Hilbert's inequality, and $\int u_c\,d(\widetilde\mu-\eta_V)$ by the circumradius $R$, using the convex-geometric bound $2\int u_c\,dz\ge4\pi R$ of Linhart and B\"or\"oczky--Hug (\Cref{lem:radius}).
Keeping every discarded term gives an exact deficit identity (\Cref{prop:deficit}) whose terms are nonnegative and contain no constant depending on $\Sigma$; this yields the quantitative form, and after approximation the equality case (\Cref{sec:proof}).

\medskip
The paper is organized as follows. \Cref{sec:setting} fixes conventions. \Cref{sec:potential} develops the potential theory of measures with linear growth on $\mathbb S^2$ and the measures of a surface. \Cref{sec:sweep} studies the height sweep and the component function. \Cref{sec:spheres} introduces the signed support function and the degree count.
\Cref{sec:generic} establishes genericity, and \Cref{sec:super} proves $LW\le\mu^+$. \Cref{sec:obstacle} contains the obstacle problem and the circumradius bound, and \Cref{sec:proof} proves \Cref{thm:intro-main} and \Cref{cor:intro-meanconvex}.
\Cref{sec:geometry} contains the corollaries.

\medskip

\textbf{AI Disclosure.} ChatGPT and Claude were used as auxiliary tools in preparing this manuscript. The authors take full responsibility for all mathematical arguments.

\section{Conventions}\label{sec:setting}

For connected surfaces with $H>0$ the conventions of this section agree with those of~\cite[\S2]{LL-sph}; the conventions for several components and for sign-changing $H$ are new.

\subsection{Surfaces and orientation}\label{subsec:conventions}
Throughout, $\Sigma\subset\mathbb R^3$ is a smooth closed embedded surface with components $\Sigma^1,\dots,\Sigma^N$. Each $\Sigma^j$ bounds a
bounded domain $\Omega_j$, its \emph{interior domain} (Jordan--Brouwer), and on $\Sigma^j$ the unit normal $\nu$ points out of $\Omega_j$. Components may be nested,
and no relation between the domains $\Omega_j$ is assumed. When $\Sigma$ is connected we write $\Omega$ for its interior domain; $\Omega$ is connected.
The second fundamental form is $h=d\nu$ (so $\nu_i=h_i{}^kx_k$ in a local frame $x_i=\partial_ix$), with principal curvatures $\kappa_1\ge\kappa_2$, mean curvature
$H=\kappa_1+\kappa_2$ and Gauss curvature $K=\kappa_1\kappa_2$; a round sphere of radius $r$ has $H=2/r$. We write $H^\pm=\max(\pm H,0)$,
\[
 \Area=|\Sigma|,\qquad \mathscr H=\int_\Sigma H\,dA,\qquad \Htot=\int_\Sigma|H|\,dA .
\]
The function $|H|$ does not depend on the choice of normal; $H$, $H^\pm$ and the quantities built from them always refer to the normal described above.
This differs from the usual convention for domains when $\Sigma$ is disconnected. If $\Sigma=\partial U$ for a bounded open set $U$ lying on one side of $\Sigma$ near each of its points, the usual convention (we call it convention~B) computes $H$ with the normal pointing out of $U$ along all of $\Sigma$.
For a connected surface the two conventions coincide, since then $U=\Omega$.
In general, if $H\ge0$ for the normal pointing out of $U$, then this normal is the one above on every component: a component $\Sigma^j$ with $U$ outside it would have, at a point of $\Sigma^j$ farthest from a point of $\Omega_j$, negative mean curvature for that normal.
Hence $H\ge0$ in convention~B implies $H\ge0$ in ours, but not conversely, so our convention is more permissive. For example, a spherical shell, with two nested spheres, has $H>0$ on both boundary spheres in ours but not in convention~B (\Cref{ex:shell}).
So the results for $H\ge0$ cover both conventions, while the term $\int H^-$ of \Cref{thm:intro-main} refers to the convention above. A point is \emph{flat} if $h=0$ there.

\begin{figure}[ht]
\centering
\begin{tikzpicture}[scale=1.25,>=stealth]
\begin{scope}
 \fill[gray!25] (0,0) circle (1.7);
 \fill[white] (0,0) circle (0.85);
 \draw[thick] (0,0) circle (1.7);
 \draw[thick] (0,0) circle (0.85);
 \foreach \a in {30,150,270}{
   \draw[->,red!70!black,thick] (\a:1.7) -- (\a:2.25);
   \draw[->,red!70!black,thick] (\a:0.85) -- (\a:1.4);}
 \node at (0,1.275) {$U$};
 \node at (0,0) {\small$H=2$};
 \node[anchor=west] at (1.55,1.25) {\small$H=1$};
 \node at (0,-2.65) {\small ours: $\nu$ points out of each $\Omega_j$};
\end{scope}
\begin{scope}[xshift=6.2cm]
 \fill[gray!25] (0,0) circle (1.7);
 \fill[white] (0,0) circle (0.85);
 \draw[thick] (0,0) circle (1.7);
 \draw[thick] (0,0) circle (0.85);
 \foreach \a in {30,150,270}{
   \draw[->,blue!70!black,thick] (\a:1.7) -- (\a:2.25);
   \draw[->,blue!70!black,thick] (\a:0.85) -- (\a:0.5);}
 \node at (0,1.275) {$U$};
 \node[anchor=west] at (1.55,1.25) {\small$H=1$};
 \node at (0,-2.65) {\small usual: $\nu$ points out of $U$};
 \node at (0,0) {\small$H=-2$};
\end{scope}
\end{tikzpicture}
\caption{The spherical shell $U=\{1<|x|<2\}$ (shaded), seen in a section. Left: our convention, $H=2$ on the inner sphere and $H=1$ on the outer one, so $H>0$ everywhere. Right: the normal pointing out of $U$ along all of $\partial U$, which gives $H=-2$ on the inner sphere, so $H\ge0$ fails.}
\label{fig:shell}
\end{figure}
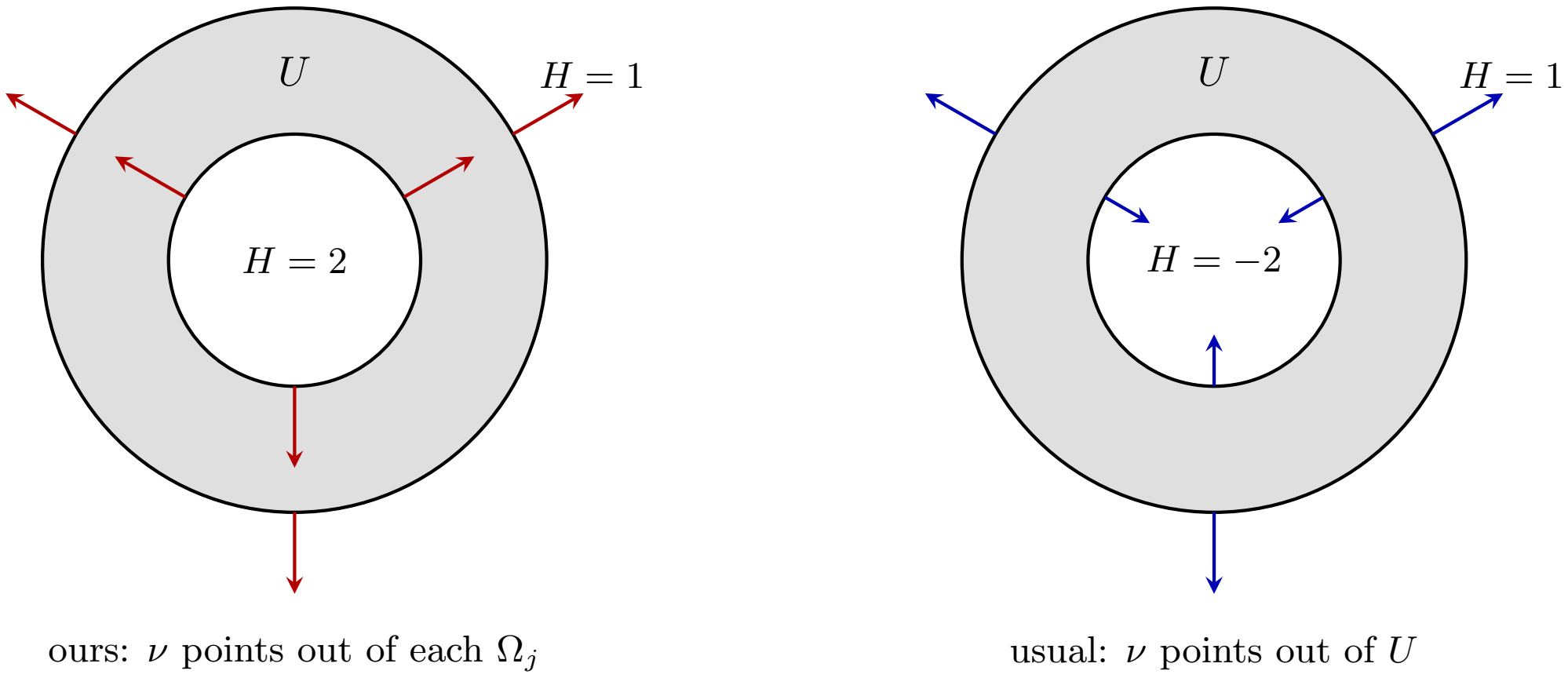

\begin{example}[Spherical shell]\label{ex:shell}
Let $U=\{1<|x|<2\}$ and $\Sigma=\partial U=S_1\cup S_2$, the spheres of radii $1$ and $2$; see \Cref{fig:shell}. Then $|\Sigma|=4\pi+16\pi=20\pi$, and $16\pi|\Sigma|=320\pi^2$.
\emph{Our convention.} The normal points out of the ball bounded by each sphere, so $H=2$ on $S_1$ and $H=1$ on $S_2$. Thus $\int_\Sigma H\,dA=2\cdot4\pi+1\cdot16\pi=24\pi=\Htot$, $H^-=0$, and $(\int_\Sigma H\,dA)^2=576\pi^2\ge320\pi^2$. The shell is mean convex in our convention, so this is an instance of \Cref{cor:intro-meanconvex}.
Here $\Htot^2-16\pi|\Sigma|=256\pi^2\ge0=(\int H^-)^2$, which is~\eqref{eq:abs-deficit} of \Cref{thm:intro-main}; the term $(\int H^-)^2$ on the right vanishes for the shell.
\emph{Convention~B.} The normal points out of $U$, so it points toward the origin on $S_1$ and $H=-2$ there, while $H=1$ on $S_2$. Then $H\ge0$ fails, so \Cref{cor:intro-meanconvex} does not apply to the shell in convention~B, and indeed $\int_\Sigma H\,dA=-8\pi+16\pi=8\pi$ and $(\int_\Sigma H\,dA)^2=64\pi^2<320\pi^2$, so~\eqref{eq:mink} fails for $H$, as it may when $H$ changes sign. The shell is therefore excluded from the mean-convex corollary in convention~B but not in ours, and $\int H^-=8\pi$ in B while $\int H^-=0$ in ours.
The inequality without deficit~\eqref{eq:abs-nodeficit} involves only $|H|$ and holds regardless of the convention: $\Htot=24\pi$ and $576\pi^2\ge320\pi^2$ in both. The inequality with deficit~\eqref{eq:abs-deficit} is proved for our convention, where $H^-$ is the negative part of the mean curvature for the normals above; in convention~B the term $\int H^-$ changes, so~\eqref{eq:abs-deficit} is not claimed there.
For radii $r<R$ the same computation gives $(\int H\,dA)^2-16\pi|\Sigma|=128\pi^2rR>0$ in our convention, and $64\pi^2(R-r)^2-64\pi^2(r^2+R^2)=-128\pi^2rR<0$ in convention~B.
\end{example}

\medskip
\noindent\emph{Notation.} At $x\in\Sigma$ let $z=\nu(x)\in\mathbb S^2$ be the unit normal. The differential $d\nu_x$ of the Gauss map is the shape operator; in a local frame
$x_i=\partial_ix$ with metric $g_{ij}=\langle x_i,x_j\rangle$ we have $\nu_i=\partial_i\nu=h_i{}^kx_k$, where $h_i{}^k$ is the Weingarten tensor, $H=\sum_ih_i{}^i$ and $K=\det h_i{}^j$.
We write $\overline\nabla$ for the derivative of the flat metric of $\mathbb R^3$, $\nabla$ for the covariant derivative of the induced metric of $\Sigma$, and $D$ for the covariant derivative of the standard metric of $\mathbb S^2$; $\Delta$ is the Laplace--Beltrami operator of $\mathbb S^2$ when applied to functions on $\mathbb S^2$. Since $T_x\Sigma=\nu(x)^\perp=T_{\nu(x)}\mathbb S^2$ as subspaces of $\mathbb R^3$, with the same inner product, tangent vectors of $\Sigma$ at $x$ and of $\mathbb S^2$ at $\nu(x)$ are identified.

\subsection{Measures, the operator \texorpdfstring{$L$}{L} and support functions}\label{subsec:measures-def}\label{subsec:support}
\paragraph{Gauss map and measures.}
Let $\alpha(z)=-z$ be the antipodal map of $\mathbb S^2$ and $\nu:\Sigma\to\mathbb S^2$ the Gauss map. Put
\[
 \mu^\pm=\nu_\#\bigl(H^\pm\,dA\bigr),\qquad\mu=\mu^+-\mu^-=\nu_\#(H\,dA),\qquad \widetilde\mu=\widetilde\nu_\#\bigl(|H|\,dA\bigr),
\]
where $\widetilde\nu=\sgn(H)\,\nu$ on $\{H\ne0\}$; $\widetilde\nu$ is the direction of $-\vec H$ and does not depend on the orientation. Since $\widetilde\nu=\nu$ on $\{H>0\}$ and $\widetilde\nu=\alpha\circ\nu$ on $\{H<0\}$,
\[
 \widetilde\mu=\mu^++\alpha_\#\mu^-=\mu+\bigl(\mu^-+\alpha_\#\mu^-\bigr)
\]
(\Cref{lem:F1}): the negative part of $\mu$ is not subtracted but reflected through the origin and added. In particular $\widetilde\mu\ge\mu^+\ge\mu$, and $\widetilde\mu=\mu$ if and only if $H\ge0$. Thus
$\int\psi\,d\mu=\int_\Sigma\psi(\nu)H\,dA$, $\mu(\mathbb S^2)=\mathscr H$ and $\widetilde\mu(\mathbb S^2)=\Htot$.

\paragraph{The operator $L$.}
$\Delta$ is the (nonpositive) Laplace--Beltrami operator of $\mathbb S^2$, $D$ the gradient, $dz$ the area measure, $d$ the geodesic distance, $B_r(\omega)$ the open geodesic ball and $\mathcal H^1$ the one-dimensional Hausdorff measure; $L=\Delta+2$. An equation $Lw=\eta$, or an
inequality $Lw\le\eta$, between a function and a measure is understood in $\mathcal D'(\mathbb S^2)$: $\int w\,L\psi\,dz=\int\psi\,d\eta$ (respectively $\le$) for all smooth
$\psi$ (respectively smooth $\psi\ge0$). Since $L$ is formally self-adjoint this is the distributional meaning. The energy is
$\mathcal E(w)=\int_{\mathbb S^2}\bigl(w^2-\tfrac12|Dw|^2\bigr)dz$. Note $L1=2$, and $L\ell=0$ for linear functions $\ell(z)=\langle a,z\rangle$.

\paragraph{Support functions.}
For a compact set $X\subset\mathbb R^3$, $h_X(z)=\max_{x\in X}\langle x,z\rangle$ is its support function; $|h_X-h_Y|\le d_{\rm Haus}(X,Y)$, and $h_X$ is Lipschitz with
constant $\max_X|x|$. For connected $\Sigma$ let $C=\hull\Sigma$, which equals $\hull\overline\Omega$ since every point of $\overline\Omega$ lies on a segment joining two
points of $\Sigma$, and let $u_c=h_C$. Put
\[
 \Hc=2\int_{\mathbb S^2}u_c\,dz ;
\]
this is $\int_{\partial C}H\,dA$ when $\partial C$ is smooth, and the unit ball has $\Hc=8\pi$. The function $u_c$ is Lipschitz, and
\begin{equation}\label{eq:Luc}
 Lu_c\ge0\qquad\text{in }\mathcal D'(\mathbb S^2):
\end{equation}
the function $x\mapsto|x|\,u_c(x/|x|)$ is the support function of $C$ on $\mathbb R^3$, which is convex, so its Laplacian is nonnegative in $\mathcal D'(\mathbb R^3)$;
in polar coordinates the Laplacian of $|x|f(x/|x|)$ is $|x|^{-1}(Lf)(x/|x|)$, and testing with $\chi(|x|)\psi(x/|x|)$, $\chi,\psi\ge0$, gives~\eqref{eq:Luc}.
A translation $x\mapsto x-a$ changes $u_c$ by $-\langle a,z\rangle$ and leaves $\Hc$ unchanged. Where a normalization is needed (\Cref{sec:proof}) we place the origin at the \emph{circumcenter} of $C$, the
center of the smallest closed ball containing $C$, whose radius $R$ is the circumradius.

\paragraph{Minkowski's formulas.}
For every closed surface and every constant vector $e$,
\begin{equation}\label{eq:minkowski-formulas}
 \int_\Sigma H\langle x,\nu\rangle\,dA=2|\Sigma|,\qquad \int_\Sigma H\,\nu\,dA=0 .
\end{equation}
Indeed $\operatorname{div}_\Sigma x^\top=2-H\langle x,\nu\rangle$ and $\operatorname{div}_\Sigma e^\top=-H\langle e,\nu\rangle$, where ${}^\top$ is the tangential
projection, and the divergence of a tangent field integrates to zero. Since $H\nu=|H|\widetilde\nu$, both identities hold with $(H,\nu)$ replaced by $(|H|,\widetilde\nu)$.

\section{Measures and potential theory on the sphere}\label{sec:potential}

The companion paper~\cite{LL-sph} develops the potential theory of the single measure $\mu=\nu_\#(H\,dA)$ of a mean-convex sphere. In the present paper the same tools are needed for several measures at once: $\mu^\pm$, $\widetilde\mu$, and the measures dominated by them (\Cref{lem:dominated}). We therefore prove the results of \Cref{subsec:linear-growth} directly for an arbitrary measure $\eta$ with linear growth, which is the form in which the later sections use them, so that this paper can be read without the other one. \Cref{lem:dominated} and \Cref{lem:F1} are specific to the present paper.

\subsection{Measures with linear growth}\label{subsec:linear-growth}
Nothing in this subsection refers to a surface. The measures to which it is applied in \Cref{subsec:surface-measures}, the Gauss images of $H^\pm\,dA$ and $|H|\,dA$, are not absolutely continuous, and the solutions of $Lw=\eta$ are not twice differentiable, so we work in the following class.

\smallskip
\noindent\textbf{Standing assumption (M).} \emph{$\eta$ is a finite nonnegative Borel measure on $\mathbb S^2$ with}
\begin{equation}\label{eq:growth}
 \eta(B_r(\omega))\le C_\eta\,r\qquad(\omega\in\mathbb S^2,\ 0<r\le1).
\end{equation}
We write $c_\eta=\eta(\mathbb S^2)/4\pi$.

\smallskip
\paragraph{Conventions and inputs.} The Laplace--Beltrami operator $\Delta$ of $\mathbb S^2$ is taken nonpositive, as in Chavel~\cite{Chavel1984} (Aubin~\cite{Aubin1998} uses the opposite sign). From Aubin we need two facts:
\begin{itemize}
\item[(S)] (Chap.~2, Thm.~2.20) $H^2(\mathbb S^2)\subset C^0(\mathbb S^2)$;
\item[(Reg)] (Chap.~3, Thm.~3.54, in charts) a distribution $\varphi\in\mathcal D'(\mathbb S^2)$ with $L\varphi\in L^2$ lies in $H^2(\mathbb S^2)$.
\end{itemize}
Here $\mathcal D'(\mathbb S^2)$ is the dual of $C^\infty(\mathbb S^2)$. Since $L$ is formally self-adjoint, $Lw=\eta$ in $\mathcal D'$ means $\int w\,L\psi\,dz=\int\psi\,d\eta$ for every $\psi\in C^\infty(\mathbb S^2)$. We write $(f,\phi)=\int f\phi\,dz$ for the $L^2$ product and $\langle\eta,\phi\rangle$ for the pairing of $\eta\in H^{-1}$ with $\phi\in H^1$, which equals $(f,\phi)$ when $\eta=f\in L^2$.

\paragraph{Spectral form of the $H^1$ norm.} Let $0=\lambda_1<\lambda_2<\cdots$ be the distinct eigenvalues of $-\Delta$ and $E_j$ the eigenspaces. By~\cite[Chap.~I, Thm.~1, p.~8]{Chavel1984} the $E_j$ are finite-dimensional, consist of smooth functions, are mutually $L^2$-orthogonal, and span $L^2(\mathbb S^2)$. On $\mathbb S^2$ one has $\lambda_j=\ell(\ell+1)$ with $\ell=j-1$; thus $E_1$ is the space of constants and $E_2$ is spanned by the coordinate functions $z_1,z_2,z_3$ (\cite[Chap.~II, \S4, (14), Prop.~1]{Chavel1984}, \cite[\S\S2.1, 3.3]{AtkinsonHan2012}). Let $f_j$ denote the projection of $f\in L^2$ to $E_j$; then $\|f\|_{L^2}^2=\sum_j\|f_j\|_{L^2}^2$ by Parseval~\cite[(47)--(48), p.~9]{Chavel1984}. If $f$ is smooth, Green's formula~\cite[(37), p.~6]{Chavel1984} shows $(\Delta f)_j=-\lambda_jf_j$, and then $\|Df\|_{L^2}^2=-(f,\Delta f)=\sum_j\lambda_j\|f_j\|_{L^2}^2$ by~\cite[(36)]{Chavel1984}. Consequently
\begin{equation}\label{eq:H1-spectral}
 \|f\|_{H^1}^2=\|Df\|_{L^2}^2+\|f\|_{L^2}^2=\sum_j(\lambda_j+1)\|f_j\|_{L^2}^2 ,
\end{equation}
first for smooth $f$ and then, by density of $C^\infty$ in $H^1$~\cite[Chap.~2, Thm.~2.6]{Aubin1998}, for all $f\in H^1$; moreover $f\in L^2$ belongs to $H^1$ precisely when the series converges.

\paragraph{Mollification.} On $\mathbb S^2$ translation invariance is replaced by rotation invariance: a rotation-invariant kernel commutes with $\Delta$ and therefore preserves every eigenspace. This is what the next lemma uses.

\begin{lemma}[Mollifier]\label{lem:mollifier}
Let $0<\varepsilon<\pi$, let $\psi_0(s)=e^{-1/(1-s)}$ for $s<1$ and $\psi_0(s)=0$ for $s\ge1$ (a $C^\infty$ function on $\mathbb R$), and put
\[
 k_\varepsilon(\omega,\zeta)=c_\varepsilon\,\psi_0\Bigl(\frac{1-\langle\omega,\zeta\rangle}{1-\cos\varepsilon}\Bigr),
\]
where $c_\varepsilon>0$ is the constant for which $\int k_\varepsilon(\omega,\zeta)\,d\zeta=1$; it is independent of $\omega$ by rotation invariance. Then $k_\varepsilon$ is smooth, nonnegative and symmetric, depends only on $d(\omega,\zeta)$, and vanishes for $d(\omega,\zeta)\ge\varepsilon$. For a function $f$ and a finite nonnegative Borel measure $\eta$ define
\[
 T_\varepsilon f(\omega)=\int k_\varepsilon(\omega,\zeta)f(\zeta)\,d\zeta,\qquad T_\varepsilon\eta(\omega)=\int k_\varepsilon(\omega,\zeta)\,d\eta(\zeta),
\]
and let $c_\eta=\eta(\mathbb S^2)/4\pi$. Then:
\begin{enumerate}
\item[(T1)] $T_\varepsilon f$ and $T_\varepsilon\eta$ are smooth; $\|T_\varepsilon f\|_\infty\le\|f\|_\infty$; $T_\varepsilon1=1$; and $T_\varepsilon\eta\ge0$ with $\int_{\mathbb S^2}T_\varepsilon\eta\,dz=\eta(\mathbb S^2)$.
\item[(T2)] $\int(T_\varepsilon f)\,\phi\,dz=\int f\,T_\varepsilon \phi\,dz$ for $f,\phi\in L^1(\mathbb S^2)$, and $\int f\,T_\varepsilon\eta\,dz=\int T_\varepsilon f\,d\eta$ for $f\in L^1(\mathbb S^2)$.
\item[(T3)] $T_\varepsilon\Delta\phi=\Delta T_\varepsilon\phi$ for $\phi\in C^\infty(\mathbb S^2)$. Consequently, if $v\in C^0(\mathbb S^2)$ and $-\Delta v=\eta-c_\eta$ in $\mathcal D'(\mathbb S^2)$, then
 $-\Delta T_\varepsilon v=T_\varepsilon\eta-c_\eta$.
\item[(T4)] $T_\varepsilon f\to f$ uniformly for $f\in C^0(\mathbb S^2)$; $\|T_\varepsilon f\|_{H^1}\le\|f\|_{H^1}$ for $f\in H^1(\mathbb S^2)$; and $T_\varepsilon f\to f$ in $H^1$ for $f\in H^1(\mathbb S^2)$.
\end{enumerate}
\end{lemma}

\begin{proof}
\emph{The kernel.} For $0\le d\le\pi$ we have $1-\cos d<1-\cos\varepsilon$ exactly when $d<\varepsilon$, which gives the support statement. Smoothness holds because $\langle\omega,\zeta\rangle$ is a polynomial in the coordinates and $\psi_0$ is smooth; nonnegativity and symmetry are clear. Symmetry also gives $\int k_\varepsilon(\omega,\zeta)\,d\omega=1$.

\emph{(T1) and (T2).} All derivatives of $k_\varepsilon$ are bounded and $\eta$ is finite, so $T_\varepsilon f$ and $T_\varepsilon\eta$ may be differentiated under the integral sign. The bounds $\|T_\varepsilon f\|_\infty\le\|f\|_\infty$ and $T_\varepsilon1=1$ express that $k_\varepsilon\ge0$ has integral one; $T_\varepsilon\eta\ge0$ because $\eta\ge0$. The identities in (T2) and the mass identity in (T1), $\int T_\varepsilon\eta\,dz=\int\bigl(\int k_\varepsilon(\omega,\zeta)\,d\omega\bigr)d\eta(\zeta)=\eta(\mathbb S^2)$, are Fubini's theorem combined with the symmetry of $k_\varepsilon$; the double integrals converge absolutely, as $k_\varepsilon$ is bounded, $\eta$ is finite and $f,\phi\in L^1$. In the last identity of (T2), $T_\varepsilon f$ is continuous and depends only on the class of $f$, so $\int T_\varepsilon f\,d\eta$ is well defined.

\emph{(T3).} If $\Phi$ is a function of the distance from a point $\zeta$, then away from $\pm\zeta$ one has $\Delta\Phi(d(\cdot,\zeta))=\Phi''+\cot d\,\Phi'$. Applying this to $k_\varepsilon(\cdot,\zeta)$ and using $d(\omega,\zeta)=d(\zeta,\omega)$ we find $\Delta_\omega k_\varepsilon=\Delta_\zeta k_\varepsilon$ for $\omega\ne\pm\zeta$, hence everywhere by continuity. For $\phi\in C^\infty$, Green's formula~\cite[(37), p.~6]{Chavel1984} on the closed surface $\mathbb S^2$ therefore gives
\[
 \Delta T_\varepsilon\phi(\omega)=\int\Delta_\omega k_\varepsilon\,\phi\,d\zeta=\int\Delta_\zeta k_\varepsilon\,\phi\,d\zeta=\int k_\varepsilon\,\Delta\phi\,d\zeta=T_\varepsilon\Delta\phi(\omega).
\]
Now let $v\in C^0$ solve $-\Delta v=\eta-c_\eta$ in $\mathcal D'$ and let $\phi\in C^\infty$. The function $T_\varepsilon\phi$ is smooth, hence an admissible test function, and $\int T_\varepsilon\phi\,dz=\int\phi\,dz$ by (T2) with $f=1$. Using (T2) twice and the commutation just proved,
\[
 \int T_\varepsilon v\,(-\Delta\phi)\,dz=\int v\,(-\Delta T_\varepsilon\phi)\,dz=\int T_\varepsilon\phi\,d\eta-c_\eta\int\phi\,dz=\int\phi\,T_\varepsilon\eta\,dz-c_\eta\int\phi\,dz .
\]
Since $T_\varepsilon v$ is smooth by (T1), this is the pointwise identity $-\Delta T_\varepsilon v=T_\varepsilon\eta-c_\eta$.

\emph{(T4), uniform convergence.} For $f\in C^0$, because $k_\varepsilon$ is a probability kernel supported in $\{d<\varepsilon\}$, $|T_\varepsilon f(\omega)-f(\omega)|\le\sup_{d(\omega,\zeta)<\varepsilon}|f(\zeta)-f(\omega)|$, which tends to $0$ uniformly in $\omega$ since $f$ is uniformly continuous.

\emph{(T4), the $H^1$ statements.} First, $T_\varepsilon$ contracts $L^2$: Cauchy--Schwarz with $\int k_\varepsilon\,d\zeta=1$ gives $|T_\varepsilon f(\omega)|^2\le\int k_\varepsilon(\omega,\zeta)|f(\zeta)|^2\,d\zeta$, and integrating in $\omega$ with $\int k_\varepsilon\,d\omega=1$ yields $\|T_\varepsilon f\|_{L^2}\le\|f\|_{L^2}$. Second, $T_\varepsilon E_j\subset E_j$: for $Y\in E_j$ the function $T_\varepsilon Y$ is smooth and, by (T3), $-\Delta T_\varepsilon Y=T_\varepsilon(-\Delta Y)=\lambda_jT_\varepsilon Y$. Let now $f\in H^1$. Since $T_\varepsilon$ is $L^2$-continuous, $T_\varepsilon f=\sum_jT_\varepsilon f_j$ in $L^2$, and each $T_\varepsilon f_j$ lies in $E_j$; by orthogonality it is the $j$-th component of $T_\varepsilon f$. Applying~\eqref{eq:H1-spectral} to the smooth function $T_\varepsilon f$ and the $L^2$ contraction to each $f_j$,
\[
 \|T_\varepsilon f\|_{H^1}^2=\sum_j(\lambda_j+1)\|T_\varepsilon f_j\|_{L^2}^2\le\sum_j(\lambda_j+1)\|f_j\|_{L^2}^2=\|f\|_{H^1}^2 .
\]
Likewise $T_\varepsilon f-f$ has components $T_\varepsilon f_j-f_j$, so $\|T_\varepsilon f-f\|_{H^1}^2=\sum_j(\lambda_j+1)\|T_\varepsilon f_j-f_j\|_{L^2}^2$. Each term tends to $0$, because $f_j$ is smooth and $T_\varepsilon f_j\to f_j$ uniformly; and each term is at most $4(\lambda_j+1)\|f_j\|_{L^2}^2$, a summable majorant. Dominated convergence for series gives $T_\varepsilon f\to f$ in $H^1$.
\end{proof}

\begin{lemma}[$\eta\in H^{-1}$ and positivity]\label{lem:dual}
Let $\eta$ satisfy \textup{(M)} and let $G_0$ be the Green function of the Laplacian~\cite[Chap.~4, Thm.~4.13]{Aubin1998}. Then
$w_\eta(\omega):=\int G_0(\omega,\zeta)\,d\eta(\zeta)$ belongs to $C^0(\mathbb S^2)\cap H^1(\mathbb S^2)$ and
\[
 -\Delta w_\eta=\eta-c_\eta\qquad\text{in }\mathcal D'(\mathbb S^2).
\]
Consequently $\eta\in H^{-1}(\mathbb S^2)$, and $\langle\eta,\phi\rangle\ge0$ for every $\phi\in H^1$ with $\phi\ge0$ a.e.
\end{lemma}

\begin{proof}
About $G_0$ we use only that it is symmetric, continuous away from the diagonal, bounded by $k(1+|\log d|)$, and reproduces $C^2$ functions: $\varphi=\bar\varphi+\int G_0\,(-\Delta\varphi)\,d\zeta$, with $\bar\varphi=\frac1{4\pi}\int\varphi\,dz$ (the positive Laplacian of~\cite{Aubin1998} is $-\Delta$).

\emph{Continuity.} By Fubini and~\eqref{eq:growth}, for $0<r\le1$,
\[
 \int_{B_r(\omega)}\log\frac1d\,d\eta=\log\frac1r\,\eta(B_r(\omega))+\int_0^r\frac{\eta(B_s(\omega))}{s}\,ds\le C_\eta r\Bigl(1+\log\frac1r\Bigr),
\]
and $G_0$ is bounded off $B_1(\omega)$; hence $\sup_\omega\int|G_0|\,d\eta<\infty$. Fix $\chi\in C^\infty(\mathbb R)$ with $\chi=1$ on $[0,1]$ and $\chi=0$ on $[2,\infty)$, and for $0<r\le\frac12$ write $G_0=G_0\chi(d/r)+G_0\,(1-\chi(d/r))$. The first part contributes at most $Cr(1+\log\frac1r)$ to $w_\eta(\omega)$, uniformly in $\omega$ (here~\eqref{eq:growth} is used on balls of radius $2r\le1$). The second part is bounded and continuous, so it contributes a continuous function of $\omega$ by dominated convergence. Thus $w_\eta$ is a uniform limit of continuous functions as $r\to0$.

\emph{The equation.} For $\varphi\in C^\infty$, Fubini and the symmetry of $G_0$ give $\int w_\eta(-\Delta\varphi)\,dz=\int(\varphi-\bar\varphi)\,d\eta=\int\varphi\,d\eta-c_\eta\int\varphi\,dz$, where $w_\eta$ is well defined by the previous step.

\emph{$H^1$ regularity.} Put $w_\varepsilon=T_\varepsilon w_\eta$. By (T3), $-\Delta w_\varepsilon=T_\varepsilon\eta-c_\eta$, so by (T1), (T2) and $\eta\ge0$,
\[
 \int|Dw_\varepsilon|^2=\int w_\varepsilon\,(T_\varepsilon\eta-c_\eta)\,dz=\int T_\varepsilon w_\varepsilon\,d\eta-c_\eta\int w_\varepsilon\,dz\le2\|w_\eta\|_\infty\,\eta(\mathbb S^2),
\]
and $\|w_\varepsilon\|_{L^2}\le\sqrt{4\pi}\,\|w_\eta\|_\infty$. Hence $(w_\varepsilon)$ is bounded in $H^1$, and since $w_\varepsilon\to w_\eta$ uniformly by (T4), $w_\eta\in H^1$.

\emph{$H^{-1}$ and positivity.} For $\phi\in C^\infty$ the equation says $\int\phi\,d\eta=\int\langle Dw_\eta,D\phi\rangle\,dz+c_\eta\int\phi\,dz$, so $|\int\phi\,d\eta|\le(\|Dw_\eta\|_{L^2}+\sqrt{4\pi}\,c_\eta)\|\phi\|_{H^1}$. By density, $\eta$ extends to a bounded functional on $H^1$. If moreover $\phi\in H^1$ and $\phi\ge0$, then $T_\varepsilon\phi$ is smooth and nonnegative and tends to $\phi$ in $H^1$ by (T4), so $\langle\eta,\phi\rangle=\lim_{\varepsilon\to0}\int T_\varepsilon\phi\,d\eta\ge0$.
\end{proof}

\begin{lemma}[Regularity and integral identities]\label{lem:identities}
Let $\eta$ satisfy \textup{(M)} and let $w\in\mathcal D'(\mathbb S^2)$ satisfy $Lw=\eta$, i.e.\ $\int w\,L\psi\,dz=\int\psi\,d\eta$ for all $\psi\in C^\infty$. Then $w$ has a representative in
$C^0(\mathbb S^2)\cap H^1(\mathbb S^2)$, and
\[
 \eta(\mathbb S^2)=2\int_{\mathbb S^2}w\,dz,\qquad\int_{\mathbb S^2}w\,d\eta=2\mathcal E(w)=2\int w^2\,dz-\int|Dw|^2\,dz .
\]
\end{lemma}

\begin{proof}
\emph{Regularity.} With $w_\eta$ from \Cref{lem:dual}, set $\varphi=w+w_\eta\in\mathcal D'$. Because $\Delta w_\eta=c_\eta-\eta$, we get $L\varphi=\eta+(c_\eta-\eta)+2w_\eta=:f$, and $f=c_\eta+2w_\eta\in C^0\subset L^2$. We show $\varphi\in H^2$ by expanding in eigenfunctions. Testing $L\varphi=f$ against $Y\in E_j$ gives $(2-\lambda_j)(\varphi,Y)=(f,Y)$; hence $\varphi_j=f_j/(2-\lambda_j)$ for $j\ne2$, while $\varphi_2\in E_2$ is smooth. As $|2-\lambda_j|\ge(\lambda_j+1)/7$ for $j\ne2$, we obtain $\sum_j(\lambda_j+1)^2\|\varphi_j\|_{L^2}^2<\infty$. A distribution on $\mathbb S^2$ is the $\mathcal D'$-limit of its eigenfunction expansion (its coefficients grow at most polynomially in $\lambda_j$, whereas the expansion of a test function converges in $C^\infty$), so $\varphi$ is the sum of this series, and the finiteness of the weighted sum means $\varphi\in H^2$. (This is also an instance of (Reg).) By (S), $\varphi\in C^0$. Therefore $w=\varphi-w_\eta\in C^0\cap H^1$.

\emph{Mass identity.} Testing with $\psi\equiv1$ and using $L1=2$ gives $2\int w\,dz=\eta(\mathbb S^2)$.

\emph{Energy identity.} Put $w_\varepsilon=T_\varepsilon w\in C^\infty$. As $w\in H^1$, we have $\int w\,\Delta w_\varepsilon\,dz=-\int\langle Dw,Dw_\varepsilon\rangle\,dz$, so the equation tested with $w_\varepsilon$ reads
\[
 \int w_\varepsilon\,d\eta=-\int\langle Dw,Dw_\varepsilon\rangle\,dz+2\int w\,w_\varepsilon\,dz .
\]
Let $\varepsilon\to0$. By (T4), $w_\varepsilon\to w$ uniformly and in $H^1$; since $\eta$ is finite, the left side tends to $\int w\,d\eta$ and the right side to $2\int w^2\,dz-\int|Dw|^2\,dz=2\mathcal E(w)$.
\end{proof}

\begin{lemma}[Dominated measures]\label{lem:dominated}
Let $\eta_0$ satisfy \textup{(M)} and let $V\in H^1(\mathbb S^2)$ satisfy $0\le LV\le\eta_0$ in $\mathcal D'$. Then $\eta:=LV$ is a finite nonnegative Borel measure with
$\eta\le\eta_0$, so $\eta$ satisfies \textup{(M)}; $V$ has a continuous representative; and
\begin{equation}\label{eq:energyV}
 \int V\,d\eta=2\mathcal E(V).
\end{equation}
\end{lemma}

\begin{proof}
The distributions $\eta=LV$ and $\eta_0-\eta$ are nonnegative, hence finite nonnegative Borel measures by the Riesz representation theorem, and $\int\phi\,d\eta\le\int\phi\,d\eta_0$ for smooth $\phi\ge0$. For $\phi\in C^0$ with $\phi\ge0$, the functions $T_\varepsilon\phi$ are smooth, nonnegative, and converge uniformly to $\phi$ (\Cref{lem:mollifier}); as both measures are finite, the inequality passes to the limit. Next, for an open ball $B$ of radius $r\le1$ take $\phi_n=\min\{1,n\operatorname{dist}(\cdot,\mathbb S^2\setminus B)\}$; then $0\le\phi_n\uparrow\mathbf 1_B$ and monotone convergence gives $\eta(B)\le\eta_0(B)\le C_{\eta_0}r$. So $\eta$ satisfies \textup{(M)}, and \Cref{lem:identities} applied to $w=V$ gives the continuity of $V$ and~\eqref{eq:energyV}.
\end{proof}

This lemma is the form in which the obstacle problem of \Cref{sec:obstacle} is used: $\eta_0$ is a dominating measure such as $\widetilde\mu$, $V$ solves the obstacle problem, and $LV$ is a measure that is not known in advance to be absolutely continuous.

\begin{lemma}[Spectral inequality]\label{lem:E-inequality}
For $V\in H^1(\mathbb S^2)$, with $V_j$ the $L^2$-projection of $V$ to the eigenspace $E_j$,
\[
 \mathcal E(V)=\sum_j\Bigl(1-\frac{\lambda_j}2\Bigr)\|V_j\|^2_{L^2},\qquad\text{and consequently}\qquad
 \mathcal E(V)\le\frac1{4\pi}\Bigl(\int_{\mathbb S^2}V\,dz\Bigr)^2,
\]
with equality if and only if $V=c+\langle a,z\rangle$ for some $c\in\mathbb R$, $a\in\mathbb R^3$.
\end{lemma}

\begin{proof}
The first formula is~\eqref{eq:H1-spectral} together with $\|V\|_{L^2}^2=\sum_j\|V_j\|_{L^2}^2$. Its coefficients are $1$ for $j=1$, $0$ for $j=2$ (since $\lambda_2=2$), and at most $1-\lambda_3/2=-2$ for $j\ge3$ (since $\lambda_3=6$). Hence $\mathcal E(V)\le\|V_1\|_{L^2}^2$, and $V_1$ is the mean value of $V$, so $\|V_1\|_{L^2}^2=\frac1{4\pi}(\int V\,dz)^2$. Equality holds if and only if $V_j=0$ for all $j\ge3$, that is, $V\in E_1\oplus E_2$, the space of functions $c+\langle a,z\rangle$.
\end{proof}

For the unit ball of $\mathbb R^3$, \Cref{lem:E-inequality} is Hilbert's reverse Cauchy--Schwarz inequality for mixed volumes, on which his proof of Minkowski's quadratic inequality rests: the operator $\mathsf A$ of~\cite[Thm.~5.1]{ShenfeldVanHandel} is then $\frac16(\Delta+2)$, with $\mathsf A1=\frac131$ and $\ker\mathsf A$ equal to the linear functions (see~\cite[\S5.1]{ShenfeldVanHandel}). For the round sphere the spectral information is available directly from spherical harmonics, and that is how it is proved above.

\begin{remark}[Convex surfaces]\label{rem:A-convex}
Let $\Sigma$ be strictly convex with support function $u$. Then $\nu$ is a diffeomorphism, $u$ is $C^2$ and $Lu=\mu$ pointwise (see~\eqref{eq:A-mu-convex} below), and $\mu$ satisfies \textup{(M)} by \Cref{lem:growth}, so \Cref{lem:identities} applies with $w=u$, $\eta=\mu$. By Minkowski's formula~\eqref{eq:minkowski-formulas}, $\int u\,d\mu=\int_\Sigma H\langle x,\nu\rangle\,dA=2|\Sigma|$, so $\mathcal E(u)=|\Sigma|$, while the mass identity gives $2\int u\,dz=\mathscr H$. \Cref{lem:E-inequality} then yields $16\pi|\Sigma|\le\mathscr H^2$ with equality exactly for round spheres, which is Minkowski's inequality~\cite{Minkowski1903}. This is the spectral argument of Hilbert; for other classical proofs through mixed volumes and Poincar\'e-type inequalities see~\cite{BonnesenFenchel1934,BuragoZalgaller1988,Schneider2014,ShenfeldVanHandel,Kwong2021,Izmestiev2022}. What the argument needs beyond convexity is a function $\widehat u$ with $L\widehat u=\mu$ and the identities of \Cref{lem:identities}; such a function exists for every smooth closed embedded surface without flat points (\Cref{sec:spheres}; if $H$ changes sign, $\mu=\mu^+-\mu^-$ and the identities follow by linearity, since $\mu^\pm$ both satisfy \textup{(M)}), and in general $\widehat u$ is replaced by the component function of \Cref{sec:sweep}.
\end{remark}

\subsection{The measures of a surface}\label{subsec:surface-measures}

\paragraph{Regular points and values.}
A point $x\in\Sigma$ is a \emph{regular point} of $\nu$ if $d\nu_x:T_x\Sigma\to T_{\nu(x)}\mathbb S^2$ is invertible, equivalently $K(x)\ne0$, and a \emph{singular point} otherwise. A value $z\in\mathbb S^2$ is a
\emph{regular value} if all points of $\nu^{-1}(z)$ are regular (in particular if $\nu^{-1}(z)=\emptyset$), and a \emph{singular value} if $\nu^{-1}(z)$ contains a singular point. The singular points are of two kinds: flat points
($\kappa_1=\kappa_2=0$) and parabolic points ($\kappa_2=0\ne\kappa_1$). If $H>0$, then $\kappa_1\ge\frac12H>0$, so there are no flat points and every singular point is parabolic; for a general surface both
kinds can occur and $H$ may vanish at a singular point. By the inverse function theorem, $\nu^{-1}(z)$ is a discrete set of regular points for every regular value $z$; since $\Sigma$ is compact it is finite, and $\nu$ is a local
diffeomorphism near each of its points. The set $\mathcal C_\nu=\nu(\{K=0\})$ of singular values is compact, hence the set of regular values is open, and $\mathcal C_\nu$ is a null set by Sard's theorem.

\paragraph{The area formula.}
Let $f:M\to N$ be a smooth map between compact oriented Riemannian manifolds of the same dimension, and let $J_f$ be its signed Jacobian, $f^*d\mathrm{vol}_N=J_f\,d\mathrm{vol}_M$. For every continuous $a:M\to\mathbb R$ one has
(\cite[\S3.2]{Federer1969}, \cite[Chapter~II]{Simon1983})
\begin{gather*}
 \int_N\Bigl(\sum_{x\in f^{-1}(y)}a(x)\sgn J_f(x)\Bigr)d\mathrm{vol}_N(y)=\int_Ma\,J_f\,d\mathrm{vol}_M,\\
 \int_N\Bigl(\sum_{x\in f^{-1}(y)}a(x)\Bigr)d\mathrm{vol}_N(y)=\int_Ma\,|J_f|\,d\mathrm{vol}_M,
\end{gather*}
the sums being taken over regular values $y$, where the fibers are finite, and set to zero on the singular values, a null set by Sard's theorem. In particular
\[
 \int_N\Bigl|\sum_{f(x)=y}a(x)\sgn J_f(x)\Bigr|\,d\mathrm{vol}_N\le\int_N\sum_{f(x)=y}|a(x)|\,d\mathrm{vol}_N=\int_M|a||J_f|\,d\mathrm{vol}_M .
\]
The Jacobian of the Gauss map is $\nu^*dz=K\,dA$, so for continuous $a$ on $\Sigma$
\begin{equation}\label{eq:area-formula}
 \begin{gathered}
 \int_{\mathbb S^2}\sum_{\nu(x)=z}a(x)\,\sgn K(x)\,dz=\int_\Sigma a\,K\,dA,\\
 \int_{\mathbb S^2}\sum_{\nu(x)=z}a(x)\,dz=\int_\Sigma a\,|K|\,dA .
 \end{gathered}
\end{equation}
In particular, on the open set of regular values the measure $\nu_\#(a\,dA)$ has the density $\sum_{\nu(x)=z}a(x)/|K(x)|$ (on each of the finitely many branches $dA=dz/|K|$); note that no point of $\{K=0\}$ is mapped into this open set,
whereas the set $\mathcal C_\nu$, though Lebesgue-null, may carry mass of $\nu_\#(a\,dA)$.

\paragraph{The mean area measure and the case of convex surfaces.}
When $\Sigma$ is strictly convex, $\nu$ is a diffeomorphism and $\Sigma$ is parametrized by the inverse Gauss map $x=\nu^{-1}(z)$; the support function is $u(z)=\langle x,z\rangle$ with $x=\nu^{-1}(z)$.
For convex bodies the $m$-th area measures are defined in~\cite{Schneider2014} (cf.~\cite{GuanLiLi2012}). The \emph{mean area measure} of a general surface is
$\mu=\nu_\#(H\,dA)$ of \Cref{subsec:measures-def}; for convex $\Sigma$ it is $2S_1$, twice the first area measure of~\cite[\S4.2]{Schneider2014}. The inverse of the Weingarten tensor is the spherical Hessian of the support function,
$D^2u+u\,g_{\mathbb S^2}=h^{-1}$, so by the density formula above
\begin{equation}\label{eq:A-mu-convex}
 \frac{d\mu}{dz}=\frac HK=\frac1{\kappa_1}+\frac1{\kappa_2}=\Delta u+2u,\qquad\text{i.e.}\qquad \mu=Lu\,dz .
\end{equation}
(For a round sphere of radius $r$ centered at the origin, $u=r$, $\mu=2r\,dz$ and $Lu=2r$.) This is the equation that will be extended, in \Cref{lem:mu-distributional}, to surfaces whose Gauss map has several inverse
branches, folds and cusps, where the signed support function $\widehat u$ replaces $u$ and the equation holds in $\mathcal D'$. For a surface with sign-changing $H$, the measure $\mu$ is signed; the measures that are
dominated and nonnegative are $\mu^\pm$ and $\widetilde\mu$.

\begin{lemma}\label{lem:F1}
$\widetilde\mu=\mu^++\alpha_\#\mu^-=\mu+(\mu^-+\alpha_\#\mu^-)$. In particular $\widetilde\mu\ge\mu^+\ge\mu$, the difference $\widetilde\mu-\mu$ is invariant under $\alpha$, and $\widetilde\mu(\mathbb S^2)=\Htot$.
\end{lemma}

\begin{proof}
On $\{H>0\}$, $\widetilde\nu=\nu$ and $|H|=H^+$; on $\{H<0\}$, $\widetilde\nu=\alpha\circ\nu$ and $|H|=H^-$; the set $\{H=0\}$ carries no $|H|\,dA$-mass. Hence
$\widetilde\mu=\nu_\#(H^+dA)+\alpha_\#\nu_\#(H^-dA)$. Writing $\mu^+=\mu+\mu^-$ gives the second form.
\end{proof}

\begin{lemma}[Linear growth without flat points]\label{lem:growth}
If $\Sigma$ has no flat point, there is $C$ such that $(\mu^++\mu^-)(B_r(z))\le Cr$ for all $z\in\mathbb S^2$ and $0<r\le1$. Consequently $\mu^+$, $\mu^-$ and $\widetilde\mu$ satisfy \textup{(M)}, with constants
$C$, $C$ and $2C$; they lie in $H^{-1}(\mathbb S^2)$ and act nonnegatively on nonnegative functions of $H^1$. In particular this holds for every surface with $H>0$, for which $\mu=\mu^+$.
\end{lemma}

\begin{proof}
The estimate is local on $\Sigma$ and rests on one fact: near a non-flat point, one component of the Gauss map is a monotone function of one surface coordinate. Let $p_0\in\Sigma$ and let $\kappa$ be a principal curvature at $p_0$ of maximal modulus; $\kappa\ne0$ because $p_0$ is not flat. (For $H>0$ one may take $\kappa=\kappa_1\ge\frac12H(p_0)$; in general $H(p_0)$ can vanish, as at a saddle, and $\kappa$ can be negative, and only $\kappa\ne0$ is used.) Choose a unit principal vector $e\in T_{p_0}\Sigma$ for $\kappa$, keep it fixed as a vector of $\mathbb R^3$, and set $\nu_e=\langle\nu,e\rangle$ on $\Sigma$. In a chart $(s,t)$ centred at $p_0$ with $\partial_s=e$ at $p_0$, $\partial_s\nu_e(p_0)=\langle d\nu_{p_0}(e),e\rangle=\kappa\ne0$. By continuity there are $\delta>0$, $c=|\kappa|/2$ and $\Lambda$ such that on the square $Q=[-\delta,\delta]^2$
\begin{equation}\label{eq:A-growth-1}
 \partial_s\nu_e\ \text{has the sign of }\kappa,\qquad|\partial_s\nu_e|\ge c,\qquad dA\le\Lambda\,ds\,dt,\qquad|H|\le\Lambda .
\end{equation}

Now let $z\in\mathbb S^2$ and $0<r\le1$. A point $p$ with $\nu(p)\in B_r(z)$ satisfies $|\nu_e(p)-\langle z,e\rangle|\le|\nu(p)-z|<r$. For fixed $t$, \eqref{eq:A-growth-1} says that $s\mapsto\nu_e(s,t)$ is strictly monotone with $|\nu_e(s,t)-\nu_e(s',t)|\ge c|s-s'|$; so the set of $s\in[-\delta,\delta]$ for which $\nu_e(s,t)$ lies within $r$ of $\langle z,e\rangle$ is an interval, of length at most $2r/c$. Integrating over $t$ (Fubini),
\[
 \int_{\nu^{-1}(B_r(z))\cap Q}|H|\,dA\le\Lambda^2\cdot2\delta\cdot\frac{2r}c=:C_{p_0}\,r ,
\]
where $\delta,c,\Lambda$, hence $C_{p_0}$, do not depend on $z$ or $r$. Finitely many such squares $Q(p_1),\dots,Q(p_m)$ cover $\Sigma$, and since $|H|\ge0$,
\[
 (\mu^++\mu^-)\bigl(B_r(z)\bigr)=\int_{\nu^{-1}(B_r(z))}|H|\,dA\le\sum_{i=1}^m\int_{\nu^{-1}(B_r(z))\cap Q(p_i)}|H|\,dA\le\Bigl(\sum_{i=1}^mC_{p_i}\Bigr)r=:Cr .
\]
This bound holds a fortiori for $\mu^\pm\le\mu^++\mu^-$. For $\widetilde\mu=\mu^++\alpha_\#\mu^-$ (\Cref{lem:F1}) we use $\alpha^{-1}(B_r(z))=B_r(-z)$:
$\widetilde\mu(B_r(z))=\mu^+(B_r(z))+\mu^-(B_r(-z))\le2Cr$. The remaining assertions follow from \Cref{lem:dual}, and for $H>0$ there is no flat point because $\kappa_1\ge\frac12H>0$.
\end{proof}

\begin{remark}\label{rem:constants}
No bound on the constant of \Cref{lem:growth} is used along approximating sequences, whose limit may have flat points. It enters the proof only qualitatively: the identities that are passed to limits
(\Cref{prop:deficit}) contain no growth constant. Likewise, \Cref{lem:mollifier,lem:dual,lem:identities,lem:dominated,lem:E-inequality} do not refer to any surface, and the only property of $H$ used for the surface measures is
the absence of flat points in \Cref{lem:growth}.
\end{remark}

\section{The height sweep and the component function}\label{sec:sweep}

This section builds the component function $W$ out of the height filtration of $\Omega$. Its first two subsections (\Cref{subsec:active,subsec:cells}) are the boundary Morse theory of the height function, which in the sphere paper~\cite{LL-sph} is stated for $H>0$, where no cap occurs; here caps $(H<0,\,K>0)$ are allowed, and the discussion is adapted accordingly. Everything after that, namely $W$ itself and the branches of the inverse Gauss map, is new to the present paper: in the sphere case the proof counts components of the superlevel sets directly, each birth adding one and each merging saddle removing one, and a degree argument excludes looping saddles.

Throughout this section $\Sigma=\partial\Omega$ is connected, $\Omega$ is its interior domain (so $\Omega$ is connected), $\nu$ is the outward normal, and no sign of $H$ is assumed. Homology has coefficients
in $\mathbb Q$, and $\beta_k=\dim H_k$; thus $\beta_0$ is the number of connected components. We write $u_c(z)=\max_{\overline\Omega}\langle x,z\rangle$ for the support function of the convex hull $C$ of $\Omega$.

The signed support function $\widehat u$ of \Cref{sec:spheres} is a sum over the preimages of a direction $z$ under the Gauss map, weighted by $\sgn K$. These preimages are exactly the boundary
critical points of the height function $\langle x,z\rangle$ at which the superlevel sets
\[
 F_t(z)=\overline\Omega\cap\{\langle x,z\rangle\ge t\}
\]
can change their topology, and $\sgn K$ records whether the change adds a vertex or an edge. This section makes this observation precise. In \Cref{subsec:active} we classify the critical points
and fix the directions $z$ for which the sweep is generic; in the next subsection we show that the sets $F_t(z)$ are built from cells, one for each active point, of dimension $0$ for a birth, $1$ for a saddle
and $2$ for a cap (the last occurs only where $H<0$); we then define the component function $W$, which sees only the connected components of the sets $F_t(z)$, and compute its derivatives along branches of the inverse Gauss map.
Nothing here depends on the genus of $\Sigma$: the results hold for surfaces of every genus, and they are applied to the signed support function in \Cref{sec:spheres} and to general surfaces in \Cref{sec:generic,sec:super}.

\subsection{Active points and generic directions}\label{subsec:active}
Fix $z\in\mathbb S^2$ and put $f_z(x)=-\langle x,z\rangle$, so that the height superlevels
\[
 F_t(z)=\overline\Omega\cap\{\langle x,z\rangle\ge t\}=\overline\Omega\cap\{f_z\le-t\}
\]
are the sublevel sets of $f_z$ on the manifold with boundary $\overline\Omega$; this is the setting of boundary Morse theory. The function $f_z$ has no interior critical point, since $\overline\nabla f_z=-z\ne0$. On the boundary, $p\in\Sigma$ is critical for $f_z|_\Sigma$ exactly when $z$ has no component tangent to $\Sigma$ at $p$, i.e.\ (as $T_p\Sigma=\nu(p)^\perp$) when $\nu(p)=\pm z$.
We call $p$ \emph{active} for $z$ if $\nu(p)=z$ and \emph{inactive} if $\nu(p)=-z$; its \emph{height} is
$\langle p,z\rangle$, and a level $t$ is \emph{regular} if it is not the height of an active or inactive point. At a regular level the plane $\{\langle x,z\rangle=t\}$ meets
$\Sigma$ transversally. Clearly $F_t(z)=\overline\Omega$ for $t\le\min_{\overline\Omega}\langle x,z\rangle$, $F_t(z)=\emptyset$ for $t>u_c(z)$, and $F_t(z)\ne\emptyset$ for $t\le u_c(z)$.

At a point $p$ with $\nu(p)=z$, write $\Sigma$ near $p$ as a graph $x=p+y+\phi(y)\nu(p)$, $y\in T_p\Sigma$; then $\phi(y)=-\frac12h_p(y,y)+O(|y|^3)$ (the sign follows from $\nu_i=h_i{}^kx_k$: for the unit sphere $h=\mathrm{id}$ and the surface lies below its tangent plane), so
\begin{equation}\label{eq:hessian}
 f_z|_\Sigma=f_z(p)+\tfrac12h_p(y,y)+O(|y|^3):
\end{equation}
the Hessian of $f_z|_\Sigma$ at an active point is $h_p$. At an inactive point $\nu(p)=-z$ the same computation gives $\langle x,z\rangle=\langle p,z\rangle-\phi(y)$, so the Hessian is $-h_p$.
In both cases it is nondegenerate if and only if $K(p)\ne0$.

\paragraph{Generic directions.} The set $\mathcal C_\nu=\nu(\{K=0\})$ is compact and null (\Cref{subsec:surface-measures}). Take $z_0\notin\mathcal C_\nu\cup(-\mathcal C_\nu)$; the set $\nu^{-1}(\pm z_0)=\{x_1,\dots,x_m\}$ is then finite, and we write $\nu(x_j)=\varepsilon_jz_0$ with $\varepsilon_j=\pm1$. The inverse function theorem provides disjoint neighbourhoods $U_j\ni x_j$ in $\Sigma$ and a neighbourhood $\Wn$ of $z_0$ such that each $\nu|_{U_j}$ is a diffeomorphism onto $\varepsilon_j\Wn$. The compact set $\Sigma\setminus\bigcup_jU_j$ is mapped by $\nu$ to a compact set avoiding $\pm z_0$, so after shrinking $\Wn$ we may assume that $\nu^{-1}(\pm\Wn)\subset\bigcup_jU_j$.
Hence, for $z\in\Wn$, the critical points of $f_z|_\Sigma$ are the points $p_j(z)=(\nu|_{U_j})^{-1}(\varepsilon_jz)$, $1\le j\le m$, which depend smoothly on $z\in\Wn$ and are pairwise distinct because the $U_j$ are disjoint subsets of the embedded surface $\Sigma$.

Since $\nu(p_j(z))=\varepsilon_jz$, we have $T_{p_j}\Sigma=z^\perp=T_z\mathbb S^2$; in particular the component $p_j^\top$ of $p_j$ tangent to $\Sigma$ is also the component of $p_j$ tangent to $\mathbb S^2$ at $z$.
The heights $u_j(z)=\langle p_j(z),z\rangle$ satisfy
\begin{equation}\label{eq:grad-height}
 Du_j=p_j^\top=p_j-u_jz ,
\end{equation}
because $dp_j(v)\in T_{p_j}\Sigma=z^\perp$ for $v\in z^\perp$, so $du_j(v)=\langle dp_j(v),z\rangle+\langle p_j,v\rangle=\langle p_j,v\rangle$. If $u_i(z)=u_j(z)$ for $i\ne j$, then $\langle p_i-p_j,z\rangle=0$, so $p_i-p_j$ is already tangent and
$D(u_i-u_j)(z)=p_i(z)-p_j(z)\ne0$; hence $0$ is a regular value of $u_i-u_j$ on $\Wn$, and $\{u_i=u_j\}$ is a smooth embedded curve (possibly empty), in particular a null set. Since $\mathbb S^2$ is second countable, the open set $\mathbb S^2\setminus(\mathcal C_\nu\cup-\mathcal C_\nu)$ is covered by countably many such neighbourhoods $\Wn$, and on each of them the set $\mathcal T$ of directions
with two critical points of equal height is contained in a closed embedded $1$-submanifold of $\Wn$. Hence $\mathcal T$ is null (recall that $\mathcal C_\nu\cup-\mathcal C_\nu$ is null). We put
\[
 \mathcal G=\mathbb S^2\setminus(\mathcal C_\nu\cup-\mathcal C_\nu\cup\mathcal T),
\]
a set of full measure, hence dense: $z\in\mathcal G$ means that every point with $\nu=\pm z$ has $K\ne0$, and that the heights of these points are pairwise distinct. For $z\in\mathcal G$ the function $f_z$ is an $m$-function in the sense of
Hajduk~\cite[\S1]{Hajduk1981}: it and its restriction to the boundary have only nondegenerate critical points, and it has no critical points near the boundary (it has none at all in the interior).
The argument used only that $\Sigma$ is embedded; it involves neither the sign of $H$ nor the sign of $K$.

\paragraph{Types of active points.} Let $z\in\mathcal G$ and let $x$ be active. By~\eqref{eq:hessian} the index $q(x)$ of $f_z|_\Sigma$ at $x$ is the number of negative principal
curvatures. We call $x$
\begin{itemize}
\item a \emph{birth} if $q=0$, that is $\kappa_1,\kappa_2>0$ (then $K>0$, $H>0$);
\item a \emph{saddle} if $q=1$, that is $K<0$;
\item a \emph{cap} if $q=2$, that is $\kappa_1,\kappa_2<0$ (then $K>0$, $H<0$).
\end{itemize}
Thus at an active point with $K>0$ the point is a birth or a cap according to the sign of $H$. Caps occur only where $H<0$; if $H>0$ on $\Sigma$, then $\kappa_1\ge\frac12H>0$, so every active point is a birth ($K>0$) or a saddle
($K<0$), and the case $\kappa_1,\kappa_2<0$ does not occur. This is the only place where the sign of $H$ enters the classification, and it is the reason why the mean-convex case is simpler: there are only cells of dimension $\le1$.

For a saddle $x$ of height $u$, the Morse lemma~\cite[Lemma~2.2]{Milnor1963} gives coordinates $y=(y_1,y_2)$ on a neighbourhood of $x$ in $\Sigma$, with $y(x)=0$, in which
$f_z=-u-y_1^2+y_2^2$. Fix $r>0$ such that the chart contains the disc $D_x=\{|y|<r\}$. For $0<s-u<r^2/4$ (so that the vertices $(\pm\sqrt{s-u},0)$ of the hyperbola, and the points $n_\pm(x)=(\pm r/2,0)$ below, lie in $D_x$) the set $\{f_z\le-s\}\cap D_x=\{y_1^2-y_2^2\ge s-u\}$ has exactly two components, the \emph{feet}
$N_\pm(x)=\{\pm y_1>0\}\cap\{y_1^2-y_2^2\ge s-u\}$, the traces on $\Sigma$ of the two pieces of $F_s(z)$ near $x$. They contain the points $n_\pm(x)=(\pm r/2,0)$.

\subsection{Attachment of cells}\label{subsec:cells}

We recall what boundary Morse theory says. A boundary critical point $p$ at which $f_z|_\Sigma$ has index $q$ (the Morse index of $f_z|_\Sigma$ at $p$) is given the index $(q,\varepsilon)$, with
$\varepsilon=+1$ if $\overline\nabla f_z$ points out of $\Omega$ (the homotopy type of the sublevel set does not change) and $\varepsilon=-1$ if it points into $\Omega$ (a $q$-cell is attached)~\cite[\S2, p.~180]{Hajduk1981}. An $m$-function determines a decomposition of the manifold into
handles of these indices~\cite[pp.~182--183]{Hajduk1981}, and passing a boundary critical point leaves the homotopy type of the sublevel set unchanged if and only if $\varepsilon=+1$~\cite[proof of Thm.~1(b), p.~184]{Hajduk1981}.
Since $\overline\nabla f_z=-z$ and $\nu=z$ at an active point, the gradient points inward exactly at active points. Hence the homotopy type of $\{f_z\le c\}$ changes only at active points, where a cell of dimension equal to the index of $f_z|_\Sigma$ is attached; at inactive points it does not change.
See also~\cite{JankowskiRubinsztein1972,Braess1974} and the expositions~\cite{Laudenbach2011,BNR2016}. More specifically we need the following relative statement, which also records where the attaching maps live.

\begin{lemma}[Attachment of cells]\label{lem:attach}
Let $z\in\mathcal G$ and let $s>t$ be regular levels.
\begin{enumerate}
\item If no active point has height in $(t,s)$, then $F_t(z)$ deformation retracts onto $F_s(z)$.
\item If exactly one active point $x$ has height $u\in(t,s)$, of index $q$, then $F_t(z)$ is homotopy equivalent, relative to $F_s(z)$, to
 $F_s(z)\cup e^q$, where $e^q$ is a $q$-cell attached to $F_s(z)$ near $x$: for a birth, $e^0$ is a point disjoint from $F_s(z)$; for a saddle with
 $s-u<r^2/4$, $e^1$ is an arc with endpoints $n_\pm(x)\in N_\pm(x)\subset F_s(z)$; for a cap, $e^2$ is a disc attached along a circle in $F_s(z)$ (in particular $F_s(z)\ne\emptyset$).
\end{enumerate}
Inactive points with heights in $[t,s]$ are allowed in both cases.
\end{lemma}

\begin{proof}
(1) Extend $\nu$ to a tubular neighbourhood of $\Sigma$ by nearest-point projection, let $\varphi\in[0,1]$ be a cutoff equal to $1$ near $\Sigma$ and supported in that neighbourhood,
and put $X=z-\varphi\max(\langle z,\nu\rangle,0)\,\nu$. Then $X$ is Lipschitz, and on $\Sigma$, $\langle X,\nu\rangle=\langle z,\nu\rangle-\max(\langle z,\nu\rangle,0)=\min(\langle z,\nu\rangle,0)\le0$. Let $d$ be the signed distance to $\Sigma$, positive outside $\Omega$, so that $\overline\nabla d=\nu$ at points of the tubular neighbourhood where $\varphi=1$.
There $\langle\overline\nabla d,X\rangle=\min(\langle z,\nu\rangle,0)\le0$, so $d$ is nonincreasing along trajectories as long as $0<d<\epsilon$ for small $\epsilon$; a trajectory starting in $\overline\Omega$ cannot reach $\{d>0\}$, so the forward flow of $X$ preserves $\overline\Omega$.
Moreover, $\Sigma\cap\{t\le\langle x,z\rangle\le s\}$ is compact and contains no active point, so $\langle z,\nu\rangle\le1-\delta$ there for some $\delta>0$, and, after shrinking the tubular neighbourhood so that $\langle z,\nu\rangle\le1-\delta/2$ on it, on the slab $\{t\le\langle x,z\rangle\le s\}$
\[
 \langle X,z\rangle=1-\varphi\max(\langle z,\nu\rangle,0)^2\ge1-(1-\delta/2)^2>0
\]
near $\Sigma$, while $X=z$ away from the tubular neighbourhood. Flowing along $X/\langle X,z\rangle$, along which the height $\langle x,z\rangle$ increases at unit speed, until the height $s$ is reached gives the retraction. No nondegeneracy of inactive points
is used.

(2) \emph{The critical point that matters.} Take coordinates $(y,s)$ near $x$ with $y\in T_x\Sigma$ and $s\ge0$ the coordinate along the inward normal $-\nu$. The derivative of $f_z$ in the inward direction at $x$ is
$\langle\overline\nabla f_z,-\nu(x)\rangle=\langle z,\nu(x)\rangle=1$, so $f_z$ increases into $\Omega$, and $x$ is a nondegenerate critical point of $f_z|_\Sigma$ of index $q$, by~\eqref{eq:hessian} and $K(x)\ne0$. (At an inactive point the inward derivative is $-1$ and $f_z$ decreases into $\Omega$, which is why such points change nothing.)
Near the level $u$ the function $f_z$ is an $m$-function in the sense of Hajduk, since $u$ is the only critical height in $[u-\delta,u+\delta]$ for small $\delta$. Passing a boundary critical point at which the gradient points inward attaches a handle of index $q$ to the lower sublevel set, with attaching sphere in a Morse chart,
while at an outward point the homotopy type does not change~\cite[pp.~182--184]{Hajduk1981}; see also~\cite{Braess1974,JankowskiRubinsztein1972,Laudenbach2011,BNR2016} and,
for closed manifolds,~\cite[Theorem~3.2]{Milnor1963}. (Since $\{f_z\le-s\}$ is the sublevel set, the \emph{lower} sublevel set is $F_s(z)$, and $F_t(z)$ is the larger one.)

\emph{The Morse chart.} In the chart of the Morse lemma $f_z=-u+\epsilon_1y_1^2+\epsilon_2y_2^2$ with exactly $q$ signs negative. For a level $s'$ with
$0<s'-u<r^2/4$: if $q=0$, $\{f_z\le-s'\}\cap D_x=\{|y|^2\le u-s'\}=\emptyset$ and the handle is a point; if $q=1$ the core of the handle is the arc $\{y_2=0\}$, with endpoints in the two feet,
which can be moved inside the feet to $n_\pm(x)$; if $q=2$, $\{f_z\le-s'\}\cap D_x=\{|y|^2\ge s'-u\}$ is an annulus, and the attaching sphere is the circle $\{|y|^2=s'-u\}$ in it.

\emph{Conclusion.} Combining this with (1) on the slabs $[u+\delta,s]$ and $[t,u-\delta]$ gives the claim; for a saddle take $s'=s$, and for a cap take a regular $s'\in(u,\min(s,u+r^2/4))$ and push the circle into $F_s(z)$ by the retraction of (1) applied to the slab $[s',s]$, which contains no active point.
\end{proof}

\begin{lemma}[Effect on connected components]\label{lem:beta0}
In the situation of \Cref{lem:attach}(2), $\beta_0(F_t(z))-\beta_0(F_s(z))$ equals $+1$ if $x$ is a birth, $0$ if $x$ is a cap, and, if $x$ is a saddle, $-1$ or $0$
according to whether $N_+(x)$ and $N_-(x)$ lie in different components of $F_s(z)$ or in the same one. We call the saddle \emph{merging} in the first case and
\emph{looping} in the second. Here the feet are taken at a regular level $s'\in(u,\min(s,u+r^2/4))$; this does not depend on the chart or on $s'$, since by \Cref{lem:attach}(1) the inclusions between the sets $F_{s'}(z)$ for such levels, and into $F_s(z)$, are homotopy equivalences, and the feet are connected and nested. Equivalently, a saddle is merging if and only if $\beta_0$ drops by one when its height is passed.
\end{lemma}

\begin{proof}
Attaching a $0$-cell adds one component. A $1$-cell joins the components containing its endpoints, which lie in the two feet. A $2$-cell is attached along a connected circle in $F_s(z)$, which lies in one
component, so $\pi_0F_s(z)\to\pi_0(F_s(z)\cup e^2)$ is a bijection. The relative form of \Cref{lem:attach} is what makes these statements about $\pi_0$ of a space obtained by attaching to
$F_s(z)$ itself, and not merely about homotopy types.
\end{proof}

Iterating \Cref{lem:attach} from the top, where $F_t(z)=\emptyset$, down to the level $t$ gives the structure of the whole filtration. For $t\in\mathbb R$ let $N_b(t),N_s(t),N_c(t)$ be the numbers of births, saddles and caps of $z$ of height $\ge t$, and
$N_m(t),N_l(t)$ the numbers of merging and of looping saddles of height $\ge t$.

\begin{corollary}[Counting components]\label{cor:beta0}
Let $z\in\mathcal G$ and let $t$ be a regular level. Then $\beta_0\bigl(F_t(z)\bigr)=N_b(t)-N_m(t)$.
\end{corollary}

\begin{proof}
List the heights of the active points of $z$ and choose regular levels between consecutive ones. Between two such levels no active point lies, so by \Cref{lem:attach}(1) the sets $F_s$ and $F_t$ are homotopy equivalent, and $\beta_0$ does not change. Passing one active point changes $\beta_0$ by the jump given by \Cref{lem:beta0}: $+1$ at a birth, $-1$ at a merging saddle and $0$ at a looping saddle or a cap. Points of $\nu^{-1}(-z)$ change nothing. Since $F_t(z)=\emptyset$ for $t>u_c(z)$, summing the jumps over the births and saddles of height $\ge t$ gives the claim.
\end{proof}

\subsection{The component function}\label{subsec:component}

\begin{definition}\label{def:W}
For $z\in\mathcal G$ and $T_0<\min_{\overline\Omega}\langle x,z\rangle$ let
\[
 W(z)=T_0+\int_{T_0}^\infty\beta_0\bigl(F_t(z)\bigr)\,dt .
\]
\end{definition}

The integrand is $1$ for $t\le\min_{\overline\Omega}\langle x,z\rangle$ and $0$ for $t>u_c(z)$, so $W$ does not depend on $T_0$. Thus $W$ is a function on the full-measure set $\mathcal G$; under the genericity hypothesis \Gs\ of \Cref{sec:generic} it has a Lipschitz extension to $\mathbb S^2$ (\Cref{thm:W}).

\begin{lemma}[Formula for $W$]\label{lem:Wformula}
Let $z\in\mathcal G$, and let $N_b$, $N_m$ be the total numbers of births and of merging saddles of $z$. Then $N_b-N_m=1$,
\[
 W(z)=\sum_{\text{births }q}\langle q,z\rangle-\sum_{\text{merging saddles }s}\langle s,z\rangle,\qquad
 W(z)-u_c(z)=\int_{T_0}^{u_c(z)}\bigl(\beta_0(F_t(z))-1\bigr)\,dt\ \ge0 .
\]
Under a translation $x\mapsto x-a$, both $W$ and $u_c$ change by $-\langle a,z\rangle$.
\end{lemma}

\begin{proof}
By \Cref{lem:attach,lem:beta0} (see \Cref{cor:beta0}), for regular $t$, $\beta_0(F_t(z))=N_b(t)-N_m(t)$, the numbers of births and merging saddles of height $\ge t$. At $t=T_0$ this is
$\beta_0(\overline\Omega)=1$ because $\Omega$ is connected, whence $N_b-N_m=1$. A point of height $\tau$ contributes $\tau-T_0$ to $\int_{T_0}^\infty$, so $W=T_0(1-N_b+N_m)+\sum\langle q,z\rangle-\sum\langle s,z\rangle$. The second formula
follows from $u_c=T_0+\int_{T_0}^{u_c}1\,dt$, $F_t=\emptyset$ for $t>u_c$, and $\beta_0(F_t)\ge1$ for $t\le u_c$, since $F_t\ne\emptyset$ there (it contains a point at which $\langle x,z\rangle$ attains its maximum). Under a translation every height changes by $-\langle a,z\rangle$,
and $N_b-N_m=1$.
\end{proof}

\begin{remark}[Persistent homology]\label{B-persistence}
In the language of persistent homology~\cite{Frosini1990,Barannikov1994,Robins1999,ELZ2002,CEHM2009}, $\beta_0(F_t(z))-1$ counts the finite $H_0$ bars alive at height $t$ along the filtration $\{F_t(z)\}_t$ (exactly one $H_0$ bar is infinite, born at $u_c(z)$): a birth starts a bar and a merging saddle ends one. By \Cref{lem:Wformula}, for $z\in\mathcal G$ the deficit $W(z)-u_c(z)$ is the total length of the finite $H_0$ bars. The function $W$ is defined by $\beta_0$ alone: it involves neither $H_1$ of the sets $F_t$ (which caps can kill) nor any choice among saddle heights.
\end{remark}

\subsection{Branches of the inverse Gauss map}\label{subsec:branches}

\begin{lemma}[Branches]\label{lem:branch}
Let $\mathcal O\subset\mathbb S^2$ be open and $p:\mathcal O\to\Sigma$ smooth with $\nu(p(z))=z$ and $K(p(z))\ne0$, and let $u(z)=\langle p(z),z\rangle$. Then
\[
 Du=p-uz,\qquad D^2u+u\,\sigma=(d\nu_p)^{-1},\qquad Lu=\frac HK\ \text{ at }p(z),
\]
where $\sigma$ is the round metric. Consequently $Lu=H^+/|K|$ for a birth branch, $L(-u)=H/|K|\le H^+/|K|$ for a saddle branch, and $Lu=-H^-/|K|\le0$ for a cap branch.
\end{lemma}

\begin{proof}
$Du=p-uz$ is~\eqref{eq:grad-height}. Differentiating the vector field $p-uz$ in a direction $v\in z^\perp$ and projecting to $z^\perp$ gives $dp(v)-uv$, because $d(uz)(v)=du(v)z+uv$ and $z\perp z^\perp$; thus $D^2u+u\sigma=dp$ as endomorphisms of $z^\perp=T_z\mathbb S^2=T_{p}\Sigma$.
Since $\nu\circ p=\mathrm{id}$, $d\nu_p\circ dp=\mathrm{id}$, that is $dp=(d\nu_p)^{-1}$.
Taking traces, $Lu=\Delta u+2u=\operatorname{tr}(d\nu_p)^{-1}=\kappa_1^{-1}+\kappa_2^{-1}=H/K$. At a birth $K>0$, $H>0$ and $H/K=H^+/|K|$; at a saddle $K<0$, so $L(-u)=-H/K=H/|K|\le H^+/|K|$; at a cap $K>0$, $H<0$, and $H/K=-H^-/|K|$. The last sentence of the lemma in the mean-convex case (where $H>0$ throughout) is the classical relation between the support function and the principal radii of a convex surface~\cite{ChengYau1976,Firey1968}; the lemma shows that it holds branch by branch for every surface, with no sign condition.
\end{proof}

At regular values the density of $\mu^+$ is $\sum_{\nu(x)=z}H^+(x)/|K(x)|$, by the area formula~\eqref{eq:area-formula}. So wherever $W$ is locally a fixed signed sum of branch heights as in
\Cref{lem:Wformula}, its pointwise $L$ is at most the density of $\mu^+$; caps and looping saddles do not enter $W$, and a merging saddle with $H<0$ contributes a
negative amount. \Cref{sec:generic,sec:super} turn this observation into the inequality $LW\le\mu^+$.

\section{The signed support function}\label{sec:spheres}

For a convex surface the support function $u$ satisfies $Lu=\mu$. This section constructs the substitute for $u$ on an arbitrary smooth closed embedded surface, the signed support function $\widehat u$, and shows that it solves the same equation $L\widehat u=\mu$ in the sense of distributions. The proof combines a divergence identity for the cofactor of the second fundamental form with the area formula for the Gauss map; a count of critical points of height functions then relates $\widehat u$ to the topology of $\Sigma$ (\Cref{lem:count}), and \Cref{subsec:spheres} records the consequence for mean-convex spheres. The sphere paper~\cite{LL-sph} establishes the equation for $H>0$; no sign condition on $H$ is imposed in this section.

\subsection{A divergence identity}
In a local frame $x_i=\partial_ix$ on $\Sigma$ let $T^{ij}=Hg^{ij}-h^{ij}$ be the cofactor matrix of $h$, where $h^{ij}=g^{ik}h_{kl}g^{lj}$, so that $T^{ik}h_{kj}=K\delta^i_j$, $T^{ij}h_{ij}=2K$ and $T^{ij}g_{ij}=H$. By the Codazzi equations,
\begin{equation}\label{B-divfree}
 \nabla_iT^{ij}=\nabla^jH-\nabla_ih^{ij}=0 .
\end{equation}
For a tangent field $X$ write $(T[X])^i=T^{ij}X_j$, and let $u=\langle x,\nu\rangle$.

\begin{lemma}[Divergence identity]\label{lem:divergence}
For every smooth $\psi$ on $\mathbb S^2$, on $\Sigma$,
\[
 \operatorname{div}_\Sigma\bigl(T[\psi(\nu)x^\top-u\,D\psi(\nu)]\bigr)=H\psi(\nu)-uK\,(L\psi)(\nu),
\]
where $x^\top=x-u\nu$ is the tangential part of $x$.
\end{lemma}

\begin{proof}
Throughout, $T_x\Sigma=\nu(x)^\perp=T_{\nu(x)}\mathbb S^2$ as subspaces of $\mathbb R^3$. Thus the frame $x_i$ also spans $T_{\nu(x)}\mathbb S^2$, the vector $D\psi(\nu)$ (the spherical gradient of $\psi$ at $\nu(x)$) is a tangent field on $\Sigma$, and the metrics of $\Sigma$ and $\mathbb S^2$ agree on it. We need four elementary formulas.

(D1) Since $x^\top=x-u\nu$ and $x^\top_i=\langle x,x_i\rangle$, differentiating and using that the normal part of $\partial_ix_j$ is $-h_{ij}\nu$ gives $\nabla_ix^\top_j=g_{ij}-uh_{ij}$, hence $T^{ij}\nabla_ix^\top_j=H-2uK$.

(D2) $\nabla_iu=\langle x_i,\nu\rangle+\langle x,\nu_i\rangle=h_i{}^kx^\top_k$.

(D3) By the chain rule and $\nu_i=h_i{}^kx_k$, $\nabla_i\bigl(\psi(\nu)\bigr)=\langle D\psi(\nu),\nu_i\rangle=h_i{}^k\langle D\psi(\nu),x_k\rangle$.

(D4) The tangential covariant derivative of $D\psi(\nu)$ is the projection to $\nu^\perp$ of $D_{\nu_i}D\psi$; the normal part of $\partial_ix_j$ does not contribute, being orthogonal to the tangent vector $D\psi(\nu)$. Hence $\nabla_i\langle D\psi(\nu),x_j\rangle=D^2\psi(\nu_i,x_j)=h_i{}^kD^2\psi(x_k,x_j)$.

Since $T$ is symmetric with $T^{ij}h_i{}^k=Kg^{jk}$ and $\nabla_iT^{ij}=0$ by~\eqref{B-divfree}, (D1) and (D3) give
\[
 \nabla_i\bigl(T^{ij}\psi(\nu)x^\top_j\bigr)=\psi(\nu)\,T^{ij}\nabla_ix^\top_j+T^{ij}h_i{}^k\langle D\psi(\nu),x_k\rangle x^\top_j=\psi(\nu)(H-2uK)+K\langle D\psi(\nu),x^\top\rangle,
\]
while (D2) and (D4) give
\[
 \nabla_i\bigl(T^{ij}u\,D_j\psi(\nu)\bigr)=T^{ij}h_i{}^kx^\top_k\,D_j\psi(\nu)+u\,T^{ij}h_i{}^kD^2\psi(x_k,x_j)=K\langle x^\top,D\psi(\nu)\rangle+uK\,\Delta\psi(\nu),
\]
where $g^{jk}D^2\psi(x_k,x_j)=\Delta\psi$ by the remark on metrics above. The mixed terms $K\langle D\psi,x^\top\rangle$ cancel in the difference, which equals $H\psi-2uK\psi-uK\Delta\psi=H\psi-uK\,L\psi$.
\end{proof}

\begin{remark}
For $\psi\equiv1$, integrating the identity over the closed surface $\Sigma$ gives the second Minkowski formula $\int_\Sigma H\,dA=2\int_\Sigma K\langle x,\nu\rangle\,dA$. The identity holds for every smooth surface, with no sign condition on $H$ or $K$.
\end{remark}

\subsection{The signed support function}
When $\Sigma$ is strictly convex, the Gauss map is a diffeomorphism and $\Sigma$ is parametrized by the inverse Gauss map; the support function is $u(z)=\langle x,z\rangle$ with $x=\nu^{-1}(z)$. In general the inverse Gauss map is multivalued, and the following function plays its role.

\begin{definition}\label{def:signed-support}
For a regular value $z$ of $\nu$ let $\widehat u(z)=\sum_{\nu(x)=z}\sgn K(x)\,\langle x,z\rangle$.
\end{definition}

For a strictly convex surface, $\widehat u$ is the support function. The sum is finite, and is understood to be $0$ on the singular values, a null set. With $a=|\langle x,\nu\rangle|$ the second formula of~\eqref{eq:area-formula} gives
$\int|\widehat u|\,dz\le\int\sum_{\nu(x)=z}|\langle x,z\rangle|\,dz=\int_\Sigma|\langle x,\nu\rangle||K|\,dA<\infty$, so $\widehat u\in L^1$, and with $a=\langle x,\nu\rangle\psi(\nu)$ the first gives
\begin{equation}\label{eq:hatu-area}
 \int_{\mathbb S^2}\widehat u\,\psi\,dz=\int_\Sigma\langle x,\nu\rangle K\,\psi(\nu)\,dA\qquad(\psi\in C^0(\mathbb S^2)).
\end{equation}
(For convex surfaces these are classical, and the inequality for $|\widehat u|$ is an identity.)

\begin{lemma}\label{lem:mu-distributional}
$L\widehat u=\mu$ in $\mathcal D'(\mathbb S^2)$.
\end{lemma}

\begin{proof}
Let $\psi\in C^\infty(\mathbb S^2)$. Integrating \Cref{lem:divergence} over the closed surface $\Sigma$ and using~\eqref{eq:hatu-area} with $L\psi$ in place of $\psi$,
$\int\psi\,d\mu=\int_\Sigma H\psi(\nu)\,dA=\int_\Sigma\langle x,\nu\rangle K\,(L\psi)(\nu)\,dA=\int\widehat u\,L\psi\,dz$. Since $L$ is formally self-adjoint this is the claim.
\end{proof}

This lemma does not use the sign of $H$, nor connectedness, nor any restriction on $\nu$; it is a statement about every closed smooth surface.

\paragraph{A degree count.}
The first identity of the next lemma is the degree count of the Gauss map; the second says that a generic height function on a surface of genus $g$ has $g+N_c$ looping saddles.

\begin{lemma}\label{lem:count}
Let $\Sigma$ be connected of genus $g$ and $z\in\mathcal G$. Let $N_b,N_s,N_c$ be the numbers of births, saddles and caps of $z$, and $N_m,N_l$ the numbers of merging and of
looping saddles. Then
\[
 N_b-N_s+N_c=1-g,\qquad N_l=g+N_c .
\]
\end{lemma}

\begin{proof}
Orient $\Sigma$ by $\nu$ and $\mathbb S^2$ by its outward normal; under $T_x\Sigma=\nu(x)^\perp=T_{\nu(x)}\mathbb S^2$ the two orientations agree, so $\sgn\det d\nu_x=\sgn K(x)$, and since $z$ is a regular value, $\sum_{\nu(x)=z}\sgn K(x)=\deg\nu$~\cite{Milnor1997}; births and caps have $K>0$ and saddles $K<0$. By~\eqref{eq:area-formula} with $a=1$ and
the Gauss--Bonnet theorem, $4\pi\deg\nu=\int_\Sigma K\,dA=2\pi(2-2g)=4\pi(1-g)$. This is the first identity. By \Cref{lem:Wformula}, $N_b-N_m=1$, and $N_s=N_m+N_l$;
subtracting gives the second.
\end{proof}

Thus a mean-convex surface ($N_c=0$) has exactly $g$ looping saddles in every generic direction, and a mean-convex sphere has none.

\subsection{Mean-convex spheres}\label{subsec:spheres}

\begin{corollary}[Mean-convex spheres~{\cite[Theorem~1.1]{LL-sph}}]\label{cor:spheres}
Let $\Sigma\subset\mathbb R^3$ be a smooth embedded surface diffeomorphic to $\mathbb S^2$ with $H>0$. Then $\mathscr H^2\ge16\pi|\Sigma|$, with equality if and only if $\Sigma$ is a round sphere.
\end{corollary}

\begin{proof}
This is the case of connected $\Sigma$ of \Cref{cor:meanconvex}.
\end{proof}

For spheres there is an elementary proof that avoids \Cref{sec:generic,sec:super,sec:obstacle}; it is given in the companion paper~\cite{LL-sph}. It shows that for $H>0$ and genus zero the signed support function $\widehat u$ coincides with the component function $W$ of \Cref{def:W} on $\mathcal G$ (there are no caps, and by \Cref{lem:count} no looping saddles, so $\widehat u=W$ by \Cref{lem:Wformula}), hence $\widehat u\ge u_c$, and then Minkowski's formula, $L\widehat u=\mu$ (\Cref{lem:mu-distributional}) and Hilbert's inequality (\Cref{lem:E-inequality}) give
\[
 2|\Sigma|\le\int u_c\,d\mu\le\int\widehat u\,d\mu=2\mathcal E(\widehat u)\le\frac{\mathscr H^2}{8\pi}.
\]

\begin{remark}[Why $\widehat u$ is replaced by $W$ in general]\label{rem:noextend}
For a generic direction, $\widehat u-W=\sum_{\rm caps}\langle m,z\rangle-\sum_{\rm looping\ saddles}\langle s,z\rangle$, and by \Cref{lem:count} there are $g+N_c$ looping saddles. In
higher genus, or when caps occur (which requires $H<0$ somewhere), this difference has no sign, and $\widehat u\ge u_c$ fails in general: for every torus of revolution,
$\widehat u<u_c$ near the axis directions of the centred torus, and, as shown at the end of this remark, in every position. Indeed, let $x(a,\varphi)=\bigl((R+r\cos a)\cos\varphi,(R+r\cos a)\sin\varphi,r\sin a\bigr)$, $0<r<R$, so that $\nu=(\cos a\cos\varphi,\cos a\sin\varphi,\sin a)$ and $\sgn K=\sgn\cos a$, and let $z=(\sin\theta,0,\cos\theta)$, $0<\theta<\frac\pi2$. The only points with $\nu=z$ are $a=\frac\pi2-\theta$, $\varphi=0$, where $K>0$ and $\langle x,z\rangle=R\sin\theta+r$, and $a=\frac\pi2+\theta$, $\varphi=\pi$, where $K<0$ and $\langle x,z\rangle=r-R\sin\theta$. Hence $\widehat u(z)=2R\sin\theta$, while $u_c(z)=\max_a\,[R\sin\theta+r\sin(a+\theta)]=R\sin\theta+r$, so $\widehat u(z)-u_c(z)=R\sin\theta-r<0$ when $\sin\theta<r/R$. The component function $W$ discards caps and looping saddles; it satisfies $W\ge u_c$ on $\mathcal G$ for every connected surface (\Cref{lem:Wformula}), and $W=\widehat u$
there for mean-convex spheres. The price is that $LW$ is no longer the explicit measure $\mu$: \Cref{sec:generic,sec:super} prove only $LW\le\mu^+$, and the obstacle problem of
\Cref{sec:obstacle} supplies a function $V$ between $u_c$ and $W$ with the properties needed to run Hilbert's argument.

The failure does not depend on the position of the torus. Since $\deg\nu=0$, $\widehat u$ is unchanged by translations, while $u_c(z)+u_c(-z)$ is unchanged as well; for the centred torus $\widehat u(-z)=\widehat u(z)$, and $u_c(-z)=u_c(z)$, so $\widehat u\ge u_c$ fails at $z$ or at $-z$ in every position.
\end{remark}

\section{Generic surfaces}\label{sec:generic}

In this section we classify the critical points of the height function in a given direction $z$ by the singularities of the Gauss map, define the admissible directions, and show that
every connected surface can be perturbed so that all but finitely many directions are admissible (Hypothesis~\Gs). No sign of $H$ is assumed; the only place where the sign of $H$ matters
is the normal form of a fold (\Cref{lem:fold}), where it decides which pair of critical points is created. \Cref{subsec:admissible} contains the classification and the
definitions, \Cref{subsec:genericity} the genericity argument, and \Cref{subsec:local} the local structure of the sweep near an admissible direction, which \Cref{sec:super} then uses.
We write $F_z=f_z|_\Sigma$, that is, $F_z(x)=-\langle x,z\rangle$ for $x\in\Sigma$, with $f_z$ as in \Cref{subsec:active}.

\subsection{Critical points of a direction and admissible directions}\label{subsec:admissible}

The critical points of $F_z$ are exactly the points with $\nu=\pm z$, and at a point with $\nu=z$ its Hessian is the second fundamental form $h$ (\Cref{subsec:active}). Recall that
$x\in\Sigma$ is \emph{active} for $z$ if $\nu(x)=z$ and \emph{inactive} if $\nu(x)=-z$, that the height of either is $\langle x,z\rangle$, and that a real number $s$ is a \emph{regular level} for $z$ if
it is not the height of an active or inactive point (equivalently, $-s$ is a regular value of $F_z$); the plane $\{\langle x,z\rangle=s\}$ then meets $\Sigma$ transversally.
An inactive point of $z$ is an active point of $-z$, so it suffices to classify active points. In this subsection we list every way in which the active points of a direction can
occur, and sort the possibilities into admissible directions and a short list of exceptional patterns. \Cref{subsec:genericity} shows that for a polynomial surface (after a small
perturbation) the exceptional patterns occur only for finitely many directions.

\paragraph{Single points.}
Let $x\in\Sigma$ with $\nu(x)=z$, and let $\kappa_1\ge\kappa_2$ be the eigenvalues of $h_x$. We assume that $x$ is not a \emph{flat point}, that is, $h_x\ne0$; this is part of
Hypothesis~\Gs\ below, and it is automatic at points where $H(x)\ne0$, since $\operatorname{tr}h_x=H(x)$. The point $x$ is then
\emph{regular} if $K(x)\ne0$ and \emph{parabolic} if $K(x)=0$. In the parabolic case the eigenvalues are $0$ and $H(x)\ne0$, so $\ker h_x$ is a line, and we can look at the third derivative of
$F_z$ along it. For $K\ne0$, by~\eqref{eq:hessian} the index of $F_z$ at $x$ is the number of negative principal curvatures, and we use the names of \Cref{subsec:active}.

\begin{definition}\label{def:points}
Let $\Sigma$ have no flat point and let $x\in\Sigma$ with $\nu(x)=z$. The point $x$ is \emph{regular} if $K(x)\ne0$; it is then a \emph{birth} ($K>0$, $H>0$, index $0$), a \emph{saddle}
($K<0$, index $1$) or a \emph{cap} ($K>0$, $H<0$, index $2$), as in \Cref{subsec:active}. It is \emph{parabolic} if $K(x)=0$. Then $h_x$ has the eigenvalues $0$ and $\kappa=H(x)\ne0$, and $\ker h_x$ is
a line; let $e\in T_x\Sigma$ be a unit vector spanning it and let $\gamma$ be a curve in $\Sigma$ with $\gamma(0)=x$, $\gamma'(0)=e$. The number
\[
 c_3(x)=(F_z\circ\gamma)'''(0)
\]
does not depend on $\gamma$: in a chart, $(F_z\circ\gamma)'''(0)=D^3F_z(e,e,e)+3D^2F_z(e,\gamma''(0))+dF_z(\gamma''')$, and the last two terms vanish because $h_x(e,\cdot)=0$ and $dF_z(x)=0$. It changes sign with $e$.
A parabolic point is a \emph{fold point} if $c_3(x)\ne0$ and a \emph{cusp point} if $c_3(x)=0$.
\end{definition}

The following table summarizes the possibilities and their effect on the sweep by a plane moving down (\Cref{lem:attach,lem:beta0}); there is no other case.
\begin{center}
\small
\begin{tabular}{@{}p{1.45cm}p{1.3cm}p{2.0cm}p{3.1cm}p{4.4cm}@{}}
\hline
kind & type & condition & Hessian of $F_z$ at $x$ & effect on the sweep\\ \hline
elliptic & birth & $K>0$, $H>0$ & positive definite (index $0$) & creates a component\\ \hline
hyperbolic & saddle & $K<0$ & indefinite (index $1$) & merges two components or closes a loop\\ \hline
elliptic & cap & $K>0$, $H<0$ & negative definite (index $2$) & attaches a disc; no change of $\beta_0$\\ \hline
parabolic & fold point & $K=0$, $c_3\ne0$ & rank $1$, cubic term $\ne0$ ($A_2$) & creates or removes a birth and a saddle (if $H>0$), or a saddle and a cap (if $H<0$)\\ \cline{2-5}
 & cusp point & $K=0$, $c_3=0$ & rank $1$, cubic term $=0$ ($A_3$ or worse) & exceptional\\ \hline
\end{tabular}
\end{center}
At an inactive point the function $f_z$ has outward normal derivative $+1$, so it does not change the homotopy type of the sublevel sets (\Cref{lem:attach}). We only need the inactive points to be finitely
many, so that the sweep has finitely many critical heights; for $z\notin\mathcal P$ under Hypothesis~\Gs\ below, $-z$ is admissible as well, and this follows from \Cref{lem:isolated} applied to $-z$, since an inactive
point of $z$ is an active point of $-z$.

\begin{remark}
The classification of the active points of a direction is the classical singularity theory of the Gauss map $\nu:\Sigma\to\mathbb S^2$ between surfaces, whose singular set is $\{K=0\}$. By
Whitney~\cite{Whitney1955} the stable singularities of maps between surfaces are folds and cusps. For the Gauss map, a fold is a parabolic point at which $\ker d\nu$ is transverse to the parabolic
curve $\{K=0\}$, equivalently a point at which the height function $\langle\cdot,z\rangle$ has an $A_2$ singularity; a cusp is a point at which the kernel is tangent to the parabolic curve,
equivalently a point at which the height function has a singularity of type $A_3$ or worse (exactly $A_3$ for a generic surface) (Banchoff--Gaffney--McCrory~\cite{BanchoffGaffneyMcCrory1982}; see also Bruce--Giblin~\cite{BruceGiblin1992}).
\Cref{def:points} records these notions in the form used here; it is only the tie condition and the selection of admissible directions below that are specific to our problem. The
only effect of the sign of $H$ is on the names: the Hessian at a regular point has the index described in the table, and a fold creates a birth and a saddle if $H>0$ and a saddle and a cap if $H<0$ (\Cref{lem:fold}).
\end{remark}

\begin{lemma}[Isolated active points]\label{lem:isolated}
Let $\Sigma$ have no flat point, and let $x\in\nu^{-1}(z)$ be a point which is not a cusp point. Then $x$ is an isolated point of $\nu^{-1}(z)$. Consequently, if $z$ has no active cusp point, then
$\nu^{-1}(z)$ is finite; and if $\nu^{-1}(z)$ is infinite, then it contains a cusp point.
\end{lemma}

\begin{proof}
At a regular point, $\nu$ is a local diffeomorphism. At a fold point $x$, apply \Cref{lem:fold} below with $x_0=x$ and $z_0=\nu(x)=z$. Since $\vartheta(z_0)=0$, the middle case of the lemma shows that the
neighbourhood $U$ of $x$ contains exactly one point with $\nu=z_0$, namely $x$. A closed set of isolated points in the compact surface $\Sigma$ is finite. If $\nu^{-1}(z)$ is infinite it has an accumulation
point, which lies in $\nu^{-1}(z)$ by continuity and is not isolated, hence is a cusp point.
\end{proof}

For example, in a torus of revolution the direction of the axis has an entire circle of active points, all of them cusp points.

\paragraph{Whole directions.}
Now we combine the points of one direction. A \emph{tie} is a pair of distinct active points of $z$ with the same height; thus three active points of equal height contain three ties.

\begin{definition}\label{def:admissible}
A direction $z_0$ is \emph{admissible} if its active points satisfy exactly one of:
\begin{itemize}
\item[(R)] all active points are regular and their heights are pairwise distinct;
\item[(F)] exactly one active point is a fold point, the others are regular, and the heights are pairwise distinct;
\item[(T)] all active points are regular and there is exactly one tie; the other heights are pairwise distinct and different from the height of the tie.
\end{itemize}
(The letters stand for regular, fold, tie.) Here ``regular'' includes caps.
\end{definition}

\begin{lemma}[Classification of directions]\label{lem:classification}
Let $\Sigma$ have no flat point and let $z$ be a direction. Exactly one of the following holds.
\begin{enumerate}
\item[(a)] $z$ is admissible, that is, of type (R), (F) or (T).
\item[(b)] $z$ is exceptional, that is, at least one of the following patterns occurs. In the table, $p_1,\dots,p_m$ are distinct active points of $z$, relabelled as needed, and $m$ is the minimal number of
 active points needed to exhibit the pattern; $z$ may have further active points, which play no role:
\begin{center}
\begin{tabular}{@{}lll@{}}
\hline
 & pattern & $m$\\ \hline
 (1) & $p_1$ is a cusp point & $1$\\ \hline
 (2) & $p_1$ and $p_2$ are parabolic & $2$\\ \hline
 (3) & $p_1$ is parabolic and has the same height as $p_2$ & $2$\\ \hline
 (4) & $p_1$ is parabolic and $p_2,p_3$ have the same height & $3$\\ \hline
 (5) & $p_1,p_2,p_3$ have the same height & $3$\\ \hline
 (6) & $p_1,p_2$ and $p_3,p_4$ are two ties & $4$\\ \hline
\end{tabular}
\end{center}
\end{enumerate}
\end{lemma}

\begin{proof}
If $\nu^{-1}(z)$ is infinite, then (1) holds by \Cref{lem:isolated}. So let $\nu^{-1}(z)$ be finite. If some active point is a cusp point, we are in case (1). Otherwise every parabolic active point is a fold
point, and we distinguish the number of fold points.
\begin{itemize}
\item At least two: pattern (2).
\item Exactly one, $p_1$: if the heights of the active points are pairwise distinct, $z$ is of type (F). Otherwise some tie exists; if it involves $p_1$ we get (3), and if it does not we get (4).
\item None: all active points are regular. If the heights are pairwise distinct, $z$ is of type (R); if there is exactly one tie and all other heights are different, it is of type (T). Otherwise either
 three heights coincide, (5), or two disjoint ties occur, (6).
\end{itemize}
In each case the alternatives listed exhaust the possibilities. Conversely, a direction of type (R), (F) or (T) has no active cusp point, at most one fold point, and the heights are as stated, so none of the
patterns occurs; hence (a) and (b) exclude each other.
\end{proof}

\begin{definition}[Hypothesis \Gs]\label{def:Gsharp}
$\Sigma$ has no flat point, and there is a finite set $\mathcal P_0=-\mathcal P_0\subset\mathbb S^2$ such that every $z\notin\mathcal P_0$ is admissible and
$\sup_{z\notin\mathcal P_0}\#\nu^{-1}(z)<\infty$.
\end{definition}

By \Cref{lem:classification}, admissibility of every $z\notin\mathcal P_0$ says that the patterns (1)--(6) occur only for the finitely many directions in $\mathcal P_0$. If $H>0$ there are no flat points,
no caps, and \Gs\ is the finiteness of the set of non-admissible directions together with a uniform bound on the number of active points; the bound is supplied by \Cref{lem:uniform} for the
surfaces constructed in \Cref{prop:generic}.

Under \Gs\ we let $\mathcal P$ be the set of $z$ such that $z$ or $-z$ is not admissible. Then $\mathcal P\subset\mathcal P_0$ is finite and symmetric,
$N_\Sigma:=\sup_{z\notin\mathcal P}\#\nu^{-1}(z)<\infty$ (finitely many further fibres, each finite by \Cref{lem:isolated}, since $z\in\mathcal P_0\setminus\mathcal P$ is admissible and so has no active cusp point), and
$\mathcal P\cap\mathcal G=\emptyset$, since for $z\in\mathcal G$ both $z$ and $-z$ are of type (R). For $z\notin\mathcal P$, $\nu^{-1}(\pm z)$ is finite by \Cref{lem:isolated}.

\paragraph{How the cases are used.}
The patterns (1)--(6) impose two independent conditions on a two-parameter family of directions (\Cref{lem:patterns}), so they occur only at isolated directions, which is made precise for polynomial surfaces in
\Cref{prop:generic}. A single fold or a single tie imposes only one condition, so it occurs along curves of directions; these are the types (F) and (T), which are treated by structure. In summary:
\begin{center}
\small
\begin{tabular}{@{}p{3.0cm}p{6.3cm}p{3.2cm}@{}}
\hline
case & treatment & where\\ \hline
regular points, (R) & smooth branches $u_x$ of the inverse Gauss map, $Lu_x=H/K$ & \Cref{lem:local}, \Cref{lem:branch}\\ \hline
(F) & the pair created at the fold is described by \Cref{lem:fold}; it contributes to $W$ only for a $(0,1)$-fold, through the term $E$ & \Cref{prop:local}, \Cref{lem:pieces}\\ \hline
(T) & the two tied branches are combined through $(u_a-u_b)^+$, with coefficient $0$ or $-1$ & \Cref{prop:local}\\ \hline
inactive points & no effect on the topology of the sweep & \Cref{lem:attach}\\ \hline
patterns (1)--(6) & finitely many directions for the polynomial surfaces of \Cref{prop:generic}; finite sets are removable for Lipschitz supersolutions & \Cref{prop:generic}, \Cref{lem:removable}\\ \hline
\end{tabular}
\end{center}

\subsection{Genericity}\label{subsec:genericity}

\paragraph{Strategy.}
We obtain \Gs\ by perturbing $\Sigma$ to a surface $M_P$ defined by a polynomial $P$ in a finite-dimensional family $\mathbb B$ (\Cref{lem:poly-surfaces}), and showing that for almost every $P\in\mathbb B$ only finitely many
directions are exceptional. The use of polynomials is essential at three points. First, $\mathbb B$ is finite dimensional, so the elementary Sard theorem applies. Second, polynomials are smooth, so the defining equations of
the exceptional patterns, which involve up to third derivatives of $P$, are smooth functions on the parameter space. Third, and most importantly, polynomials give \emph{finiteness}: Sard's theorem alone only gives that the
exceptional directions form a discrete set, and for a general smooth surface such a set could accumulate; for a polynomial surface the exceptional configurations are cut out by polynomial equations, hence have finitely
many connected components (\Cref{lem:finite-fibres}). Within $\mathbb B$ we encode the relevant configurations of active points in incidence manifolds (\Cref{lem:incidence}), show that the six failures of admissibility are
cut out by two independent conditions (\Cref{lem:patterns}), and conclude with Sard's theorem~\cite[Chapter~1, \S7]{GuilleminPollack1974} and the finiteness of real algebraic sets (\Cref{prop:generic}). The absence of flat points is
obtained in the same way, from a codimension count, and it is the only step for which the sign of $H$ is replaced by a genericity argument.

\begin{lemma}[Polynomial surfaces]\label{lem:poly-surfaces}
Let $\Sigma=\partial\Omega$ be a smooth closed connected embedded surface with outward unit normal $\nu$, and let $\varepsilon>0$. Write $\mathbb R_d[x]$ for the space of real polynomials on $\mathbb R^3$ of degree at most $d$.
There are $\delta>0$, an integer $d_0$, a polynomial $P_0\in\mathbb R_{d_0}[x]$ and $\xi>0$ with the following property. Put
\begin{gather*}
 T=\{x+s\nu(x):\ x\in\Sigma,\ |s|<\delta\},\\
 \mathbb B_d=\bigl\{P\in\mathbb R_d[x]:\ \|P-P_0\|_{C^3(\overline T)}<\xi\bigr\}\quad(d\ge d_0),
\end{gather*}
so that $\mathbb B_d$ is an open neighbourhood of $P_0$ in $\mathbb R_d[x]$. Then for every $d\ge d_0$ and every $P\in\mathbb B_d$:
\begin{enumerate}
\item[(i)] $\overline\nabla P\ne0$ on $\overline T$, and $M_P:=P^{-1}(0)\cap T$ is a smooth closed connected embedded surface of the form $M_P=\{x+f_P(x)\nu(x):x\in\Sigma\}$ with $\|f_P\|_{C^3(\Sigma)}<\varepsilon$ and
 $|f_P|<\delta/2$; moreover, along each normal segment, $P<0$ at $x+s\nu(x)$ for $s<f_P(x)$ and $P>0$ for $s>f_P(x)$;
\item[(ii)] the interior domain of $M_P$ is $\Omega_P=(\Omega\setminus T)\cup\{x+s\nu(x):-\delta<s<f_P(x)\}$, its outward unit normal is $\nu_P=\overline\nabla P/|\overline\nabla P|$, and its second fundamental form
 $h_P=d\nu_P$ is the restriction of $\overline\nabla^2P/|\overline\nabla P|$ to $TM_P$.
\end{enumerate}
\end{lemma}

\begin{proof}
Let $\rho$ be the signed distance to $\Sigma$, positive outside $\Omega$, and fix $\delta>0$ so small that $\Phi(x,s)=x+s\nu(x)$ is a diffeomorphism of $\Sigma\times(-2\delta,2\delta)$ onto a neighbourhood $T_{2\delta}$ of
$\Sigma$, on which $\rho$ is smooth, $|\overline\nabla\rho|=1$ and $\rho\circ\Phi(x,s)=s$.

\emph{Polynomials.} Let $\chi\in C^\infty_c(T_{2\delta})$ equal $1$ on $\overline T$. By the Weierstrass approximation theorem for a function together with its derivatives~\cite{Nachbin1949,Wannebo2004,Fellhauer2016},
the polynomials are dense in $C^3(Q)$ for every closed cube $Q\supset\overline T$; so for every $\xi>0$ there is a polynomial $P_0$ with $\|P_0-\chi\rho\|_{C^3(Q)}<\xi$, hence $\|P_0-\rho\|_{C^3(\overline T)}<\xi$.
Then every $P\in\mathbb B_d$ satisfies $\|P-\rho\|_{C^3(\overline T)}<2\xi$. (The $C^3(\overline T)$-norm is a norm on $\mathbb R_d[x]$, since a polynomial vanishing on an open set vanishes identically; so $\mathbb B_d$
is an open ball.) Choose $\xi$ as small as the following paragraph requires.

\emph{(i)} Put $\omega=(P-\rho)\circ\Phi$, so that $P(\Phi(x,s))=s+\omega(x,s)$ and $\|\omega\|_{C^3}\le C_\Phi\|P-\rho\|_{C^3(\overline T)}<2C_\Phi\xi$, where $C_\Phi$ depends only on $\Phi$. For $\xi$ small,
$\|\omega\|_{C^1}\le\frac12$ and $\|\omega\|_\infty<\delta/2$. Then $\partial_s(s+\omega)\ge\frac12$, so for each $x$ the function $s\mapsto s+\omega(x,s)$ is strictly increasing and has a unique zero
$f_P(x)\in(-\delta/2,\delta/2)$, with the stated signs of $P$ on both sides. By the implicit function theorem $f_P$ is smooth, and differentiating $f_P(x)=-\omega(x,f_P(x))$ up to order three gives
$\|f_P\|_{C^3}\le C\|\omega\|_{C^3}$ with $C$ independent of $P$. Taking $\xi$ so small that this is $<\varepsilon$, we get $\|f_P\|_{C^3}<\varepsilon$, and $M_P=\Phi(\operatorname{graph}f_P)$ is a smooth closed embedded
surface, connected as a graph over $\Sigma$. Also $|\overline\nabla P-\overline\nabla\rho|\le2\xi\le\frac12$, so $\overline\nabla P\ne0$ on $\overline T$.

\emph{(ii)} Since $\Omega\setminus T=\{\rho\le-\delta\}\cap\Omega$ and $|f_P|<\delta/2$, the set $\Omega_P$ equals $(\Omega\cap\{\rho<-\delta/2\})\cup\{x+s\nu(x):-\delta<s<f_P(x)\}$, a union of two open sets; likewise
$\Omega_P'=\bigl(\mathbb R^3\setminus(\overline\Omega\cup T)\bigr)\cup\{x+s\nu(x):f_P(x)<s<\delta\}$ is open (near $\partial T$ it agrees with $\mathbb R^3\setminus\overline\Omega$). They are disjoint, nonempty, and
$\mathbb R^3\setminus M_P=\Omega_P\sqcup\Omega_P'$. By the Jordan--Brouwer theorem $\mathbb R^3\setminus M_P$ has exactly two components, one bounded; so the bounded set $\Omega_P$ is the interior domain. Near $M_P$
it is $\{P<0\}$ by (i), and $M_P$ is a regular level set of $P$, so its outward normal is $\overline\nabla P/|\overline\nabla P|$, which points towards $\{P>0\}$. The formula for $h_P$ is the standard one for level sets: for
tangent $v$, $d\nu_P(v)$ is the tangential part of $\overline\nabla^2P\,v/|\overline\nabla P|$.
\end{proof}

\paragraph{Incidence manifolds.}
To show that a generic polynomial surface $M_P$ has only finitely many exceptional directions, we must control which configurations of active points $M_P$ can have as $P$ varies in $\mathbb B$. We encode this in an
\emph{incidence manifold}: the set of all pairs (parameter, configuration) satisfying a given relation. Here the parameter is the polynomial $P$. A configuration consists of $m$ distinct points $p_1,\dots,p_m$ and a
direction $z\in\mathbb S^2$, and the relation is ``each $p_i$ is an active point of $M_P$ for the direction $z$''. If the equations expressing the relation are independent already in the parameter $P$, then the incidence
set is a manifold, and its projection to the space of configurations is a submersion. Together with Sard's theorem, this lets us show that, for generic $P$, the bad configurations (\Cref{lem:patterns}) occur only for finitely
many directions (proof of \Cref{prop:generic}).

For a point $p\in\mathbb R^3$ and an integer $s\ge0$, the \emph{$s$-jet} $j^s_pf$ of a smooth function $f$ at $p$ is its Taylor polynomial of order $s$ at $p$, that is, the collection of all partial derivatives of $f$ at $p$
of order $\le s$. For example, the $1$-jet is $\bigl(f(p),\overline\nabla f(p)\bigr)$. The jets at $p$ form the vector space $J^s_p=\mathbb R[x]/\mathfrak m_p^{s+1}$, where $\mathfrak m_p$ is the ideal of polynomials vanishing at $p$.

\begin{lemma}[Prescribing jets]\label{lem:jets}
Let $p_1,\dots,p_m\in\mathbb R^3$ be distinct, $s\ge0$ and $d\ge m(s+1)-1$. Then the map
\[
 \mathbb R_d[x]\longrightarrow J^s_{p_1}\times\dots\times J^s_{p_m},\qquad P\longmapsto\bigl(j^s_{p_1}P,\dots,j^s_{p_m}P\bigr),
\]
is surjective.
\end{lemma}

\begin{proof}
This is Hermite interpolation; see~\cite{Lorentz2000} for a survey in several variables. We give the short construction that also bounds the degree. For $i\ne k$ choose an affine function $\ell_{ik}$ with
$\ell_{ik}(p_k)=0\ne\ell_{ik}(p_i)$ and put $q_i=\prod_{k\ne i}\ell_{ik}^{\,s+1}$, a polynomial of degree $(m-1)(s+1)$. Then $q_i$ vanishes to order $s+1$ at every $p_k$, $k\ne i$, and $q_i(p_i)\ne0$, so
multiplication by $q_i$ is bijective on $J^s_{p_i}$ (a unit of the algebra $J^s_{p_i}$). Given target jets $a_i\in J^s_{p_i}$ choose a polynomial $r_i$ of degree $\le s$ whose jet at $p_i$ is $q_i^{-1}a_i$. Then
$P=\sum_iq_ir_i$ has degree $\le(m-1)(s+1)+s=m(s+1)-1$ and $j^s_{p_i}P=a_i$ for all $i$.
\end{proof}

Throughout the rest of this subsection $d\ge\max\{d_0,15\}$, so that \Cref{lem:jets} applies with $s=3$ and $4$ points (hence with $s\le3$ and $m\le4$ points); we put $\mathbb B=\mathbb B_d$, $N=\dim\mathbb R_d[x]$, and for
$P\in\mathbb B$, $\nu_P=\overline\nabla P/|\overline\nabla P|$, which is defined on $\overline T$ by \Cref{lem:poly-surfaces}. A point $p\in M_P$ is \emph{active} for $z$ if $\nu_P(p)=z$. For $p\in T$ the condition $P(p)=0$ says exactly
that $p\in M_P=P^{-1}(0)\cap T$. For $m\ge1$ let
\[
 \operatorname{Conf}_m=\bigl\{(p,z):\ p=(p_1,\dots,p_m)\in T^{\times m},\ p_i\ne p_j\ (i\ne j),\ z\in\mathbb S^2\bigr\},
\]
an open subset of $\mathbb R^{3m}\times\mathbb S^2$, hence a manifold of dimension $3m+2$, and
\[
 Z_m=\bigl\{(P,p,z)\in\mathbb B\times\operatorname{Conf}_m:\ P(p_i)=0,\ \nu_P(p_i)=z\quad(i=1,\dots,m)\bigr\}.
\]
Thus $(P,p,z)\in Z_m$ means that $p_1,\dots,p_m$ are distinct active points of $M_P$ for the direction $z$.

\begin{lemma}[Incidence manifolds]\label{lem:incidence}
For $m\le4$:
\begin{enumerate}
\item[(a)] $Z_m$ is a smooth submanifold (possibly empty) of $\mathbb B\times\operatorname{Conf}_m$ of dimension $N+2$;
\item[(b)] the projection $\pi_m:Z_m\to\operatorname{Conf}_m$, $(P,p,z)\mapsto(p,z)$, is a submersion.
\end{enumerate}
\end{lemma}

\begin{proof}
\emph{The defining equations.} Let $U\subset\mathbb S^2$ be an open set carrying a smooth orthonormal frame $e_1(z),e_2(z)$ of $z^\perp$; it suffices to work over $U$. Since $\nu_P(p_i)=z$ means that $\nabla P(p_i)$ is a
positive multiple of $z$, we have $Z_m\cap\{z\in U\}=\{G=0\}\cap\{\langle\overline\nabla P(p_i),z\rangle>0,\ i\le m\}$, where
\[
 G(P,p,z)=\Bigl(P(p_i),\ \langle\overline\nabla P(p_i),e_1(z)\rangle,\ \langle\overline\nabla P(p_i),e_2(z)\rangle\Bigr)_{i=1}^m\in\mathbb R^{3m}
\]
is a smooth function on $\mathbb B\times\{(p,z)\in\operatorname{Conf}_m:z\in U\}$, an open subset of $\mathbb R_d[x]\times\mathbb R^{3m}\times\mathbb S^2$ of dimension $N+3m+2$.

\emph{The derivative of $G$ in the direction of $P$.} The function $G$ is linear in $P$, so
\[
 \partial_PG(\delta P)=\Bigl(\delta P(p_i),\ \langle\overline\nabla\delta P(p_i),e_1\rangle,\ \langle\overline\nabla\delta P(p_i),e_2\rangle\Bigr)_{i=1}^m .
\]
Since the $p_i$ are distinct and $d\ge2m-1$, \Cref{lem:jets} with $s=1$ lets us prescribe the values and gradients of $\delta P$ at the $p_i$ arbitrarily. Hence $\partial_PG:\mathbb R_d[x]\to\mathbb R^{3m}$ is surjective at every point.

(a) Since $\partial_PG$ is onto, $dG$ is onto at every point, so $0$ is a regular value of $G$. By the implicit function theorem $\{G=0\}$ is a submanifold of codimension $3m$, and the positivity conditions
are open. Thus $Z_m$ is a submanifold of dimension $(N+3m+2)-3m=N+2$.

(b) The tangent space of $Z_m$ at $(P,p,z)$ is $\ker dG$. Given any $(\delta p,\delta z)$, choose by the surjectivity of $\partial_PG$ a $\delta P$ with $\partial_PG(\delta P)=-\partial_{(p,z)}G(\delta p,\delta z)$.
Then $(\delta P,\delta p,\delta z)\in\ker dG$, so $d\pi_m$ is onto.
\end{proof}

\paragraph{The exceptional configurations.}
By \Cref{lem:classification}, a direction is not admissible exactly when one of the patterns (1)--(6) occurs, and each pattern imposes two independent conditions on the two-parameter family of directions. We now make this
precise: in the incidence manifold $Z_m$ of \Cref{lem:incidence} each pattern defines a submanifold of codimension two, hence of dimension $N$, the dimension of the parameter space $\mathbb B$. Together with Sard's
theorem this will give finitely many exceptional directions for generic $P$.

For $(P,p,z)\in Z_m$ and $i\le m$ we use the following functions. Since $\nu_P(p_i)=z$, the tangent plane of $M_P$ at $p_i$ is $z^\perp$; let $S_i$ be the restriction of $\overline\nabla^2P(p_i)$ to $z^\perp$ and
$D_i=\det S_i$ (computed in an orthonormal basis of $z^\perp$). By \Cref{lem:poly-surfaces}(ii),
\[
 h_P(p_i)=\frac{S_i}{|\overline\nabla P(p_i)|},\qquad K(p_i)=\frac{D_i}{|\overline\nabla P(p_i)|^2},\qquad H(p_i)=\frac{\operatorname{tr}S_i}{|\overline\nabla P(p_i)|}.
\]
Thus $p_i$ is a flat point of $M_P$ if and only if $S_i=0$. Let $Z^\sharp_m\subset Z_m$ be the open subset where none of $S_1,\dots,S_m$ vanishes; by \Cref{lem:incidence} it is a manifold of dimension $N+2$ and
the projection to $\operatorname{Conf}_m$ is a submersion on it. Let $(P,p,z)\in Z^\sharp_m$ with $D_i=0$. Then $S_i\ne0$ has the simple eigenvalue $0$ and the eigenvalue $\lambda_*=\operatorname{tr}S_i\ne0$, which
may have either sign. Since $0$ is the eigenvalue of smaller modulus, the two eigenvalues remain distinct on a neighbourhood of $\{D_i=0\}$ in $Z^\sharp_m$, and there the unit eigenvector $e_i\in z^\perp$ of the eigenvalue
closer to $0$ exists, is unique up to sign, and is locally a smooth function. We put
\[
 c_i=\frac{\partial^3_{e_i}P(p_i)}{|\overline\nabla P(p_i)|},
\]
defined up to sign; whether $c_i$ vanishes is well defined. Finally, for $i\ne j$ let $\mathsf e_{ij}=\langle p_i-p_j,z\rangle$ be the height difference; it is a function on $\operatorname{Conf}_m$.

\begin{lemma}[Exceptional configurations]\label{lem:patterns}
For $k=1,\dots,6$ let $Z^{(k)}\subset Z^\sharp_m$, with $m$ as in \Cref{lem:classification}, be the set of configurations exhibiting pattern $(k)$ of that lemma, that is, defined by the following equations:
\begin{center}
\begin{tabular}{@{}lll@{}}
$Z^{(1)}$ & $m=1$ & $D_1=0,\ c_1=0$\\
$Z^{(2)}$ & $m=2$ & $D_1=D_2=0$\\
$Z^{(3)}$ & $m=2$ & $D_1=0,\ \mathsf e_{12}=0$\\
$Z^{(4)}$ & $m=3$ & $D_1=0,\ \mathsf e_{23}=0$\\
$Z^{(5)}$ & $m=3$ & $\mathsf e_{12}=\mathsf e_{13}=0$\\
$Z^{(6)}$ & $m=4$ & $\mathsf e_{12}=\mathsf e_{34}=0$
\end{tabular}
\end{center}
Then:
\begin{enumerate}
\item[(a)] if $D_i=0$, then $p_i$ is a parabolic point of $M_P$ and $c_i=\pm c_3(p_i)$; in particular $p_i$ is a cusp point if and only if $c_i=0$;
\item[(b)] each $Z^{(k)}$ is a smooth submanifold of $Z^\sharp_m$ of codimension two; since $\dim Z^\sharp_m=N+2$, it has dimension $N$ if it is nonempty.
\end{enumerate}
\end{lemma}

\begin{proof}
(a) If $D_i=0$ then $h_P(p_i)$ has the eigenvalue $0$, so $K(p_i)=0$, and $p_i$ is parabolic; since $S_i\ne0$, $\ker h_P(p_i)$ is the line spanned by $e=e_i$. Near $p_i$ write $M_P$ as a graph
$v\mapsto p_i+v+w(v)z$ over $z^\perp$ with $w(0)=0$, $\nabla w(0)=0$, and let $\gamma(t)=p_i+te+w(te)z$, so that $P(\gamma(t))=0$. Differentiating twice and three times with respect to $t$ at $t=0$, and using $\gamma'(0)=e$,
$\overline\nabla P(p_i)=|\overline\nabla P(p_i)|z$,
\[
 0=S_i(e,e)+|\overline\nabla P|\,w''(0),\qquad 0=\partial_e^3P+3\overline\nabla^2P(e,w''(0)z)+|\overline\nabla P|\,w'''(0),
\]
where $w''(0)$ and $w'''(0)$ denote the derivatives of $t\mapsto w(te)$. Since $S_i(e,e)=0$, we get $w''(0)=0$ and $w'''(0)=-\partial_e^3P(p_i)/|\overline\nabla P(p_i)|$. As $F_z\circ\gamma=-\langle p_i,z\rangle-w(te)$,
this gives $(F_z\circ\gamma)'''(0)=c_i$. Nothing here depends on the sign of $\lambda_*$.

(b) \emph{Two kinds of tangent vectors.} Fix $\zeta=(P,p,z)\in Z^\sharp_m$.
\begin{enumerate}
\item[(V1)] \emph{Variations of $P$ alone.} By \Cref{lem:jets} with $s=3$ there is, for each $i$, a $\delta P\in\mathbb R_d[x]$ whose $3$-jet at $p_k$ vanishes for $k\ne i$, and whose $3$-jet at $p_i$ is
 $\tfrac12A(x-p_i)^{2}+\tfrac16\Xi(x-p_i)^{3}$ for prescribed symmetric tensors $A,\Xi$ (zero value and gradient). Since $\delta P(p_k)=0$ and $\overline\nabla\delta P(p_k)=0$ for all $k$, we have $\partial_PG(\delta P)=0$
 in the notation of the proof of \Cref{lem:incidence}, so $(\delta P,0,0)\in T_\zeta Z^\sharp_m$. It leaves $p,z$ (hence all $\mathsf e_{kl}$) unchanged, leaves $S_k$, $D_k$ and $c_k$ unchanged for $k\ne i$, and changes
 $S_i$, $D_i$ and $c_i$ as follows: $\delta S_i=A|_{z^\perp}$. Suppose $D_i=0$, let $e=e_i$ be a null vector of $S_i$ and $e^\perp$ the unit vector of $z^\perp$ orthogonal to $e$. In the basis $(e^\perp,e)$ we have
 $S_i=\operatorname{diag}(\lambda_*,0)$ and $\operatorname{adj}(S_i)=\operatorname{diag}(0,\lambda_*)$, so
 \[
 \delta D_i=\operatorname{tr}\bigl(\operatorname{adj}(S_i)\,A|_{z^\perp}\bigr)=\lambda_*A(e,e).
 \]
 If $A|_{z^\perp}=a\,e\otimes e$, the null direction does not change to first order ($\delta e=-\lambda_*^{-1}A(e^\perp,e)e^\perp=0$), and $\delta|\overline\nabla P|=\langle z,\overline\nabla\delta P(p_i)\rangle=0$, so
 $\delta c_i=\Xi(e,e,e)/|\overline\nabla P(p_i)|$. (Both formulas hold for either sign of $\lambda_*$.)
\item[(V2)] \emph{Variations of the configuration.} By \Cref{lem:incidence}(b), every $(\delta p,\delta z)$ is the image of some $(\delta P,\delta p,\delta z)\in T_\zeta Z^\sharp_m$. For such a vector
 $\delta\mathsf e_{ij}=\langle\delta p_i-\delta p_j,z\rangle+\langle p_i-p_j,\delta z\rangle$; in particular, for $\delta z=0$ and $\delta p_i=z$, $\delta p_k=0$ ($k\ne i$), we get $\delta\mathsf e_{ij}=1$ and
 $\delta\mathsf e_{ji}=-1$, and $\delta\mathsf e_{kl}=0$ if $i\notin\{k,l\}$.
\end{enumerate}

\emph{Independence.} It suffices to show that at every point of $Z^{(k)}$ the two defining functions $(\Theta_1,\Theta_2)$ have linearly independent differentials on $T_\zeta Z^\sharp_m$; then $Z^{(k)}$ is locally a
regular level set, of codimension two. (For $k=1$, $c_1$ is defined near $\{D_1=0\}$ up to sign, which suffices locally.) We exhibit two tangent vectors on which $(d\Theta_1,d\Theta_2)$ has an invertible matrix;
all points are distinct and, whenever $D_i=0$, $\lambda_*\ne0$ by the discussion before the lemma.
\begin{center}
\begin{tabular}{@{}lp{6.0cm}c@{}}
$k$ & vectors & matrix of $(d\Theta_1,d\Theta_2)$\\ \hline
1 & (V1) at $p_1$ with $(A,\Xi)=(a\,e\otimes e,0)$ and with $(0,\tau e^{\otimes3})$ & $\begin{pmatrix}\lambda_*a&0\\0&\tau/|\overline\nabla P|\end{pmatrix}$\\[2mm]
2 & (V1) at $p_1$ with $A=a\,e_1\otimes e_1$ and at $p_2$ with $A=a\,e_2\otimes e_2$ & $\begin{pmatrix}\lambda_*a&0\\0&\lambda_*'a\end{pmatrix}$\\[2mm]
3, 4 & (V1) at $p_1$ with $A=a\,e\otimes e$, and (V2) with $\delta p_1=z$ ($k=3$) or $\delta p_2=z$ ($k=4$) & $\begin{pmatrix}\lambda_*a&*\\0&1\end{pmatrix}$\\[2mm]
5 & (V2) with $\delta p_1=z$, and with $\delta p_2=z$ & $\begin{pmatrix}1&-1\\1&0\end{pmatrix}$\\[2mm]
6 & (V2) with $\delta p_1=z$, and with $\delta p_3=z$ & $\begin{pmatrix}1&0\\0&1\end{pmatrix}$
\end{tabular}
\end{center}
Here $\lambda_*'=\operatorname{tr}S_2\ne0$ in row 2, and in the rows with $*$ the entry is the (untracked) change of $D_1$ along the second vector. Since $\dim Z^\sharp_m=N+2$, each $Z^{(k)}$ has dimension $N$.
\end{proof}

For $k=1,\dots,6$ let $\pi^{(k)}:Z^{(k)}\to\mathbb B$, $(P,p,z)\mapsto P$, be the projection, and for $P\in\mathbb B$ let $Z^{(k)}_P=\{(p,z):(P,p,z)\in Z^{(k)}\}$ be the fibre over $P$: the set of exceptional
configurations of the pattern $k$ on the single surface $M_P$. The next lemma is where we use that $M_P$ is a polynomial surface.

\begin{lemma}[Finiteness of exceptional configurations]\label{lem:finite-fibres}
Let $1\le k\le6$ and $P\in\mathbb B$.
\begin{enumerate}
\item[(a)] There are a real algebraic set $A$ (the common zero set of finitely many real polynomials) and a relatively open subset $U\subset A$ such that $Z^{(k)}_P$ is the image of $U$ under the projection to the
 coordinates $(p,z)$. For $k\ne1$ the coordinates of $A$ are exactly $(p,z)$ and the projection is the identity; for $k=1$ there is one more vector $e\in\mathbb R^3$, and the projection is at most two-to-one.
\item[(b)] If $P$ is a regular value of $\pi^{(k)}$, then $Z^{(k)}_P$ is finite.
\end{enumerate}
\end{lemma}

\begin{proof}
(a) Let $A$ be the set of $(p,z)\in\mathbb R^{3m}\times\mathbb R^3$ with
\[
 |z|^2=1,\qquad P(p_i)=0,\qquad\overline\nabla P(p_i)\times z=0\quad(i=1,\dots,m),
\]
together with the equations of the pattern: $D_i=0$ and $\mathsf e_{ij}=0$ are polynomial, because $D_i=z^{\mathsf T}\operatorname{adj}\bigl(\overline\nabla^2P(p_i)\bigr)z$ for $|z|=1$. For $k=1$ we add the unknown $e\in\mathbb R^3$ and the equations
\[
 |e|^2=1,\quad\langle e,z\rangle=0,\quad\overline\nabla^2P(p_1)e-\langle\overline\nabla^2P(p_1)e,z\rangle z=0,\quad\partial_e^3P(p_1)=0,
\]
which say that $e$ spans $\ker S_1$ (a line wherever $S_1\ne0$) and $c_1=0$; they imply $D_1=0$. Let $U\subset A$ be the open subset where $p_i\in T$, $p_i\ne p_j$ for $i\ne j$, $\langle\overline\nabla P(p_i),z\rangle>0$, and
$S_i\ne0$ for all $i\le m$. For $p_i\in T$ we have $\overline\nabla P(p_i)\ne0$, so $\overline\nabla P(p_i)\times z=0$ means $\nu_P(p_i)=\pm z$, and the inequality selects $\nu_P(p_i)=z$. Thus $U$ projects onto $Z^{(k)}_P$; on $U$ the vector $e$ is
determined up to sign by $(p,z)$.

(b) Since $\dim Z^{(k)}=N=\dim\mathbb B$ (\Cref{lem:patterns}(b)) and $P$ is a regular value, $\pi^{(k)}$ is a local diffeomorphism at each point of the fibre, so $Z^{(k)}_P$ is discrete; hence so is $U$. A point of
$U$ that is isolated in $U$ is isolated in $A$, because $U$ is open in $A$, so it is a connected component of $A$. A real algebraic set has finitely many connected components~\cite{Whitney1957,Milnor1964}, so $U$, and
therefore $Z^{(k)}_P$, is finite. (Discreteness alone would not suffice: the points of the fibre could accumulate where two of the $p_i$ come together or where a $p_i$ approaches the boundary of $T$. This is where we
use that $M_P$ is a polynomial surface.)
\end{proof}

\begin{remark}\label{rem:patterns-cover}
Let $P\in\mathbb B$ be such that $M_P$ has no flat point, and let $z_0$ be a direction that is not admissible for $M_P$. By \Cref{lem:classification}(b), one of the patterns (1)--(6) occurs: there are $m$ distinct active
points $p_1,\dots,p_m$ of $z_0$ satisfying the conditions of the pattern. Since $M_P\subset T$, since no $S_i$ vanishes, and by \Cref{lem:patterns}(a) for the cusp condition, this means that $(P,p,z_0)\in Z^{(k)}$ for the
corresponding $k$. So $z_0$ is the last coordinate of a point of some fibre $Z^{(k)}_P$.
\end{remark}

\begin{proposition}[Genericity]\label{prop:generic}
Let $\Sigma$ be a smooth closed connected embedded surface and $\varepsilon>0$. There is $P\in\mathbb B$ such that $\Sigma'=M_P=\{x+f(x)\nu(x):x\in\Sigma\}$, with $\|f\|_{C^3}<\varepsilon$, satisfies \Gs.
Moreover $\Sigma'$ is a union of connected components of the real algebraic set $P^{-1}(0)$.
\end{proposition}

\begin{proof}
Let $\delta,d_0,P_0,\xi$ be as in \Cref{lem:poly-surfaces}, and fix $d\ge\max\{d_0,15\}$ as above; $\mathbb B=\mathbb B_d$.

\emph{No flat points.} Let $Z^{(0)}=\{(P,p,z)\in Z_1:S_1=0\}$. By (V1) with $\Xi=0$ and $A|_{z^\perp}$ arbitrary, $\delta S_1=A|_{z^\perp}$, so $S_1$ is a submersion from $Z_1$ to the rank-$3$ bundle of symmetric
forms on $z^\perp$ (in a local orthonormal frame; the vanishing of $S_1$ does not depend on the frame). Hence $Z^{(0)}$ is a submanifold of dimension $\dim Z_1-3=N-1<N=\dim\mathbb B$, and its projection to $\mathbb B$ is a
null set. For $P$ outside it, $M_P$ has no flat point: every $p\in M_P$ is active for its own normal, that is, $(P,p,\nu_P(p))\in Z_1$. In particular every configuration of active points of $M_P$ lies in $Z^\sharp_m$.

\emph{Choice of $P$.} Each $Z^{(k)}$ and $\mathbb B$ have dimension $N$ (\Cref{lem:patterns}(b)). By Sard's theorem~\cite[Chapter~1, \S7]{GuilleminPollack1974} the regular values of each $\pi^{(k)}$ have full measure
in $\mathbb B$; hence there is a $P\in\mathbb B$ outside the null set of the previous paragraph that is a regular value of all six projections. Fix such a $P$ and put $\Sigma'=M_P$. By \Cref{lem:poly-surfaces}, $\Sigma'$ is a smooth closed
connected embedded normal graph $\{x+f(x)\nu(x)\}$ with $\|f\|_{C^3}<\varepsilon$, and it has no flat point. Each fibre $Z^{(k)}_P$ is finite by \Cref{lem:finite-fibres}(b). Let $\mathcal P'\subset\mathbb S^2$ be the (finite) set of
all directions $z$ occurring in the fibres $Z^{(k)}_P$, $k=1,\dots,6$, and put $\mathcal P_0=\mathcal P'\cup(-\mathcal P')$, a finite symmetric set. Let $z_0\notin\mathcal P_0$. No active point of $z_0$ is a cusp point, since
otherwise $(p_1,z_0)\in Z^{(1)}_P$ for that point $p_1$ (\Cref{lem:patterns}(a)); so $\nu_P^{-1}(z_0)$ is finite by \Cref{lem:isolated}. If $z_0$ were not admissible, \Cref{rem:patterns-cover} would put $z_0$ in $\mathcal P'$.
Hence every $z_0\notin\mathcal P_0$ is admissible. The bound $\sup_{z\notin\mathcal P_0}\#\nu_P^{-1}(z)<\infty$ is \Cref{lem:uniform} below; so $\Sigma'$ satisfies \Gs.

\emph{Algebraic structure.} $M_P=P^{-1}(0)\cap T$ is open in $P^{-1}(0)$ because $T$ is open, and closed because it is compact; so it is a union of connected components of $P^{-1}(0)$.
\end{proof}

\begin{lemma}[Uniform finiteness]\label{lem:uniform}
In \Cref{prop:generic}, $\sup_{z\notin\mathcal P_0}\#\nu_P^{-1}(z)<\infty$.
\end{lemma}

\begin{proof}
$M_P$ is a union of connected components of the real algebraic set $P^{-1}(0)$, which are finitely many and semialgebraic~\cite[\S2.4]{BCR}. The set
$X=\{(x,z)\in M_P\times\mathbb S^2:\overline\nabla P(x)\times z=0,\ \langle\overline\nabla P(x),z\rangle>0\}$, the graph of the Gauss map, is semialgebraic, and so is its projection $\pi:X\to\mathbb S^2$. By Hardt's
theorem~\cite{Hardt1980}, \cite[\S9.3]{BCR}, there is a finite partition of $\mathbb S^2$ into semialgebraic sets $Y_i$ over each of which $\pi$ is semialgebraically trivial, so the fibres over a given $Y_i$ are
homeomorphic, and in particular have the same cardinality. Fibres over $z\notin\mathcal P_0$ are finite (\Cref{lem:isolated}, as in the proof of \Cref{prop:generic}). Every $z\notin\mathcal P_0$ lies in some $Y_i$ that
contains a point outside $\mathcal P_0$, and the fibres over such a $Y_i$ all have the (finite) cardinality of the fibre over that point; take the maximum over the finitely many such $Y_i$.
\end{proof}

\subsection{Local structure of the sweep}\label{subsec:local}

The next lemma is the Whitney fold normal form~\cite{Whitney1955} for the Gauss map, combined with the birth--death of critical points of the height function~\cite{BanchoffGaffneyMcCrory1982,BruceGiblin1992};
we include a proof in the form needed below, in which the sign of $H(x_0)$ is kept track of.

\begin{lemma}[Folds]\label{lem:fold}
Let $\Sigma$ have no flat point, let $x_0$ be a fold point for $z_0=\nu(x_0)$, and put $t_*=\langle x_0,z_0\rangle$. There are a neighbourhood $U$ of $x_0$ in $\Sigma$, a neighbourhood
$\Wn$ of $z_0$ and a smooth function $\vartheta:\Wn\to\mathbb R$ with $\vartheta(z_0)=0$, $d\vartheta(z_0)\ne0$, such that for $z\in\Wn$:
\begin{itemize}
\item if $\vartheta(z)>0$, no point of $U$ has $\nu=z$;
\item if $\vartheta(z)=0$, exactly one point of $U$ has $\nu=z$, and it is a parabolic point;
\item if $\vartheta(z)<0$, exactly two points of $U$ have $\nu=z$, depending smoothly on $z$: if $H(x_0)>0$, a birth $q_z$ and a saddle $s_z$, with $\langle q_z,z\rangle>\langle s_z,z\rangle$; if $H(x_0)<0$, a
 saddle $s_z$ and a cap $m_z$, with $\langle s_z,z\rangle>\langle m_z,z\rangle$.
\end{itemize}
Both heights tend to $t_*$ as $z\to z_0$, and no point of $U$ has $\nu=-z$ for $z\in\Wn$ (after shrinking).
\end{lemma}

\begin{proof}
Choose coordinates $(\theta,\phi)$ on $\Sigma$ near $x_0$ with $x_0=(0,0)$, $\partial_\theta|_{x_0}=e$ (a unit vector spanning $\ker h$) and $\partial_\phi|_{x_0}$ the unit eigenvector for $\kappa=H(x_0)$. Let
$x(\theta,\phi)\in\mathbb R^3$ be the position of the point with coordinates $(\theta,\phi)$ and put
\[
 F(\theta,\phi,z)=-\langle x(\theta,\phi),z\rangle,
\]
so that $F(\cdot,\cdot,z)$ is the height function $F_z$ in these coordinates; we use the same formula for $z$ in a neighbourhood of $z_0$ in $\mathbb R^3$ and restrict to $z\in\mathbb S^2$ at the end. Since $\ker h$ is spanned
by $e$ and the other eigenvalue is $\kappa=H(x_0)\ne0$, at $(0,0,z_0)$ we have
\begin{equation}\label{eq:fold-hessian}
 F_{\theta\theta}=F_{\theta\phi}=0,\qquad F_{\phi\phi}=\kappa=H(x_0)\ne0 .
\end{equation}
Only $\kappa\ne0$ is used in what follows, except in the last paragraph, where the sign of $\kappa$ decides the type of the two critical points.

By the implicit function theorem there are neighbourhoods $N$ of $(0,z_0)$ and $J$ of $0$ and a smooth function $V:N\to J$ with $V(0,z_0)=0$ such that, for $(\theta,z)\in N$, $V(\theta,z)$ is the unique solution $\phi\in J$ of
\[
 F_\phi(\theta,\phi,z)=0 .
\]
Put $\bar F(\theta,z):=F(\theta,V(\theta,z),z)$ and write $\bar F_\theta=\partial_\theta\bar F$. Then $\bar F_\theta(\theta,z)=F_\theta(\theta,V(\theta,z),z)$ (the $V_\theta$-term drops because $F_\phi=0$ there). By uniqueness,
$(\theta,\phi)$ is a critical point of $F(\cdot,\cdot,z)$, that is $F_\theta=F_\phi=0$, if and only if
\begin{equation}\label{eq:fold-critical}
 \phi=V(\theta,z)\quad\text{and}\quad\bar F_\theta(\theta,z)=0 .
\end{equation}
Taylor's formula in $\phi$ about $V$, with $F_\phi(\theta,V,z)=0$, gives
\[
 F=\bar F(\theta,z)+(\phi-V)^2R_1(\theta,\phi,z),\qquad R_1=\int_0^1(1-s)\,F_{\phi\phi}\bigl(\theta,V+s(\phi-V),z\bigr)\,ds ,
\]
with $R_1$ smooth. By~\eqref{eq:fold-hessian}, $R_1(0,0,z_0)=\tfrac12F_{\phi\phi}(0,0,z_0)=\tfrac12H(x_0)\ne0$, so $R_1$ has the sign of $H(x_0)$ near $(0,0,z_0)$. At $\phi=V$ we have $F_{\phi\phi}=2R_1$. Differentiating
$F_\phi(\theta,V,z)=0$ in $\theta$ gives $V_\theta=-F_{\theta\phi}/F_{\phi\phi}$; in particular $V_\theta(0,z_0)=0$ by~\eqref{eq:fold-hessian}. Hence
\begin{equation}\label{eq:fold-schur}
 \bar F_{\theta\theta}=F_{\theta\theta}+F_{\theta\phi}V_\theta=F_{\theta\theta}-\frac{F_{\theta\phi}^2}{F_{\phi\phi}} .
\end{equation}
Critical points of $F(\cdot,\cdot,z)$ near $x_0$, for $z$ near $z_0$, have $\nu=+z$: they have $\nu=\pm z$, and $\nu$ is close to $\nu(x_0)=z_0$ by continuity, so $\nu=-z$ (near $-z_0$) is impossible. At such a
point the Hessian of $F(\cdot,\cdot,z)$ is the second fundamental form $h$ in the chart. By the Schur complement identity~\cite{HornZhang2005} and~\eqref{eq:fold-schur} it is congruent to
\[
 \begin{bmatrix}F_{\theta\theta}&F_{\theta\phi}\\F_{\theta\phi}&F_{\phi\phi}\end{bmatrix}\sim\begin{bmatrix}F_{\theta\theta}-F_{\theta\phi}^2/F_{\phi\phi}&0\\0&F_{\phi\phi}\end{bmatrix}
 =\begin{bmatrix}\bar F_{\theta\theta}&0\\0&2R_1\end{bmatrix}.
\]
So $\sgn K=\sgn(\bar F_{\theta\theta})\sgn(R_1)$, and the index is the number of negative entries of $\operatorname{diag}(\bar F_{\theta\theta},2R_1)$ (the trace is not preserved by congruence and is not used).

At $(\theta,z)=(0,z_0)$ we have $\bar F_\theta=0$, because $x_0$ is critical for $F_{z_0}$ and by~\eqref{eq:fold-critical}, and $\bar F_{\theta\theta}=0$ by~\eqref{eq:fold-schur} and~\eqref{eq:fold-hessian}. Moreover
$\bar F(\theta,z_0)=F_{z_0}(\gamma(\theta))$ for $\gamma(\theta)=(\theta,V(\theta,z_0))$, with $\gamma'(0)=(1,V_\theta(0,z_0))=e$, so
\[
 \bar F_{\theta\theta\theta}(0,z_0)=(F_{z_0}\circ\gamma)'''(0)=c_3(x_0)\ne0 .
\]
Reflecting $\theta$, we may assume $c_3(x_0)>0$. Moreover $\bar F_{\theta z}(0,z_0)\ne0$: for $\delta z\in z_0^\perp$,
\[
 \partial_{\delta z}\bar F_\theta(0,z_0)=-\langle x_\theta,\delta z\rangle-\langle x_{\theta\phi},z_0\rangle\,\partial_{\delta z}V=-\langle x_\theta,\delta z\rangle ,
\]
because $\langle x_{\theta\phi},z_0\rangle=-F_{\theta\phi}=0$ by~\eqref{eq:fold-hessian}; and $\delta z=e=x_\theta(0)\in z_0^\perp$ gives $\partial_e\bar F_\theta(0,z_0)=-1$.

Since $\bar F_{\theta\theta\theta}(0,z_0)>0$, the implicit function theorem gives a smooth $\theta_0(z)$ with $\theta_0(z_0)=0$ and $\bar F_{\theta\theta}(\theta_0(z),z)=0$. Put $\vartheta(z)=\bar F_\theta(\theta_0(z),z)$. Then
$\vartheta(z_0)=0$, and, differentiating and using $\bar F_{\theta\theta}(\theta_0(z),z)=0$, $d\vartheta(z_0)=\bar F_{\theta z}(0,z_0)\ne0$. By Taylor's formula in $\theta$ about $\theta_0(z)$,
\[
 \bar F_\theta(\theta,z)=\vartheta(z)+(\theta-\theta_0(z))^2R_2(\theta,z),\qquad R_2=\int_0^1(1-s)\,\bar F_{\theta\theta\theta}\bigl(\theta_0+s(\theta-\theta_0),z\bigr)\,ds>0 ,
\]
with $R_2$ smooth. Therefore, by~\eqref{eq:fold-critical}, $F(\cdot,\cdot,z)$ has no critical point near $x_0$ if $\vartheta>0$; a single one, at $\theta_0(z)$, with $\bar F_{\theta\theta}=0$ (a parabolic point) if $\vartheta=0$; and
two, at $\theta_-<\theta_0<\theta_+$, smooth in $z$, if $\vartheta<0$.

Since $\bar F_{\theta\theta\theta}>0$, $\bar F_{\theta\theta}(\cdot,z)$ is strictly increasing and vanishes at $\theta_0(z)$, so $\bar F_{\theta\theta}>0$ at $\theta_+$ and $\bar F_{\theta\theta}<0$ at $\theta_-$. Since $\bar F_\theta<0$ on
$(\theta_-,\theta_+)$, $\bar F(\theta_+,z)-\bar F(\theta_-,z)=\int_{\theta_-}^{\theta_+}\bar F_\theta\,d\theta<0$. The height of a critical point is $-F=-\bar F$, so \emph{the point at $\theta_+$ is the higher one, whatever the sign of $H(x_0)$.}
Finally the signatures of $\operatorname{diag}(\bar F_{\theta\theta},2R_1)$: if $R_1>0$ ($H(x_0)>0$) they are $(+,+)$ at $\theta_+$, a birth, and $(-,+)$ at $\theta_-$, a saddle; if $R_1<0$ ($H(x_0)<0$) they are $(+,-)$ at
$\theta_+$, a saddle, and $(-,-)$ at $\theta_-$, a cap. Heights are continuous in $(x,z)$, which gives the assertion on heights.
\end{proof}

We call a fold with $H(x_0)>0$ a \emph{$(0,1)$-fold} and one with $H(x_0)<0$ a \emph{$(1,2)$-fold}, after the indices of the two points it creates.

\begin{lemma}[Local structure]\label{lem:local}
Assume \Gs\ and let $z_0\notin\mathcal P$; thus $z_0$ and, since $\mathcal P=-\mathcal P$, also $-z_0$ are admissible. Then $\nu^{-1}(\pm z_0)$ is finite, and there is a geodesic ball $\Wn$ around $z_0$, of radius less than $\pi/2$, such that:
\begin{enumerate}
\item[(i)] each regular active point $x$ of $z_0$ has a smooth branch $p_x:\Wn\to\Sigma$ with $\nu(p_x(z))=z$ and $p_x(z_0)=x$; put $u_x(z)=\langle p_x(z),z\rangle$;
\item[(ii)] in type \textup{(F)}, with $x_0$ the fold point, \Cref{lem:fold} provides $\vartheta$ on $\Wn$ and the curve $\Gamma=\{\vartheta=0\}$ through $z_0$; set $\Wn^{\rm no}=\{\vartheta>0\}$ and
 $\Wn^{\rm two}=\{\vartheta<0\}$, both having $z_0$ in their closure;
\item[(iii)] for $z\in\Wn$ the active points of $z$ are exactly those in (i) and (ii), and, for any prescribed neighbourhood $N$ of the finite set of heights of $\nu^{-1}(\pm z_0)$, the heights of the points of
 $\nu^{-1}(\pm z)$ lie in $N$ after shrinking $\Wn$.
\end{enumerate}
Moreover, if $s\in\mathbb R$ is not a height of a point of $\nu^{-1}(\pm z_0)$, then after shrinking $\Wn$ the level $s$ is a regular level for every $z\in\Wn$.
\end{lemma}

\begin{proof}
\emph{Finiteness.} Since $z_0$ is admissible, no active point is a cusp point, so $\nu^{-1}(z_0)$ is finite by \Cref{lem:isolated}. Since $-z_0$ is also admissible ($\mathcal P=-\mathcal P$), $\nu^{-1}(-z_0)$ is finite as well.

\emph{Branches and the fold chart.} Take pairwise disjoint neighbourhoods $U_x$ of the points $x\in\nu^{-1}(\pm z_0)$; for a regular $x$ choose $U_x$ so that $\nu|_{U_x}$ is a diffeomorphism onto a
neighbourhood of $\nu(x)=\pm z_0$, and for each fold point $y$ of $\nu^{-1}(\pm z_0)$ (at most one with $\nu=z_0$ and at most one with $\nu=-z_0$) let $U_y=U$ be as in \Cref{lem:fold}, applied at $y$ and $\nu(y)$. Since
$\Sigma\setminus\bigcup U_x$ is compact and its image under $\nu$ does not contain $\pm z_0$, after shrinking $\Wn$ we have $\nu^{-1}(\pm\Wn)\subset\bigcup U_x$. Every $z\in\Wn$ has its active points in $\bigcup U_x$; in a
regular $U_x$ with $\nu(x)=z_0$ there is exactly one, $p_x(z)$, and in $U_{x_0}$ they are described by \Cref{lem:fold}. This gives (i)--(iii) for the active points. The same argument at $-z_0$ shows that the inactive points of $z$,
$z\in\Wn$, lie near the finitely many points of $\nu^{-1}(-z_0)$ (in a regular $U_x$ with $\nu(x)=-z_0$ there is exactly one, and in a fold neighbourhood there are at most two). Heights are continuous in $(x,z)$, and the
set $\{(x,z):\nu(x)=\pm z\}$ is closed, which gives the remaining assertions: the heights of the points of $\nu^{-1}(\pm z)$ lie in $N$ for $z$ near $z_0$, and if $s$ is not a height of $\nu^{-1}(\pm z_0)$, it
is not a height of any point of $\nu^{-1}(\pm z)$ for $z$ near $z_0$.
\end{proof}

\section{The component function is a supersolution}\label{sec:super}

Throughout this section $\Sigma=\partial\Omega$ is connected and satisfies \Gs, with exceptional set $\mathcal P$; no sign of $H$ is assumed. We prove that the component function $W$ of \Cref{def:W} is Lipschitz, lies above $u_c$, and satisfies $LW\le\mu^+$.
In \Cref{subsec:D-tools} we collect facts about supersolutions on $\mathbb S^2$ that use no topology. In \Cref{subsec:D-stab} we show that the data entering the cell attachments of \Cref{lem:attach}, namely
the components of the superlevel sets and the feet of the saddles, do not change as $z$ varies near an admissible direction. In \Cref{subsec:D-local} we use this to show that near every admissible direction $W$ is a fixed signed sum of branch heights of births
and saddles, plus at most one correction term coming from a fold or from a tie. \Cref{subsec:D-pieces,subsec:D-super} compute $L$ of these pieces and prove $LW\le\mu^+$.

\subsection{Tools for supersolutions}\label{subsec:D-tools}

Throughout this subsection $\mathcal O\subset\mathbb S^2$ is open, $L=\Delta+2$, and $\sigma$ is the round metric of $\mathbb S^2$. A function $f\in C^0(\mathcal O)$ is a \emph{supersolution} on $\mathcal O$ if
$\int fL\psi\,dz\le0$ for every smooth $\psi\ge0$ with compact support in $\mathcal O$. The branch formula $Lu=H/K$ of \Cref{lem:branch} is the only geometric input of this subsection; the rest uses no topology.
Recall from \Cref{lem:branch} that a saddle branch has $L(-u)=H/|K|$, so that $Lu\le0$ for a saddle branch height $u$ holds exactly where $H\ge0$; for surfaces with $H>0$ every saddle branch height is a smooth supersolution.

\begin{lemma}[Minimum of supersolutions]\label{lem:D-min}
If $f_1,\dots,f_m\in C^2(\mathcal O)$ and $Lf_i\le0$ pointwise, then $\min_if_i$ is a supersolution on $\mathcal O$.
\end{lemma}
\begin{proof}
By induction, it suffices to take $m=2$.
For $f\in C^2(\mathcal O)$ write the $1$-homogeneous extension
\[
 \widehat f(x):=|x|\,f\!\left(\frac{x}{|x|}\right),\qquad
 x\in\widehat{\mathcal O}:=\{x\neq0:\ x/|x|\in\mathcal O\}.
\]
In polar coordinates $\Delta\widehat f=|x|^{-1}Lf(x/|x|)$. Hence $Lf_i\le0$ says
that $\widehat f_i$ is superharmonic on $\widehat{\mathcal O}$. The minimum of two
superharmonic functions is superharmonic
\cite[Section~2.8, property~(iii)]{GT}, and
$\min(\widehat f_1,\widehat f_2)=\widehat f_{\mathrm{min}}$ for $f_{\mathrm{min}}=\min(f_1,f_2)$.
Being continuous and superharmonic, cf.~\cite{AG},
$\widehat f_{\mathrm{min}}$ satisfies $\Delta\widehat f_{\mathrm{min}}\le0$ in $\mathcal D'(\widehat{\mathcal O})$.
Test this with $\Psi(x)=\chi(|x|)\psi(x/|x|)$,
where $\psi\ge0$ is smooth with compact support in
$\mathcal O$ and $\chi\ge0$ is smooth with compact support in $(0,\infty)$.
In polar coordinates,
\[
 \int\widehat f_{\mathrm{min}}\,\Delta\Psi\,dx=\Bigl(\int_0^\infty r\chi(r)\,dr\Bigr)\int_{\mathbb S^2}f_{\mathrm{min}}\,L\psi\,dz ,
\]
so $\int f_{\mathrm{min}}\,L\psi\,dz\le0$, i.e.\ $f_{\mathrm{min}}$ is a supersolution on $\mathcal O$.
(The identity is the computation $\Delta(\chi\psi)=(\chi''+2\chi'/r)\psi+r^{-2}\chi\,\Delta_{\mathbb S^2}\psi$ together with $\int_0^\infty(r^3\chi''+2r^2\chi')\,dr=2\int_0^\infty r\chi\,dr$.)
\end{proof}

\begin{corollary}\label{cor:D-combine}
Let $u_x$ ($x\in X$) be finitely many branch heights on $\mathcal O$ with $Lu_x\le0$ pointwise (for instance saddle branches where $H\ge0$). Then every function of the form $\sum_{x\in X_0}u_x+\min_{F\in\mathcal F}\sum_{x\in F}u_x$, with $X_0\subset X$ and $\mathcal F$ a nonempty finite family of subsets of $X$ (the empty subset is allowed), is a supersolution on $\mathcal O$.
\end{corollary}
\begin{proof}
Each finite sum of the $u_x$ is smooth with $L\le0$; apply \Cref{lem:D-min} and linearity of $L$.
\end{proof}

\Cref{lem:D-min,cor:D-combine} are the way in which a tie of two saddles was treated when $H>0$ (see \Cref{rem:D-ties}). For a surface with $H$ of both signs, $L$ of a saddle height has no sign, and a minimum of two branch heights carries a source term; this is why \Cref{subsec:D-pieces,subsec:D-super} compute $L$ of the correction terms directly and compare the result with $\mu^+$ instead of with $0$.

\begin{lemma}[Removable points]\label{lem:removable}
Let $W$ be Lipschitz on $\mathbb S^2$, $\mathcal P\subset\mathbb S^2$ finite, and $\sigma\ge0$ a finite Borel measure. If $\int WL\psi\le\int\psi\,d\sigma$ for every smooth $\psi\ge0$ supported in
$\mathbb S^2\setminus\mathcal P$, then $LW\le\sigma$ in $\mathcal D'(\mathbb S^2)$. In particular ($\sigma=0$), a Lipschitz function that is a supersolution on $\mathbb S^2\setminus\mathcal P$ satisfies $LW\le0$ on $\mathbb S^2$.
\end{lemma}

\begin{proof}
This is analogous to the classical fact that bounded superharmonic functions
extend across polar sets, in particular across points in dimension two
(see~\cite[Theorem~3.6.1]{Ransford1995} for the Laplacian in the plane, and~\cite{HKM,AG,GT} for general linear elliptic operators);
we include the short direct argument for the operator $L$, Lipschitz $W$ and a nonnegative source.

Let $\psi\ge0$ be smooth on $\mathbb S^2$, $\theta\in C_c^\infty([0,2))$ with $0\le\theta\le1$ and $\theta=1$ on $[0,1]$, and $\chi_\varepsilon=\sum_{p\in\mathcal P}\theta\bigl(d(\cdot,p)/\varepsilon\bigr)$, where $2\varepsilon$ is less than the minimal distance between points of $\mathcal P$, so that the supports are disjoint and $0\le\chi_\varepsilon\le1$.
Then $\psi(1-\chi_\varepsilon)\ge0$ is smooth and vanishes near $\mathcal P$, so the hypothesis applies to it:
$\int W\,L\bigl(\psi(1-\chi_\varepsilon)\bigr)\le\int\psi(1-\chi_\varepsilon)\,d\sigma\le\int\psi\,d\sigma$, where we used $\sigma\ge0$. Hence
\[
 \int WL\psi=\int WL\bigl(\psi(1-\chi_\varepsilon)\bigr)+\int WL(\psi\chi_\varepsilon)\le\int\psi\,d\sigma-\int DW\cdot D(\psi\chi_\varepsilon)+2\int W\psi\chi_\varepsilon ,
\]
where we integrated by parts, which is legitimate because $W$ is Lipschitz and $\psi\chi_\varepsilon$ is smooth. As $\int\chi_\varepsilon=O(\varepsilon^2)$ and $\int|D\chi_\varepsilon|=O(\varepsilon)$ in dimension two, the last two terms are $O(\varepsilon)$
(the constants depend on $\|DW\|_\infty$, $\|W\|_\infty$, $\psi$ and $\#\mathcal P$). Let $\varepsilon\to0$.
\end{proof}

\subsection{Stability of the sweep in \texorpdfstring{$z$}{z}}\label{subsec:D-stab}

The attachments of \Cref{lem:attach} are for a fixed direction. Here we show that the data that enter them, the components of the superlevel sets and the feet of the saddles, do not change as $z$ varies
near an admissible direction. Recall that a level $s$ is regular for $z$ if it is not the height of a point of $\nu^{-1}(\pm z)$; equivalently, the plane $\{\langle x,z\rangle=s\}$ meets $\Sigma$ transversally.

\begin{lemma}[Stability of superlevel sets]\label{lem:window}
Let $\Wn$ be a geodesic ball around $z_0$ and $s$ a level that is regular for every $z\in\Wn$. After shrinking $\Wn$, there are homeomorphisms $\Psi_z$ of $\overline\Omega$, with $(y,z)\mapsto\Psi_z(y)$ continuous on $\overline\Omega\times\Wn$ and $\Psi_{z_0}=\mathrm{id}$, such that
$\Psi_z\bigl(F_s(z_0)\bigr)=F_s(z)$. In particular $\pi_0F_s(z)$ is canonically identified with $\pi_0F_s(z_0)$, and
$\beta_0(F_s(z))$ does not depend on $z\in\Wn$.
\end{lemma}

\begin{proof}
Let $X=\{(x,z)\in\overline\Omega\times\Wn:\langle x,z\rangle\ge s\}$, so that the fibre of the projection $\varpi:X\to\Wn$ over $z$ is $F_s(z)$. Stratify $X$ by the interior of $\Omega$, the boundary $\Sigma$, the hypersurface $\{\langle x,z\rangle=s\}$ inside $\Omega$, and its intersection with $\Sigma$ (a corner stratum). On each stratum $\varpi$ is a submersion: this is automatic on the first three strata (on the third, $x$ can be moved along $z$), and on
the corner stratum it is exactly the statement that the planes $\{\langle x,z\rangle=s\}$ meet $\Sigma$ transversally, that is, that $s$ is regular for every $z\in\Wn$. (A point $x\in\Sigma$ with $\langle x,z\rangle=s$ at which the plane is tangent to $\Sigma$ has $\nu(x)=\pm z$, so it is an active or inactive point of height $s$.) Since $\overline\Omega$ is compact, $\varpi$ is proper.
This is a Whitney stratification: since $\Sigma$ and the planes $\{\langle x,z\rangle=s\}$ meet transversally, $X$ is a manifold with corners of depth at most two,
locally diffeomorphic to $[0,\infty)^k\times\mathbb R^{5-k}$ ($k\le2$), and the stratification of a manifold with corners by depth satisfies Whitney's condition~(b).
By Thom's first isotopy lemma~\cite[Part~I, \S1.5]{GoreskyMacPherson1988}, $\varpi$ is locally trivial, compatibly with the strata. After shrinking $\Wn$ we obtain a trivialization over $\Wn$, which we normalize to be the identity over $z_0$; its restriction to the fibre over $z$ is a homeomorphism $F_s(z_0)\to F_s(z)$, jointly continuous in $(y,z)$.
The extension to a homeomorphism of $\overline\Omega$ is obtained by applying the same lemma to the projection $\overline\Omega\times\Wn\to\Wn$, stratified by the six strata (interior of $\Omega$ and $\Sigma$, each cut by $\{\langle x,z\rangle>s\}$, $\{=s\}$, $\{<s\}$); the argument is the same. (Only the bijection on $\pi_0$ is used below, for which the extension is not needed.)
Finally, a homeomorphism identifies components, and $\Psi_z$ depends continuously on $z$, so the identification $\pi_0F_s(z)\cong\pi_0F_s(z_0)$ is the same whichever path from $z_0$ to $z$ in $\Wn$ is used.
\end{proof}

The hypothesis of \Cref{lem:window} speaks of levels that are regular for all $z\in\Wn$, inactive points included, and uses neither an index nor a sign of $H$.

\begin{lemma}[Morse charts with parameters]\label{lem:feet}
Let $z_0\notin\mathcal P$, let $x$ be a saddle of $z_0$ with branch $p_x$ and height $u_x$ on $\Wn$ (\Cref{lem:local}). After shrinking $\Wn$ there are $r>0$ and, for every $z\in\Wn$, a diffeomorphism $\Phi_z$ from a neighbourhood of $p_x(z)$ in $\Sigma$ onto a neighbourhood of $\{|y|\le r\}\subset\mathbb R^2$, depending smoothly on $z$ with $\Phi_z(p_x(z))=0$, such that on $D_x(z)=\Phi_z^{-1}(\{|y|<r\})$, in the coordinates $y=(y_1,y_2)=\Phi_z$,
\[
 F_z=-u_x(z)-y_1^2+y_2^2 .
\]
In particular, for $z\in\mathcal G\cap\Wn$ this is a chart as in \Cref{subsec:active} at $p_x(z)$, and the points $n_\pm(x)(z)=\Phi_z^{-1}(\pm r/2,0)\in N_\pm(x)$ depend continuously on $z$.
\end{lemma}

\begin{proof}
The point $p_x(z)$ is a critical point of $F_z$ (as $\nu(p_x(z))=z$) with critical value $F_z(p_x(z))=-u_x(z)$. It is nondegenerate because the Hessian of $F_z$ there is the second fundamental form~\eqref{eq:hessian}, which is indefinite since $K(p_x(z))<0$, and $p_x$ depends smoothly on $z$ (\Cref{lem:local}(i)). Hence the Morse lemma with parameters~\cite[Lemma~C.6.1]{Hormander1985} gives coordinates $y$ around $p_x(z)$, smooth in $z$, in which $F_z=-u_x(z)+Q(y)$, with $Q$ a nondegenerate quadratic form of the signature of the Hessian, that is, of index one; after a linear change of $y$, smooth in $z$, $Q=-y_1^2+y_2^2$. By compactness we may shrink $\Wn$ and choose $r>0$ so that the coordinate balls of radius $r$ lie in the domain of these charts for all $z\in\Wn$. The statement about $\mathcal G\cap\Wn$ is the Morse lemma of \Cref{subsec:active} with these charts, and the points $n_\pm(x)(z)=\Phi_z^{-1}(\pm r/2,0)$ are continuous in $z$ because $\Phi_z^{-1}$ is.
\end{proof}

We say that $z_0\notin\mathcal P$ is of type (R), (F) or (T) according to \Cref{def:admissible}, and fix $\Wn$ as in \Cref{lem:local}. In type (T), $a,b$ are the tied active points; by
\Cref{subsec:active}, $D(u_a-u_b)=p_a-p_b\ne0$ on $\{u_a=u_b\}$, which is therefore a smooth curve through $z_0$ dividing $\Wn$ into two sides. Since $-z_0$ is also admissible, all points of $\nu^{-1}(\pm z_0)$ are regular or folds, and inactive points play no role in what follows beyond occupying heights.

\subsection{Local structure of \texorpdfstring{$W$}{W}}\label{subsec:D-local}

\begin{proposition}[Local structure of $W$]\label{prop:local}
Let $z_0\notin\mathcal P$. There are a ball $\Wn\ni z_0$, a function $S=\sum_xc_xu_x$ on $\Wn$, where $x$ runs over the regular active points of $z_0$ and $c_x\in\{1,0,-1\}$, and a function $E$
on $\Wn$, such that $W=S+E$ on $\Wn\cap\mathcal G$, where
\begin{itemize}
\item[(R)] $E=0$;
\item[(F)] $E=0$ for a $(1,2)$-fold, and $E=(u_q-u_s)\mathbf 1_{\Wn^{\rm two}}$ for a $(0,1)$-fold, with $u_q,u_s$ the heights of the points $q_z,s_z$ of \Cref{lem:fold};
\item[(T)] $E=k\,(u_a-u_b)^+$ for a constant $k\in\{0,-1\}$.
\end{itemize}
Moreover, on $\Wn\cap\mathcal G$ in type (R), on $\Wn^{\rm no}\cap\mathcal G$ and on $\Wn^{\rm two}\cap\mathcal G$ in type (F), and on $\mathcal G\cap\{u_a>u_b\}$ and $\mathcal G\cap\{u_a<u_b\}$ in type (T), $S+E$ is a sum $\sum\Delta_xu_x$ over the active points $x$ of $z$, where $\Delta_x=+1$ for births, $-1$ for
merging saddles and $0$ for caps and looping saddles (\Cref{lem:beta0}).
\end{proposition}

Before the proof we explain the idea. By \Cref{lem:attach}, $\beta_0(F_t(z))$ changes only when $t$ passes the height of an active point, and the change is the number $\Delta_x$ of \Cref{lem:beta0}. As $z$ moves, the heights move, and $W(z)=\int\beta_0(F_t(z))\,dt$ is a sum of the heights weighted
by the $\Delta_x$, \emph{provided the $\Delta_x$ do not change}. They cannot change as long as the heights stay in disjoint windows: the window lemma (\Cref{lem:window}) shows that the number of components at the window ends is independent of $z$. Only two things can happen inside a window beyond a single
regular point moving: a fold creates or annihilates a pair of points, and in a tie the order of two points of equal height reverses.

\begin{proof}
Let $t_1>\dots>t_n$ be the distinct heights of the points of $\nu^{-1}(\pm z_0)$ and $\gamma>0$ such that the intervals $[t_i-2\gamma,t_i+2\gamma]$ are disjoint. Put
$I_i=[s_i^-,s_i^+]$, $s_i^\pm=t_i\pm\gamma'$ (the \emph{windows}), with $0<\gamma'\le\gamma$ and $2\gamma'<r^2/4$ for the radii $r$ of \Cref{lem:feet} at all saddles of $z_0$. After shrinking $\Wn$,
the levels $s_i^\pm$ are regular for all $z\in\Wn$, and the heights of the points of $\nu^{-1}(\pm z)$ arising from those of height $t_i$ lie in the interior of $I_i$ (\Cref{lem:local}); we call these the points \emph{of the window} $I_i$. By
\Cref{lem:window}, $c_i^\pm:=\beta_0(F_{s_i^\pm}(z))$ does not depend on $z\in\Wn$. Choose also $T_0<\min_{\overline\Omega}\langle x,z\rangle$ for all $z\in\Wn$. For $t\in[T_0,s_n^-]$, $\beta_0(F_t(z))=1=c_n^-$ (no active point of height $<s_n^-$ exists, and $F_t=\overline\Omega$ for $t$ below the minimum); for $t$ between consecutive windows,
$t\in[s_{i+1}^+,s_i^-]$, no active point has height in $(s_{i+1}^+,s_i^-)$, so by \Cref{lem:attach}(1) $\beta_0(F_t(z))$ is constant in $t$ and equal to $c_{i+1}^+=c_i^-$; for $t>s_1^+$, $F_t(z)=\emptyset$, because the maximum of $\langle x,z\rangle$ on $\overline\Omega$ is attained on $\Sigma$ at a point with $\nu=z$, whose height lies in $I_1$. Hence, for $z\in\Wn\cap\mathcal G$,
\[
 W(z)=\text{const}+\sum_i\int_{I_i}\beta_0\bigl(F_t(z)\bigr)\,dt,
\]
where the constant is $T_0+\int$ over the intervals outside the windows, whose endpoints and integrands do not depend on $z$. A window contributes a $z$-dependent term only if it contains an active point; windows with only inactive points have $c^+=c^-$ by \Cref{lem:attach}(1) and
$\beta_0\equiv c^\pm$ on them (inactive points change no homotopy type, \Cref{lem:attach}), so their integral is constant. We compute the remaining windows one at a time, writing $c^\pm=\beta_0(F_{s^\pm})$, $I=[s^-,s^+]$. For $z\in\Wn\cap\mathcal G$ the active points of a window have distinct heights, and
each is regular (this is what $z\in\mathcal G$ means).

\emph{One regular active point $x$.} Then $\int_I\beta_0=c^+(s^+-u_x)+c^-(u_x-s^-)$, a constant plus $(c^--c^+)u_x$, and $c^--c^+=\Delta_x$ by \Cref{lem:beta0}. Both $c^\pm$ do not depend on $z$, so $\Delta_x$ is constant on $\Wn\cap\mathcal G$: the type of $x$
(birth, merging saddle, or neither) does not change, and the contribution is $\Delta_xu_x$ up to a constant. This is the whole story in type (R). (Note that a saddle can be merging at one $z$ and looping at another only if $c^+-c^-$ changes, which \Cref{lem:window} excludes; this is the point of the stability lemma.)

\emph{A fold window.} For $z\in\Wn^{\rm no}\cap\mathcal G$ the window contains no active point, so $c^+=c^-$ by \Cref{lem:attach}(1); by \Cref{lem:window} both numbers are independent of $z\in\Wn$, so $c^+=c^-=:c$ for every $z\in\Wn$, and on $\Wn^{\rm no}$ we have $\beta_0\equiv c$ on $I$. On $\Wn^{\rm two}$ the window contains the two points of
\Cref{lem:fold}. For a $(1,2)$-fold the higher point is a saddle and the lower a cap; the cap does not change $\beta_0$, and if the saddle were merging we would have $c^-=c-1$, contradicting $c^-=c$; so the saddle is looping, $\beta_0\equiv c$ on $I$, and
$E=0$. For a $(0,1)$-fold the higher point is a birth, so $\beta_0=c+1$ on $(u_s,u_q)$, and the lower point, a saddle, must bring $\beta_0$ back to $c=c^-$, so it merges. Then $\int_I\beta_0=c|I|+(u_q-u_s)$ on
$\Wn^{\rm two}$ and $c|I|$ on $\Wn^{\rm no}$. In both cases the sum over the two active points of $\Delta_xu_x$ equals $0$, respectively $u_q-u_s$, which is the last assertion on $\Wn^{\rm two}$. (Here the sign of $H(x_0)$ decides which of the two possible folds occurs, and with it whether $E$ vanishes; the window lemma is what forces the saddle to be looping, respectively merging.)

\emph{A tie window.} Let $t_*$ be the common height of $a,b$ at $z_0$ and $s^\pm=t_*\pm\gamma'$. By assumption (T) these are the only active points of the window. For a saddle $x\in\{a,b\}$ and $z\in\Wn$ we have $s^+-u_x(z)<2\gamma'<r^2/4$, so
$n_\pm(x)(z)\in N_\pm(x)\subset F_{s^+}(z)$, and by \Cref{lem:feet} the paths $z\mapsto\Psi_z^{-1}(n_\pm(x)(z))$ (with $\Psi_z$ from \Cref{lem:window}) are continuous paths in $F_{s^+}(z_0)$ and stay in fixed components of $F_{s^+}(z_0)$. So the
components of $F_{s^+}(z)$ containing the feet of $a$ and $b$ correspond to fixed components of $F_{s^+}(z_0)$, independently of $z$.
For $x\in\{a,b\}$ with the other point $y$, let $\Delta_x^{\rm I}$ be the change
of $\beta_0$ when $x$ is attached to $F_{s^+}$ (first), and $\Delta_x^{\rm II}$ the change when $x$ is attached to $F_{s^+}\cup e_y$ (second), where $e_y$ is the cell of \Cref{lem:attach}(2) at $y$, computed by \Cref{lem:beta0}: $+1$ for a birth, $0$ for a cap,
and for a saddle $-1$ if its feet lie in different components, $0$ otherwise. These numbers depend only on the components of the feet of $x$ and of $y$ in $F_{s^+}$, so they do not depend on $z\in\Wn\cap\mathcal G$.
(When $x$ is attached second, its arc has endpoints $n_\pm(x)\in F_{s^+}$. Choose a regular level $s''$ between $u_x$ and $u_y$. By \Cref{lem:attach}(2) at $y$, $F_{s''}\simeq F_{s^+}\cup e_y$ rel $F_{s^+}$, and by \Cref{lem:attach}(2) at $x$, with upper level $s''$ and the same feet, $F_{s^-}\simeq F_{s''}\cup e_x$ rel $F_{s''}$; the feet at level $s''$ are nested in those at level $s^+$ and contain $n_\pm(x)$. So $F_{s^-}\simeq F_{s^+}\cup e_y\cup e_x$ rel $F_{s^+}$, with the arc $e_x$ joining the components of $F_{s^+}\cup e_y$ that contain $n_\pm(x)$. For a birth or a cap attached second, $\Delta^{\rm II}_x=\Delta^{\rm I}_x$, namely $+1$ or $0$, by \Cref{lem:beta0}, whatever the position of the attaching set.)
On the side $u_a>u_b$ the point $a$ is attached first and
\[
 \int_I\beta_0\,dt=c^+(s^+-u_a)+(c^++\Delta^{\rm I}_a)(u_a-u_b)+c^-(u_b-s^-)=\text{const}+\Delta^{\rm I}_au_a+\Delta^{\rm II}_bu_b,
\]
using $c^-=c^++\Delta^{\rm I}_a+\Delta^{\rm II}_b$; on the side $u_b>u_a$ it is $\text{const}+\Delta^{\rm I}_bu_b+\Delta^{\rm II}_au_a$, with $c^-=c^++\Delta^{\rm I}_b+\Delta^{\rm II}_a$. Since $c^-$ and $c^+$ are the same on both sides (\Cref{lem:window}),
$\Delta^{\rm I}_a+\Delta^{\rm II}_b=\Delta^{\rm I}_b+\Delta^{\rm II}_a$, that is, $\Delta^{\rm I}_a-\Delta^{\rm II}_a=\Delta^{\rm I}_b-\Delta^{\rm II}_b=:k$. Therefore the expression for $u_a>u_b$ equals the one for $u_b>u_a$ plus $k(u_a-u_b)$, and the window integral is
\[
 \text{const}+\Delta^{\rm I}_bu_b+\Delta^{\rm II}_au_a+k(u_a-u_b)^+\qquad\text{on all of }\Wn\cap\mathcal G.
\]

\emph{$k\le0$.} For a birth or a cap $\Delta^{\rm I}=\Delta^{\rm II}$. For a saddle $x$ with the other point $y$: if $x$ merges when attached second, its feet lie in different components of $F_{s^+}\cup e_y$, hence in different
components of $F_{s^+}$ (a $0$-cell adds a component disjoint from the feet, and a $1$- or $2$-cell only unites or preserves components), so $x$ merges when attached first. Thus
$\Delta^{\rm I}_x\le\Delta^{\rm II}_x$, and $k\in\{0,-1\}$. (If $a$ is a saddle and $b$ is a birth or a cap then $k=0$, and $k=-1$ can occur only when both are saddles.)

\emph{Collecting the windows.} $W=\text{const}+S+E$ on $\Wn\cap\mathcal G$, with $c_x=\Delta_x$ for the regular active points outside a tie window and $c_a=\Delta^{\rm II}_a$, $c_b=\Delta^{\rm I}_b$ in a tie window, and with $E$ as in the statement. On each
of the regions listed in the last assertion, the coefficients of the branch heights in $\text{const}+S+E$ are constant and equal to the true effects $\Delta_x$, as computed window by
window (on $\{u_a>u_b\}$: $\Delta^{\rm II}_a+k=\Delta^{\rm I}_a$ for $a$ and $\Delta^{\rm I}_b-k=\Delta^{\rm II}_b$ for $b$, which are the effects of $a$ attached first and $b$ second; symmetrically on $\{u_a<u_b\}$). On each such region, which is open and nonempty with $\mathcal G$ dense, \Cref{lem:Wformula} gives $W(z)=\sum_x\Delta_x(z)u_x(z)$ exactly for $z\in\mathcal G$, the sum being over the active points of $z$. Comparing, the constant vanishes, $W=S+E$ on $\Wn\cap\mathcal G$ (the constant is the same on all regions), and the last assertion holds.
\end{proof}

\begin{remark}\label{rem:D-ties}
Suppose $H>0$ near the points of a tie of two saddles $a,b$, so that $L u_a,Lu_b\le0$ (\Cref{lem:branch}). A tie with $k=-1$ requires both to be saddles with
$\Delta^{\rm I}_a=\Delta^{\rm I}_b=-1$ and $\Delta^{\rm II}_a=\Delta^{\rm II}_b=0$: the higher of the two merges two components $C_1,C_2$ of $F_{s^+}$, and the lower one then joins two points of the already united component, so both pairs of feet are $\{C_1,C_2\}$. On $\{u_a>u_b\}$ the true effects are those of $a$ merging and $b$ looping, so $W$ contributes $-u_a$ while the signed support function $\widehat u$ contributes $-u_a-u_b$ (\Cref{def:signed-support}); on $\{u_a<u_b\}$ the roles are exchanged. Hence in the tie window
\[
 W-\widehat u=\min(u_a,u_b)+\text{(a sum of other branch heights)},
\]
which is a supersolution by \Cref{lem:D-min,cor:D-combine}, because $L\widehat u=\mu$ is accounted for separately (\Cref{lem:mu-distributional}). For $H$ of both signs $L$ of a saddle height has no sign, and a minimum of two branch heights carries a source term; this is why \Cref{lem:pieces} computes $L$ of $E=k(u_a-u_b)^+$ directly and \Cref{thm:W} compares the result with $\mu^+$ instead of with $0$. The sign $k\le0$ is the statement that the kink of $E$ is concave, exactly as for a minimum.
\end{remark}

\subsection{Regularity of the pieces}\label{subsec:D-pieces}

\begin{lemma}[Regularity of the pieces]\label{lem:pieces}
In \Cref{prop:local}:
\begin{enumerate}
\item for a $(0,1)$-fold, $E\in C^1(\Wn)\cap W^{2,1}(\Wn)$, and its distributional $LE$ is the function equal to $(H/K)(q_z)-(H/K)(s_z)$ a.e.\ on $\Wn^{\rm two}$ and to $0$ on $\Wn^{\rm no}$;
\item in type (T), $L\bigl((u_a-u_b)^+\bigr)=\mathbf 1_{\{u_a>u_b\}}L(u_a-u_b)+|D(u_a-u_b)|\,\mathcal H^1\llcorner\{u_a=u_b\}$ in $\mathcal D'(\Wn)$.
\end{enumerate}
\end{lemma}

\begin{proof}
(1) In the notation of the proof of \Cref{lem:fold}, $\bar F_\theta=\vartheta+(\theta-\theta_0)^2R_2$ with $R_2>0$ smooth. The substitution $y=(\theta-\theta_0(z))\sqrt{R_2(\theta,z)}$ is a smooth change of
variable $\theta=\Theta(y,z)$ (its $y$-derivative at $\theta_0$ is $\sqrt{R_2}>0$), with $\bar F_\theta=\vartheta+y^2$ and $\Theta_y>0$. On $\Wn^{\rm two}$ put $\sigma=\sqrt{-\vartheta}$; then $\theta_\pm=\Theta(\pm\sigma,z)$, and since the height of a critical point is $-\bar F$ and $q_z$ sits at $\theta_+$, $s_z$ at $\theta_-$,
\begin{multline*}
 u_q-u_s=-\int_{\theta_-}^{\theta_+}\bar F_\theta\,d\theta=-\int_{-\sigma}^\sigma(\vartheta+y^2)\Theta_y(y,z)\,dy\\
 =\int_{-\sigma}^\sigma(\sigma^2-y^2)\Theta_y(y,z)\,dy=\sigma^3\int_{-1}^1(1-s^2)\Theta_y(\sigma s,z)\,ds .
\end{multline*}
Write the last integral as $I(\sigma,z)$, a smooth function of $(\sigma,z)$ for $|\sigma|$ small, and $\Phi(\sigma,z)=\sigma^3I(\sigma,z)$, so $E(z)=\Phi(\sigma(z),z)$ with $\sigma=(\vartheta^-)^{1/2}$, $\vartheta^-=\max(-\vartheta,0)$, on all of $\Wn$. On
$\Wn^{\rm two}$, where $\sigma$ is smooth, $D\sigma=-D\vartheta/(2\sigma)$ and $|D^2\sigma|\le C\sigma^{-3}$ (differentiate once more and use $d\vartheta\ne0$), while $\Phi_\sigma=O(\sigma^2)$, $\Phi_{\sigma\sigma}=O(\sigma)$ and $\Phi_z,\Phi_{\sigma z},\Phi_{zz}=O(\sigma^2)$. Hence on $\Wn^{\rm two}$
\begin{gather*}
 DE=\Phi_\sigma D\sigma+\Phi_z=O(\sigma),\\
 D^2E=\Phi_{\sigma\sigma}D\sigma\otimes D\sigma+\Phi_\sigma D^2\sigma+2\Phi_{\sigma z}\odot D\sigma+\Phi_{zz}=O(\sigma^{-1})=O(|\vartheta|^{-1/2}),
\end{gather*}
and $E=0$ on $\Wn^{\rm no}\cup\Gamma$. $E$ is differentiable at the points of $\Gamma$ with $DE=0$: $|E|\le C\sigma^3=C|\vartheta|^{3/2}\le C\,d(\cdot,\Gamma)^{3/2}$, since $\vartheta$ is smooth and vanishes on $\Gamma$. Since $DE=O(\sigma)\to0$ at $\Gamma$ from $\Wn^{\rm two}$, $E\in C^1(\Wn)$.
Since $d\vartheta\ne0$, the coarea formula shows that $|\vartheta|^{-1/2}$ is integrable across $\Gamma$, so $D^2E\in L^1(\Wn^{\rm two})$. To see that $E\in W^{2,1}(\Wn)$, that is, that the weak derivative of the continuous field $DE$ is the pointwise one, let $\varphi\in C_c^\infty(\Wn)$ and integrate by parts on $\{|\vartheta|>\varepsilon\}$: the boundary terms are $\int_{\{\vartheta=-\varepsilon\}}\partial_iE\,\varphi\,n_j\,d\mathcal H^1=O(\varepsilon^{1/2})$ because $|DE|=O(\varepsilon^{1/2})$ there and the level curves of $\vartheta$ have bounded length. Letting $\varepsilon\to0$ gives the claim. For $C^1\cap W^{2,1}$ functions the distributional $L$ is the pointwise one, which is $L(u_q-u_s)=(H/K)(q_z)-(H/K)(s_z)$ on $\Wn^{\rm two}$ by \Cref{lem:branch}.

(2) Let $f=u_a-u_b$, smooth with $Df\ne0$ on $\{f=0\}$. Let $\psi\in C^\infty_c(\Wn)$, $\psi\ge0$ or of either sign. The set $\{f>0\}\cap\operatorname{supp}\psi$ is a smooth domain with boundary in $\{f=0\}$, whose outward normal is $n=-Df/|Df|$, so Green's formula gives
\begin{multline*}
 \int f^+\Delta\psi=\int_{\{f>0\}}f\,\Delta\psi=\int_{\{f>0\}}\psi\,\Delta f+\oint_{\{f=0\}}\bigl(f\partial_n\psi-\psi\partial_nf\bigr)\\
 =\int_{\{f>0\}}\psi\Delta f+\int_{\{f=0\}}\psi|Df|\,d\mathcal H^1,
\end{multline*}
because $f=0$ and $\partial_nf=-|Df|$ on the boundary. Together with $2f^+=\mathbf 1_{\{f>0\}}\,2f$ this is $\Delta f^+=\mathbf 1_{\{f>0\}}\Delta f+|Df|\,\mathcal H^1\llcorner\{f=0\}$, and the same for $L$.
\end{proof}

\subsection{The supersolution inequality}\label{subsec:D-super}

\begin{theorem}[Component function]\label{thm:W}
Let $\Sigma=\partial\Omega$ be connected and satisfy \Gs. Then $W$ extends from $\mathcal G$ to a Lipschitz function on $\mathbb S^2$, and
\[
 W\ge u_c,\qquad LW\le\mu^+\le\widetilde\mu\qquad\text{in }\mathcal D'(\mathbb S^2).
\]
\end{theorem}

\begin{proof}
\emph{Lipschitz extension.} Fix $z_0\notin\mathcal P$ and $\Wn$ as in \Cref{prop:local}; $\Wn$ is geodesically convex (radius less than $\pi/2$). The function $S+E$ is defined on all of $\Wn$. $S$ is a sum of at most $N_\Sigma$ branch heights (\Cref{def:Gsharp}), each with $|Du_x|=|p_x^\top|\le\max_\Sigma|x|$ by \Cref{lem:branch}.
In types (R) and (T), $E$ is $0$, respectively the composition of the $2\max_\Sigma|x|$-Lipschitz function $u_a-u_b$ with $s\mapsto ks^+$, so it is Lipschitz with constant $\le2\max_\Sigma|x|$. In type (F), $E\in C^1(\Wn)$ by \Cref{lem:pieces}(1), with $|DE|\le|Du_q|+|Du_s|\le2\max_\Sigma|x|$ on $\Wn^{\rm two}$ and $DE=0$ elsewhere, so $E$ is Lipschitz with the same constant. So $S+E$ is Lipschitz on $\Wn$ with
constant $(N_\Sigma+2)\max_\Sigma|x|$. Since $\mathcal G$ is dense and $W=S+E$ on $\Wn\cap\mathcal G$, $W$ extends uniquely (recall $\mathcal G\cap\mathcal P=\emptyset$, \Cref{def:Gsharp}), and consistently on overlaps, to a locally Lipschitz function on $\mathbb S^2\setminus\mathcal P$ with this
uniform local constant. As $\mathcal P$ is finite, any two points of $\mathbb S^2\setminus\mathcal P$ are joined by curves in $\mathbb S^2\setminus\mathcal P$ of length arbitrarily close to their distance, so the extension is globally Lipschitz with the same constant and extends across $\mathcal P$.

\emph{The obstacle.} $W\ge u_c$ on $\mathcal G$ by \Cref{lem:Wformula}, hence everywhere by continuity of $W$ and $u_c$.

\emph{Near $z_0\notin\mathcal P$.} Let $\psi\ge0$ be smooth with compact support in $\Wn$. By \Cref{prop:local,lem:pieces}, $\int WL\psi=\int \Upsilon\psi\,dz+\langle s,\psi\rangle$, where $\Upsilon=L(S+E)$ is the pointwise function (the distributional $L$ of $S$ and, in type (F), of $E$ is the pointwise one, and in type (T) $L(k(u_a-u_b)^+)=k\mathbf 1_{\{u_a>u_b\}}L(u_a-u_b)+k|D(u_a-u_b)|\mathcal H^1\llcorner\{u_a=u_b\}$) and
$s$ is singular: $s=0$ in types (R), (F), and $s=k|D(u_a-u_b)|\mathcal H^1\llcorner\{u_a=u_b\}\le0$ in type (T), since $k\le0$. For $z$ in the full-measure set $\Wn\cap\mathcal G$, which misses $\Gamma$ and
$\{u_a=u_b\}$ (null sets), \Cref{prop:local} gives $\Upsilon(z)=\sum\Delta_x(H/K)(x)$ over the active points of $z$. By \Cref{lem:branch} a birth contributes $H^+/|K|$ and a merging saddle $-H/K=H/|K|\le H^+/|K|$,
and the other active points (caps, looping saddles) contribute $0\le H^+/|K|$. (A merging saddle at which $H<0$ contributes a negative amount; this is where the absence of a sign of $H$ enters, and why the right-hand side is $\mu^+$ and not $\mu$.) Hence $\Upsilon(z)\le\sum_{\nu(x)=z,K(x)\ne0}H^+(x)/|K(x)|$ a.e. By the area formula~\eqref{eq:area-formula} for the local diffeomorphism $\nu|_{\{K\ne0\}}$, whose Jacobian is $|K|$, applied to the nonnegative function $\psi(\nu)H^+/|K|$ (the formula extends to such functions by monotone convergence),
\[
 \int\psi\,d\mu^+\ge\int_{\{K\ne0\}}\psi(\nu)H^+dA=\int\psi(z)\sum_{\nu(x)=z,\,K(x)\ne0}\frac{H^+(x)}{|K(x)|}\,dz;
\]
the first inequality holds because $\mu^+=\nu_\#(H^+dA)$ also charges $\{K=0\}$, and we dropped that part. Therefore $\int WL\psi\le\int\psi\,d\mu^+$.

\emph{Globalization.} Let $\psi\ge0$ be smooth with compact support in $\mathbb S^2\setminus\mathcal P$. Cover $\operatorname{supp}\psi$ by finitely many balls $\Wn_i$ as above and take smooth $\zeta_i\ge0$ with compact support in $\Wn_i$ and $\sum_i\zeta_i=1$ on a neighbourhood of $\operatorname{supp}\psi$. Then $\psi\zeta_i\ge0$ is smooth with compact support in $\Wn_i$, and
$\int WL\psi=\sum_i\int WL(\psi\zeta_i)\le\sum_i\int\psi\zeta_i\,d\mu^+=\int\psi\,d\mu^+$. \Cref{lem:removable} with $\sigma=\mu^+$ gives
$LW\le\mu^+$ on $\mathbb S^2$. Finally $\mu^+\le\widetilde\mu$ by \Cref{lem:F1}.
\end{proof}

\begin{remark}\label{rem:Wpositive}
If $H>0$ and $\Sigma$ is a sphere, $W=\widehat u$ (\Cref{subsec:spheres}), and \Cref{thm:W} is consistent with $L\widehat u=\mu=\mu^+$. If $H>0$ and $\Sigma$ has any genus, $\mu^+=\mu$, and $W=\widehat u+B$, where $B$ is the sum of the heights of the looping saddles (there are $g$ of them in every generic direction by \Cref{lem:count}), since $\widehat u-W=\sum_{\rm caps}\langle m,z\rangle-\sum_{\rm looping}\langle s,z\rangle$ by \Cref{lem:Wformula} and \Cref{def:signed-support}, and there are no caps. Then \Cref{thm:W}, combined with $L\widehat u=\mu$ (\Cref{lem:mu-distributional}), says that $LB=LW-\mu\le0$, that is, the loop correction $B$ is a supersolution, and
$\widehat u+B\ge u_c$.
Under \Gs, by the proof of \Cref{thm:W}, $\mu^+-LW$ consists of
$H^+/|K|$ at looping saddles, $H^-/|K|$ at merging saddles, the part of $\mu^+$ carried by $\{K=0\}$, and $-k|D(u_a-u_b)|\,\mathcal H^1$ on tie curves, all nonnegative.
\end{remark}

\section{The obstacle problem and the circumradius bound}\label{sec:obstacle}

\subsection{The spherical obstacle problem}
The next lemma produces, between two obstacles, a function whose spherical curvature measure $L$ is a nonnegative measure dominated by a given one. It is of Lewy--Stampacchia type
(compare Gigli--Mosconi~\cite[Theorem~2.4]{GM}). The proof below is a direct lattice argument. It applies no maximum principle to $L$, so the positive zeroth-order term in $L=\Delta+2$
causes no difficulty.

\paragraph{Conventions.}
Here $\langle\cdot,\cdot\rangle$ is the $H^{-1}$--$H^1$ pairing introduced in \Cref{subsec:linear-growth}. For $S\in H^{-1}$ we write $S\ge0$ if $\langle S,\varphi\rangle\ge0$ for all $\varphi\in H^1$ with $\varphi\ge0$ a.e.; by \Cref{lem:mollifier}(T4) it
suffices to test with smooth $\varphi\ge0$. For $a,b\in H^1$ let $[a,b]=\{v\in H^1:a\le v\le b\text{ a.e.}\}$. We write $v\wedge w=\min(v,w)$ and $v\vee w=\max(v,w)$.

\begin{lemma}[Obstacle problem]\label{lem:obstacle}
Let $\underline w,W\in C^0\cap H^1(\mathbb S^2)$ with $\underline w\le W$ and $L\underline w\ge0$, and let $\eta_0\ge0$ be a finite measure in $H^{-1}$ with $LW\le\eta_0$. Then there is
$V\in H^1$ with $\underline w\le V\le W$ a.e.\ and $0\le LV\le\eta_0$. If $\eta_0$ satisfies \textup{(M)}, then $V$ is continuous, $\underline w\le V\le W$ everywhere, $\eta_V:=LV$ satisfies
\textup{(M)}, and $\int V\,d\eta_V=2\mathcal E(V)$.
\end{lemma}

\begin{proof}
By \Cref{lem:mollifier}(T4), the inequalities $L\underline w\ge0$ and $LW\le\eta_0$, which are assumed when tested with smooth nonnegative functions, hold when tested with every nonnegative function of $H^1$.

\emph{Step 1: a minimizer.} Minimize
\[
 J(v)=\frac12\int_{\mathbb S^2}|Dv|^2\,dz-\int_{\mathbb S^2}v^2\,dz
\]
over $[\underline w,W]$. This set is nonempty ($\underline w$ belongs to it) and, since $\underline w$ and $W$ are continuous, every $v\in[\underline w,W]$ satisfies $|v|\le m_0:=\max(\|\underline w\|_\infty,\|W\|_\infty)$ a.e.
Hence $\int v^2\le4\pi m_0^2$, so $J\ge-4\pi m_0^2$ is bounded below on $[\underline w,W]$, and for a minimizing sequence $\frac12\int|Dv_k|^2=J(v_k)+\int v_k^2$ is bounded, so $(v_k)$ is bounded in $H^1$.
A subsequence converges weakly in $H^1$ and, by the compact embedding $H^1(\mathbb S^2)\hookrightarrow L^2(\mathbb S^2)$ (Rellich), strongly in $L^2$ and a.e.; the order constraints
$\underline w\le v_k\le W$ pass to the limit. The gradient term is weakly lower semicontinuous and the $L^2$ term is strongly continuous, so there is a minimizer $V\in[\underline w,W]$.
Since $[\underline w,W]\subset H^1$ is convex, $J(V+s(v-V))\ge J(V)$ for $s\in[0,1]$, and differentiating at $s=0^+$ gives
\begin{equation}\label{eq:VI}
 \int DV\cdot D(v-V)-2\int V(v-V)\ge0\qquad(v\in[\underline w,W]).
\end{equation}

\emph{Step 2: a convex modular functional.} Freeze $V$ and put
\[
 \Phi(v)=\frac12\int(|Dv|^2+v^2)-3\int Vv,\qquad v\in H^1 .
\]
Then $\langle\Phi'(v),\psi\rangle=\int Dv\cdot D\psi+\int v\psi-3\int V\psi$, that is, $\Phi'(v)=-Lv+3(v-V)$; in particular $\Phi'(V)=-LV$, and~\eqref{eq:VI} reads $\langle\Phi'(V),v-V\rangle\ge0$. Since
$\Phi(v)-\Phi(V)=\langle\Phi'(V),v-V\rangle+\frac12\|v-V\|^2_{H^1}$,
\begin{equation}\label{eq:Vmin}
 \Phi(V)\le\Phi(v)\qquad(v\in[\underline w,W]).
\end{equation}
The functional $\Phi$ is convex and $C^1$, and it is \emph{modular}:
\begin{equation}\label{eq:E-modular}
 \Phi(v\wedge w)+\Phi(v\vee w)=\Phi(v)+\Phi(w)\qquad(v,w\in H^1),
\end{equation}
because $D(v\wedge w)$ and $D(v\vee w)$ are $Dv,Dw$ in some order a.e., and $\{v\wedge w,v\vee w\}=\{v,w\}$ pointwise. The same holds for
$\Psi(v)=\Phi(v)+\langle\eta_0,v\rangle$, since the added term is linear.

\emph{Step 3: one-sided comparison.} Let $\Theta\in\{\Phi,\Psi\}$.
\begin{enumerate}
\item[(a)] If $\langle\Theta'(a),\varphi\rangle\le0$ for all $\varphi\ge0$, then $\Theta(v\vee a)\le\Theta(v)$ for all $v\in H^1$.
\item[(b)] If $\langle\Theta'(b),\varphi\rangle\ge0$ for all $\varphi\ge0$, then $\Theta(v\wedge b)\le\Theta(v)$ for all $v\in H^1$.
\end{enumerate}
Indeed, for (a), convexity and $v\wedge a-a\le0$ give $\Theta(v\wedge a)\ge\Theta(a)+\langle\Theta'(a),v\wedge a-a\rangle\ge\Theta(a)$, and~\eqref{eq:E-modular} yields
$\Theta(v\vee a)=\Theta(v)+\Theta(a)-\Theta(v\wedge a)\le\Theta(v)$. Part (b) is symmetric, using $v\vee b-b\ge0$ and $\Theta(v\wedge b)=\Theta(v)+\Theta(b)-\Theta(v\vee b)$.
The hypotheses are available at the obstacles: since $L\underline w\ge0$, $\underline w\le V$, $LW\le\eta_0$ and $W\ge V$,
\[
 \Phi'(\underline w)=3(\underline w-V)-L\underline w\le0,\qquad\Psi'(W)=\Phi'(W)+\eta_0=3(W-V)-LW+\eta_0\ge0,
\]
both tested against every $\varphi\ge0$ in $H^1$.

\emph{Step 4: $LV\ge0$.} Let $v\le V$. Then $v\vee\underline w\in[\underline w,V]\subset[\underline w,W]$, so by~\eqref{eq:Vmin} and Step~3(a) with $a=\underline w$,
$\Phi(V)\le\Phi(v\vee\underline w)\le\Phi(v)$. Taking $v=V-t\varphi$ with $\varphi\ge0$ and letting $t\downarrow0$ gives $\langle\Phi'(V),\varphi\rangle\le0$, that is, $\langle LV,\varphi\rangle\ge0$.

\emph{Step 5: $LV\le\eta_0$.} For $v\in[V,W]\subset[\underline w,W]$, \eqref{eq:Vmin} and $\eta_0\ge0$ give $\Psi(v)-\Psi(V)\ge\langle\eta_0,v-V\rangle\ge0$. Now let $v\ge V$. Then $v\wedge W\in[V,W]$, so by Step~3(b) with $b=W$,
$\Psi(V)\le\Psi(v\wedge W)\le\Psi(v)$. Taking $v=V+t\varphi$ with $\varphi\ge0$ gives $\langle\Psi'(V),\varphi\rangle=\langle\eta_0-LV,\varphi\rangle\ge0$.

\emph{Step 6: continuity.} Steps~4--5 give $0\le LV\le\eta_0$. If $\eta_0$ satisfies (M), \Cref{lem:dominated} applies and shows that $V$ has a continuous representative, that $\eta_V=LV$ is a finite measure with
$0\le\eta_V\le\eta_0$ satisfying (M), and that $\int V\,d\eta_V=2\mathcal E(V)$. Since $\underline w$ and $W$ are continuous, the a.e.\ inequalities $\underline w\le V\le W$ hold everywhere.
\end{proof}

No sign of any curvature enters the lemma: the only inputs are the two obstacles, the one-sided inequalities $L\underline w\ge0$ and $LW\le\eta_0$, and $\eta_0\ge0$. This is why the same lemma serves for the measure $\widetilde\mu$ of a surface whose mean curvature changes sign.

\subsection{The circumradius bound}
The following is the three-dimensional case of the inequality $V_1(C)\ge2R$ for the first intrinsic volume, normalized so that $V_1$ of a segment is its length (then $\Hc=2\pi V_1$); it is due to
Linhart~\cite{Linhart} for polytopes, see B\"or\"oczky and Hug~\cite[Theorem~3.3(i)]{BH} for convex bodies. We include a short proof, stated with the normalization needed here: $\Hc=2\int_{\mathbb S^2}u_c\,dz$ is the total
mean curvature $\int_{\partial C}H\,dA$ when $\partial C$ is smooth. It controls the part of the curvature measure that is removed by the obstacle construction.

\begin{lemma}[Circumradius and mean width]\label{lem:radius}
Let $C\subset\mathbb R^3$ be a compact convex body with nonempty interior whose circumcenter, the center of its smallest enclosing ball, is the origin, with circumradius $R$ and support function $u_c$. Then
\begin{equation}\label{eq:radius}
 0\le u_c\le R,\qquad \Hc=2\int_{\mathbb S^2}u_c\,dz\ \ge\ 4\pi R .
\end{equation}
\end{lemma}

\begin{proof}
Let $\mathcal K=C\cap\partial B_R(0)$ be the contact set. We first show that $0\in\hull\mathcal K$. Suppose not. Since $\hull\mathcal K$ is compact and convex, there are a vector $v$ and $c_0>0$ with
$\langle v,p\rangle\ge c_0$ on $\mathcal K$. By continuity, $\langle v,x\rangle\ge c_0/2$ on a relatively open set $U\subset C$ containing $\mathcal K$. For $x\in U$ and small $\varepsilon>0$,
\[
 |x-\varepsilon v|^2\le R^2-\varepsilon c_0+\varepsilon^2|v|^2<R^2 .
\]
The compact set $C\setminus U$ does not meet $\partial B_R(0)$, so it lies in $\{|x|\le R-\delta\}$ for some $\delta>0$, and its shift by $-\varepsilon v$ lies in $B_{R-\delta+\varepsilon|v|}(0)$. Hence, for small
$\varepsilon$, a ball of radius smaller than $R$ centered at $\varepsilon v$ contains $C$, a contradiction.

So there are contact points $p_1,\dots,p_N\in\mathcal K$ and weights $t_i\ge0$ with
\[
 |p_i|=R,\qquad\sum_it_i=1,\qquad\sum_it_ip_i=0 .
\]
In particular $0\in C$, so $u_c\ge0$; and $C\subset\overline B_R(0)$, so $u_c\le R$.

Fix $z\in\mathbb S^2$ and put $a=u_c(z)$, $b=u_c(-z)$, $z_i=\langle p_i,z\rangle$. Since $p_i\in C$, we have $-b\le z_i\le a$, and $\sum_it_iz_i=0$. Averaging $(a-z_i)(z_i+b)\ge0$ with the weights $t_i$ gives
\[
 \sum_it_iz_i^2\le ab\le\frac{(a+b)^2}{4}.
\]
By the Cauchy--Schwarz inequality and $\sum_it_i=1$, $\bigl(\sum_it_i|z_i|\bigr)^2\le\sum_it_iz_i^2$. Hence
\begin{equation}\label{eq:E-width}
 u_c(z)+u_c(-z)\ \ge\ 2\sum_it_i\,|\langle p_i,z\rangle| .
\end{equation}
By rotational invariance and spherical coordinates with pole $p/|p|$, for every $p\in\mathbb R^3$,
\[
 \int_{\mathbb S^2}|\langle p,z\rangle|\,dz=|p|\int_0^{2\pi}\!\!\int_0^\pi|\cos\theta|\sin\theta\,d\theta\,d\phi=2\pi|p| .
\]
Integrating~\eqref{eq:E-width} over $\mathbb S^2$ and using $|p_i|=R$ and $\sum_it_i=1$,
\[
 2\int_{\mathbb S^2}u_c\,dz=\int_{\mathbb S^2}\bigl(u_c(z)+u_c(-z)\bigr)dz\ \ge\ 2\sum_it_i\cdot2\pi R=4\pi R .\qedhere
\]
\end{proof}

\section{Proof of the main theorem}\label{sec:proof}

\begin{theorem}[Minkowski inequality for surfaces]\label{thm:main}
Let $\Sigma\subset\mathbb R^3$ be a smooth closed embedded surface, with $H$ computed for the outward normal of the interior domain of each component. Then
\begin{equation}\label{eq:quant}
 \Bigl(\int_\Sigma|H|\,dA\Bigr)^2-16\pi|\Sigma|\ \ge\ \Bigl(\int_\Sigma H^-\,dA\Bigr)^2 .
\end{equation}
In particular $\bigl(\int_\Sigma|H|\,dA\bigr)^2\ge16\pi|\Sigma|$, with equality if and only if $\Sigma$ is a round sphere.
\end{theorem}

The proof has four parts. For a connected surface satisfying \Gs\ we combine the component function $W$ of \Cref{thm:W}, the obstacle problem of \Cref{sec:obstacle} and the circumradius bound: this gives a chain of
inequalities for the area (\Cref{subsec:chain}), and keeping every discarded term turns it into an identity (\Cref{prop:deficit}). Next, \Cref{lem:approx} approximates a general connected surface by surfaces satisfying \Gs;
the inequality and its quantitative form pass to the limit. Then the disconnected case is deduced from the connected one by elementary algebra. Finally, equality does not pass to the limit, so for rigidity we pass to the limit the \emph{terms}
of the deficit identity, not the equality.

\subsection{The area identity}

\begin{lemma}[Area identity]\label{lem:area}
Let $\Sigma$ be connected, with an arbitrary origin, and let $C=\hull\Sigma$, $u_c=h_C$. Then
\begin{equation}\label{eq:area-identity}
 2|\Sigma|=\int_{\mathbb S^2}u_c\,d\widetilde\mu-S_1,\qquad S_1:=\int_\Sigma f\,dA,\quad f:=|H|\bigl(u_c(\widetilde\nu)-\langle x,\widetilde\nu\rangle\bigr).
\end{equation}
The function $f$ is continuous, nonnegative, and independent of the origin.
\end{lemma}

\begin{proof}
By~\eqref{eq:minkowski-formulas} with $(|H|,\widetilde\nu)$, $2|\Sigma|=\int_\Sigma|H|\langle x,\widetilde\nu\rangle\,dA$, and by the definition of $\widetilde\mu$ as a push-forward, $\int_\Sigma|H|u_c(\widetilde\nu)\,dA=\int u_c\,d\widetilde\mu$.
Subtracting gives~\eqref{eq:area-identity}. Since $x\in\Sigma\subset C$, $\langle x,\widetilde\nu\rangle\le u_c(\widetilde\nu)$, so $f\ge0$. On $\{H\ne0\}$, $\widetilde\nu=\sgn(H)\nu$ is smooth and $f$ is continuous; at a point of $\{H=0\}$ it vanishes
(we set $f=0$ there), and the second factor is bounded by $2\max_\Sigma|x|$, so $f$ is continuous there too. A translation by $a$ changes both $u_c(\widetilde\nu)$ and $\langle x,\widetilde\nu\rangle$ by $-\langle a,\widetilde\nu\rangle$, so $f$ does not change.
\end{proof}

For $H>0$ this is Minkowski's formula with the inequality $2|\Sigma|\le\int u_c\,d\mu$ used for mean-convex spheres in~\cite{LL-sph} (there $\widetilde\mu=\mu$ and $f\ge0$ is the discarded term). Where $H<0$ the inequality
$H\langle x,\nu\rangle\le Hu_c(\nu)$ is false; replacing $(H,\nu)$ by $(|H|,\widetilde\nu)$ restores the sign of the integrand and the measure $\mu$ by $\widetilde\mu$. Note that $S_1$ and $\int u_c\,d\widetilde\mu$ are
individually independent of the origin, since $\int|H|\langle a,\widetilde\nu\rangle\,dA=\langle a,\int H\nu\,dA\rangle=0$.

\subsection{The function \texorpdfstring{$V$}{V} and the mass chain}\label{subsec:Vchain}
Let $\Sigma$ be connected and satisfy \Gs. Put the origin at the circumcenter of $C=\hull\Sigma$ (which also is the circumcenter of $\hull\overline\Omega$), let $R$ be the circumradius and $u_c=h_C$. This normalization is harmless: \Cref{thm:W}
holds for every choice of the origin, and under a translation $x\mapsto x-a$ the functions $u_c$ and $W$ both change by $-\langle a,z\rangle$ (\Cref{lem:Wformula}), so $W-u_c$ is invariant; the measures $\mu^\pm$, $\widetilde\mu$ depend only on the Gauss map
and are unchanged; $L$ annihilates linear functions and $\mathcal E(V+\ell)=\mathcal E(V)$ for linear $\ell$ (the cross term $2\int V\ell-\int DV\cdot D\ell$ vanishes since $\Delta\ell=-2\ell$, and $\mathcal E(\ell)=0$); and \eqref{eq:area-identity} is unchanged
(\Cref{lem:area}). What the normalization buys is $0\le u_c\le R$ from \Cref{lem:radius}.

We check the hypotheses of \Cref{lem:obstacle} with $\underline w=u_c$, $W$ the component function and $\eta_0=\widetilde\mu$.
\begin{itemize}
\item $u_c$ is Lipschitz (with constant $\max_\Sigma|x|$), so $u_c\in C^0\cap H^1$, and $Lu_c\ge0$ in $\mathcal D'(\mathbb S^2)$ by~\eqref{eq:Luc}.
\item By \Cref{thm:W}, $W$ is Lipschitz, so $W\in C^0\cap H^1$; $W\ge u_c$; and $LW\le\mu^+\le\widetilde\mu$ (\Cref{lem:F1}).
\item Since $\Sigma$ has no flat point, $\widetilde\mu$ is a finite nonnegative measure in $H^{-1}$ satisfying (M) (\Cref{lem:growth}).
\end{itemize}
We obtain a continuous $V\in H^1$ with
\begin{equation}\label{eq:V}
 \begin{gathered}
 u_c\le V\le W,\qquad\eta_V:=LV,\quad0\le\eta_V\le\widetilde\mu,\\
 \mathscr H_V:=\eta_V(\mathbb S^2)=2\int_{\mathbb S^2}V\,dz,\qquad\int V\,d\eta_V=2\mathcal E(V),
 \end{gathered}
\end{equation}
where the third identity follows by testing $LV=\eta_V$ with $1$ and $L1=2$, and $\eta_V$ satisfies (M). Since $V\ge u_c$ and $\eta_V\le\widetilde\mu$, \Cref{lem:radius}, applied to $C\supset\overline\Omega$ (which has nonempty interior), gives the mass chain
\begin{equation}\label{eq:masschain}
 \Htot\ \ge\ \mathscr H_V\ \ge\ \Hc\ \ge\ 4\pi R .
\end{equation}
Indeed $\mathscr H_V\le\widetilde\mu(\mathbb S^2)=\Htot$, $\mathscr H_V=2\int V\ge2\int u_c=\Hc$, and the last inequality is~\eqref{eq:radius}.

\begin{remark}
One could also take $\eta_0=\mu^+$, which satisfies (M) and lies in $H^{-1}$ by \Cref{lem:growth}, and $LW\le\mu^+$ by \Cref{thm:W}; then $\eta_V\le\mu^+\le\widetilde\mu$ and everything below holds verbatim. We use $\widetilde\mu$, the measure that occurs in \Cref{lem:area},
and derive $\mathscr H_V\le\int H^+$ from $V\le W$ at the end (\Cref{subsec:inequality}).
\end{remark}

\subsection{The area chain}\label{subsec:chain}
The inequality for \Gs\ surfaces follows from three estimates, which we first state without bookkeeping.

\emph{(i) The area is controlled by $u_c$.} By \Cref{lem:area}, since $S_1\ge0$,
\begin{equation}\label{eq:E-Aupper}
 2|\Sigma|\le\int_{\mathbb S^2}u_c\,d\widetilde\mu .
\end{equation}

\emph{(ii) Splitting $\widetilde\mu$.} Write $\widetilde\mu=\eta_V+(\widetilde\mu-\eta_V)$, with both parts nonnegative. Using $u_c\le V$ on $\eta_V$, $u_c\le R$ on $\widetilde\mu-\eta_V$, the energy identity in~\eqref{eq:V}, and the spectral inequality
(\Cref{lem:E-inequality}) with $\int V\,dz=\mathscr H_V/2$,
\begin{align}
 2|\Sigma|&\le\int u_c\,d\eta_V+\int u_c\,d(\widetilde\mu-\eta_V)\le\int V\,d\eta_V+R(\Htot-\mathscr H_V)\notag\\
 &=2\mathcal E(V)+R(\Htot-\mathscr H_V)\le\frac{\mathscr H_V^2}{8\pi}+R(\Htot-\mathscr H_V).\label{eq:E-chain}
\end{align}

\emph{(iii) Conclusion.} Multiplying~\eqref{eq:E-chain} by $8\pi$ and subtracting from $\Htot^2$,
\begin{equation}\label{eq:E-finaldeficit}
 \Htot^2-16\pi|\Sigma|\ \ge\ (\Htot-\mathscr H_V)(\Htot+\mathscr H_V-8\pi R)\ \ge\ 0 .
\end{equation}
Indeed $\Htot-\mathscr H_V\ge0$ and, by~\eqref{eq:masschain}, $\Htot+\mathscr H_V-8\pi R=(\Htot-\mathscr H_V)+2(\mathscr H_V-4\pi R)\ge0$.

This proves $\Htot^2\ge16\pi|\Sigma|$ for connected \Gs\ surfaces. The weakness of this argument is that nothing can be said when equality holds: the right-hand side of~\eqref{eq:E-finaldeficit} only
vanishes if $\mathscr H_V=\Htot$, which gives no information on $V$ unless all inequalities in the chain are known to be equalities for the surface itself, and the surface need not satisfy \Gs. We therefore keep every term discarded in (i)--(iii).

\subsection{The deficit identity}
With $V_j$ as in \Cref{lem:E-inequality} (so $V_1$ is the mean value of $V$, $V_2$ its linear part, and $j\ge3$ corresponds to spherical harmonics of degree at least two), put
\begin{gather*}
 S_2=\int(V-u_c)\,d\eta_V,\qquad S_3=\int(R-u_c)\,d(\widetilde\mu-\eta_V),\\
 Q=\sum_{j\ge3}\Bigl(\frac{\lambda_j}2-1\Bigr)\|V_j\|^2_{L^2},\qquad S_4=\Bigl\|\sum_{j\ge3}V_j\Bigr\|^2_{L^2},
\end{gather*}
and let $S_1$ be as in \Cref{lem:area}. Then $S_2,S_3\ge0$ by~\eqref{eq:V} and~\eqref{eq:radius}, and $Q\ge2S_4\ge0$ since $\lambda_j/2-1\ge2$ for $j\ge3$.

\begin{proposition}[Deficit identity]\label{prop:deficit}
Let $\Sigma$ be connected and satisfy \Gs, with the origin at the circumcenter of $\hull\Sigma$, and let $V,\eta_V,\mathscr H_V,S_1,\dots,S_4,Q$ be as above. Then
\begin{equation}\label{eq:deficit}
 \begin{aligned}
 \Htot^2-16\pi|\Sigma|&=(\Htot-\mathscr H_V)(\Htot+\mathscr H_V-8\pi R)+8\pi(S_1+S_2+S_3)+16\pi Q\\
 &\ge(\Htot-\mathscr H_V)^2+8\pi S_1+32\pi S_4 .
 \end{aligned}
\end{equation}
No constant in~\eqref{eq:deficit} depends on $\Sigma$; in particular none depends on the linear-growth constant of $\widetilde\mu$.
\end{proposition}

\begin{proof}
\emph{Signs.} $S_1\ge0$ by \Cref{lem:area}; $S_2\ge0$ because $V\ge u_c$ and $\eta_V\ge0$; $S_3\ge0$ because $u_c\le R$ by~\eqref{eq:radius} and $\widetilde\mu-\eta_V\ge0$ by~\eqref{eq:V}; $Q\ge2S_4$ as noted; and
$\Htot\ge\mathscr H_V\ge4\pi R$ is~\eqref{eq:masschain}.

\emph{The identity.} Every step of~\eqref{eq:E-Aupper}--\eqref{eq:E-chain} becomes an identity once the discarded terms are kept. By \Cref{lem:area}, and the splitting $\widetilde\mu=\eta_V+(\widetilde\mu-\eta_V)$ with
$\int R\,d(\widetilde\mu-\eta_V)=R(\Htot-\mathscr H_V)$,
\[
 2|\Sigma|=\int u_c\,d\widetilde\mu-S_1=\int V\,d\eta_V-S_2+R(\Htot-\mathscr H_V)-S_3-S_1 .
\]
By~\eqref{eq:V} and \Cref{lem:E-inequality}, $\int V\,d\eta_V=2\mathcal E(V)$ and $\mathcal E(V)=\sum_j(1-\frac{\lambda_j}2)\|V_j\|^2_{L^2}=\|V_1\|^2_{L^2}-Q$ (the coefficient of $j=2$ vanishes). Moreover
$V_1=\frac1{4\pi}\int V\,dz=\frac{\mathscr H_V}{8\pi}$ by~\eqref{eq:V}, so $\|V_1\|^2_{L^2}=4\pi\bigl(\frac{\mathscr H_V}{8\pi}\bigr)^2=\frac{\mathscr H_V^2}{16\pi}$. Hence
\[
 2|\Sigma|=\frac{\mathscr H_V^2}{8\pi}-2Q-S_1-S_2-S_3+R(\Htot-\mathscr H_V).
\]
Multiplying by $8\pi$ and subtracting from $\Htot^2$,
\[
 \Htot^2-16\pi|\Sigma|=\Htot^2-\mathscr H_V^2-8\pi R(\Htot-\mathscr H_V)+8\pi(S_1+S_2+S_3)+16\pi Q,
\]
which is the identity in~\eqref{eq:deficit}. For the inequality, write $\Htot+\mathscr H_V-8\pi R=(\Htot-\mathscr H_V)+2(\mathscr H_V-4\pi R)\ge\Htot-\mathscr H_V\ge0$ by~\eqref{eq:masschain}, drop $S_2,S_3\ge0$,
and use $16\pi Q\ge32\pi S_4$.

\emph{Dependence on $\Sigma$.} The construction of $V$ involves $\Sigma$-dependent constants: the linear-growth constant of $\widetilde\mu$ (\Cref{lem:growth}), which is not controlled for surfaces with nearly flat points; the Lipschitz constant
$(N_\Sigma+2)\max_\Sigma|x|$ of $W$ and the number $N_\Sigma$ of \Cref{def:Gsharp}. They enter only qualitatively, through the facts used above: $V$ is continuous with $u_c\le V$, $0\le\eta_V\le\widetilde\mu$, $\mathscr H_V=2\int V$ and
$\int V\,d\eta_V=2\mathcal E(V)$ (\Cref{rem:constants}). None of their values appears in~\eqref{eq:deficit}.
\end{proof}

\subsection{Approximation}

\begin{lemma}[Approximation]\label{lem:approx}
Let $\Sigma$ be connected. There are connected surfaces $\Sigma_k=\{x+f_k(x)\nu(x):x\in\Sigma\}$ satisfying \Gs\ with $\|f_k\|_{C^3}\to0$. The outward normal $\nu_k$ of the interior domain of $\Sigma_k$
satisfies $\nu_k\circ F_k\to\nu$ in $C^2$, where $F_k(x)=x+f_k(x)\nu(x)$. Consequently $H_k\circ F_k\to H$ uniformly, $\int_{\Sigma_k}\phi(H_k)\,dA\to\int_\Sigma \phi(H)\,dA$ for every
continuous $\phi$, $|\Sigma_k|\to|\Sigma|$, and $u_c^{(k)}\to u_c$ uniformly for the support functions of the hulls with respect to a fixed origin.
\end{lemma}

\begin{proof}
\emph{Existence, embeddedness and orientation.} \Cref{prop:generic} with $\varepsilon=1/k$ gives $P_k$ with $\Sigma_k=M_{P_k}$ satisfying \Gs, and $\|f_k\|_{C^3}<1/k$. By \Cref{lem:poly-surfaces}(i), $\Sigma_k$ is a smooth closed embedded
surface, and $F_k:\Sigma\to\Sigma_k$ is a diffeomorphism (a normal graph over $\Sigma$); $\Sigma_k$ is connected as the image of $\Sigma$. By \Cref{lem:poly-surfaces}(ii), its interior domain is $\Omega_{P_k}$ and its outward normal is
$\nu_k=\overline\nabla P_k/|\overline\nabla P_k|$. (Only the tube around $\Sigma$ itself is used, so no assumption on other components arises; nested components are irrelevant here since $\Sigma$ is connected.)

\emph{The normal.} The tangent plane of $\Sigma_k$ at $F_k(x)$ is spanned by $(\mathrm{id}+f_k\,d\nu)e+df_k(e)\,\nu$, $e\in T_x\Sigma$, where $d\nu$ is the shape operator of $\Sigma$ (symmetric). For $\|f_k\|_\infty\|d\nu\|<1$ the vector
$n_k:=\nu-(\mathrm{id}+f_k\,d\nu)^{-1}\overline\nabla f_k$ is orthogonal to this plane, since $\langle(\mathrm{id}+f_kd\nu)^{-1}\overline\nabla f_k,(\mathrm{id}+f_kd\nu)e\rangle=df_k(e)$. As $\langle\overline\nabla P_k(F_k(x)),\nu(x)\rangle=\partial_s(P_k\circ\Phi)(x,f_k(x))>0$
by the proof of \Cref{lem:poly-surfaces} (the map $s\mapsto P_k\circ\Phi(x,s)$ is strictly increasing), and $\langle n_k,\nu\rangle=1>0$, we get $\nu_k\circ F_k=n_k/|n_k|$. This is a smooth function of $(x,f_k(x),\overline\nabla f_k(x))$, and equals $\nu$
when $f_k=0$. Since $\|f_k\|_{C^3}\to0$, $\nu_k\circ F_k\to\nu$ in $C^2$.

\emph{Consequences.} The mean curvature is $H_k\circ F_k=\operatorname{tr}\bigl((dF_k)^{-1}d(\nu_k\circ F_k)\bigr)$, a continuous function of the $2$-jet of $f_k$, so $H_k\circ F_k\to H$ uniformly; the area element of $F_k$ is
$J_k\,dA$ with $J_k\to1$ uniformly. Hence for continuous $\phi$, $\int_{\Sigma_k}\phi(H_k)\,dA=\int_\Sigma \phi(H_k\circ F_k)J_k\,dA\to\int_\Sigma \phi(H)\,dA$ (the $H_k\circ F_k$ lie in a fixed compact interval, on which $\phi$ is uniformly continuous), and in particular
$|\Sigma_k|\to|\Sigma|$. Finally $d_{\rm Haus}(\Sigma_k,\Sigma)\le\|f_k\|_\infty$ and $h_{\hull\Sigma_k}=h_{\Sigma_k}$, so $|u^{(k)}_c-u_c|\le\|f_k\|_\infty\to0$.
\end{proof}

\subsection{The inequality and its quantitative form}\label{subsec:inequality}

\begin{proof}[Proof of~\eqref{eq:quant} for connected $\Sigma$]
Suppose first that $\Sigma$ satisfies \Gs. By \Cref{prop:deficit}, $\Htot^2-16\pi|\Sigma|\ge(\Htot-\mathscr H_V)^2$. Testing $LW\le\mu^+$ (\Cref{thm:W}) with $\psi=1$ and using $L1=2$ and~\eqref{eq:V},
$\mathscr H_V=2\int V\le2\int W\le\mu^+(\mathbb S^2)=\int H^+$. Hence $\Htot-\mathscr H_V\ge\int|H|-\int H^+=\int H^-\ge0$, which gives~\eqref{eq:quant}. For general connected $\Sigma$, apply this to
the surfaces of \Cref{lem:approx} and pass to the limit, using $\phi=|\cdot|$ and $\phi=(\cdot)^-$.
\end{proof}

\begin{proof}[Proof of~\eqref{eq:quant} in general, and of $N=1$ in the equality case]
Let $\Sigma^1,\dots,\Sigma^N$ be the components (finitely many by compactness), $a_j=\int_{\Sigma^j}|H|$, $b_j=\int_{\Sigma^j}H^-\le a_j$, $A_j=|\Sigma^j|>0$; here $H$ on $\Sigma^j$ is computed for the outward normal of its own
interior domain, and nested components are allowed. By the connected case, $a_j^2-b_j^2\ge16\pi A_j$. Since $a_ia_j\ge b_ib_j$,
\[
 \Bigl(\sum a_j\Bigr)^2-\Bigl(\sum b_j\Bigr)^2=\sum_{i,j}(a_ia_j-b_ib_j)\ge\sum_j(a_j^2-b_j^2)\ge16\pi\sum_jA_j .
\]
Moreover $a_j\ge4\sqrt{\pi A_j}$, so $\sum a_j\ge4\sqrt\pi\sum_j\sqrt{A_j}\ge4\sqrt{\pi\sum_jA_j}$, and the last inequality is strict if $N\ge2$, since
$(\sum_j\sqrt{A_j})^2=\sum_jA_j+2\sum_{i<j}\sqrt{A_iA_j}>\sum_jA_j$. So equality in $\Htot^2\ge16\pi|\Sigma|$ forces $N=1$. No disjointness of the interior domains is used, so nested components are covered, and the orientation of each component
is that of its own interior domain.
\end{proof}

\subsection{Rigidity}\label{subsec:rigidity}

A round sphere of radius $r$ has $\Htot=8\pi r$ and $|\Sigma|=4\pi r^2$, so equality holds for spheres. Conversely let $\Htot^2=16\pi|\Sigma|$; then $\Sigma$ is connected by the last paragraph.
We prove that $\Sigma$ is a round sphere by reducing, by the quantitative form, to the case $H\ge0$, for which we give the argument in the notation of the mean-convex case.
The idea is that equality does not pass to the limit under approximation, but the terms in the deficit identity \eqref{eq:deficit} do, and they control $S_1$, $\Htot-\mathscr H_V$ and $S_4$ for each approximating surface.

\begin{proposition}[Equality for $H\ge0$]\label{prop:E-weak}
Let $\Sigma$ be a connected smooth closed embedded surface with $H\ge0$ for the outward normal, and $\Htot^2=16\pi|\Sigma|$, where now $\Htot=\int_\Sigma H\,dA$. Then $\Sigma$ is a round sphere.
\end{proposition}

\begin{proof}
Note $\Htot>0$ since $\Htot^2=16\pi|\Sigma|>0$, and $\widetilde\nu=\nu$, $|H|=H$. Let $\Sigma_k$ be as in \Cref{lem:approx}: connected, satisfying \Gs, with $\|f_k\|_{C^3}\to0$; the $H_k$ may be negative somewhere, so for $\Sigma_k$ we use
the objects of \Cref{prop:deficit}, which are defined with $|H_k|$ and $\widetilde\nu_k$. Write $\Htot_k=\int_{\Sigma_k}|H_k|$, $\mathscr D_k=\Htot_k^2-16\pi|\Sigma_k|\ge0$. By \Cref{lem:approx}, $\mathscr D_k\to\Htot^2-16\pi|\Sigma|=0$.
We fix the origin of $\mathbb R^3$ once and for all and write $h=h_{\hull\Sigma}$, $h_k=h_{\hull\Sigma_k}$ for the support functions with respect to it; $h_k\to h$ uniformly by \Cref{lem:approx}.

\emph{The slack terms along the approximation.} Let $o_k$ be the circumcenter of $\hull\Sigma_k$ (it lies in $\hull\Sigma_k$, by the proof of \Cref{lem:radius}, so $|o_k|\le\max_{\Sigma_k}|x|$ is bounded), and let $V_k,\eta_{V,k},\mathscr H_V(k),S_1(k),S_4(k)$
be the quantities of \Cref{prop:deficit} for $\Sigma_k$, computed with origin $o_k$. By~\eqref{eq:deficit},
\begin{equation}\label{eq:E-slackt}
 0\le\Htot_k-\mathscr H_V(k)\le\sqrt{\mathscr D_k},\qquad S_1(k)\le\frac{\mathscr D_k}{8\pi},\qquad S_4(k)\le\frac{\mathscr D_k}{32\pi}.
\end{equation}
The linear-growth constants of the $\Sigma_k$ are not bounded in $k$ (the limit may have flat points), but they do not occur in~\eqref{eq:deficit} (\Cref{rem:constants}).

Return to the fixed origin. The support function of $\hull\Sigma_k$ with respect to $o_k$ is $u_c^{(k)}=h_k-\langle o_k,\cdot\rangle$. Put $\widetilde V_k(z):=V_k(z)+\langle o_k,z\rangle$. Then by~\eqref{eq:V}
\begin{equation}\label{eq:E-obst}
 h_k\le\widetilde V_k\quad\text{on }\mathbb S^2,\qquad\int_{\mathbb S^2}\widetilde V_k\,dz=\int_{\mathbb S^2}V_k\,dz=\tfrac12\mathscr H_V(k),
\end{equation}
and $\widetilde V_k$ and $V_k$ have the same components $j\ne2$. The integrand of $S_1(k)$ is unchanged by translations (\Cref{lem:area}), so
$S_1(k)=\int_{\Sigma_k}|H_k|\bigl(h_k(\widetilde\nu_k)-\langle x,\widetilde\nu_k\rangle\bigr)dA_k$.

\emph{Limits.} Write $\widetilde V_k=c_k+\langle a_k,z\rangle+(V_k)_{\ge3}$ with $c_k=\frac1{4\pi}\int\widetilde V_k=\frac{\mathscr H_V(k)}{8\pi}$, $a_k=\frac3{4\pi}\int\widetilde V_k\,z\,dz\in\mathbb R^3$ (the projection to the linear functions;
$\int z_i^2\,dz=4\pi/3$) and $(V_k)_{\ge3}=\sum_{j\ge3}(V_k)_j$. By~\eqref{eq:E-slackt} and \Cref{lem:approx}, $c_k\to c:=\Htot/(8\pi)>0$ and $\|(V_k)_{\ge3}\|^2_{L^2}=S_4(k)\to0$. Since $V_k\ge u_c^{(k)}\ge0$ by~\eqref{eq:V}
and~\eqref{eq:radius}, $\int|V_k|=\mathscr H_V(k)/2\le\Htot_k/2$, and so
\[
 |a_k|\le\frac3{4\pi}\int|\widetilde V_k|\,dz\le\frac3{4\pi}\Bigl(\frac{\Htot_k}2+4\pi|o_k|\Bigr)
\]
is bounded. Choose a subsequence with $a_k\to a$. Then $\widetilde V_k\to c+\langle a,z\rangle$ in $L^2(\mathbb S^2)$. For continuous $\varphi\ge0$, \eqref{eq:E-obst} gives
\[
 \int h\varphi\,dz=\lim_k\int h_k\varphi\,dz\le\lim_k\int\widetilde V_k\varphi\,dz=\int(c+\langle a,z\rangle)\varphi\,dz,
\]
so $h\le c+\langle a,z\rangle$ a.e., hence everywhere by continuity. As $c+\langle a,z\rangle$ is the support function of $\overline B_c(a)$,
\begin{equation}\label{eq:E-ball}
 \Sigma\subset\hull\Sigma\subset\overline B_c(a),\qquad\text{i.e. }|x-a|\le c\text{ on }\Sigma.
\end{equation}

\emph{$S_1$ vanishes in the limit.} Pull $S_1(k)$ back to $\Sigma$ by $F_k$: $S_1(k)=\int_\Sigma\phi_kJ_k\,dA$, with $\phi_k=|H_k|\bigl(h_k(\widetilde\nu_k)-\langle x,\widetilde\nu_k\rangle\bigr)\circ F_k$ and $J_k\to1$ uniformly. We claim that
$\phi_k\to f:=H\bigl(h(\nu)-\langle x,\nu\rangle\bigr)$ uniformly. Let $\delta>0$. On $\{H\ge\delta\}$, $H_k\circ F_k>0$ for large $k$, so $\widetilde\nu_k\circ F_k=\nu_k\circ F_k\to\nu$ uniformly, and $\phi_k\to f$ uniformly there, since $h$ is Lipschitz and $h_k\to h$
(\Cref{lem:approx}). On $\{H<\delta\}$, $|H_k\circ F_k|<2\delta$ for large $k$, and the second factors are bounded by $2(\max_\Sigma|x|+1)$, so $|\phi_k|$ and $|f|$ are at most $4\delta(\max_\Sigma|x|+1)$. Hence $\int_\Sigma f\,dA=\lim S_1(k)=0$
by~\eqref{eq:E-slackt}. Since $H\ge0$ and $x\in\hull\Sigma$, $f$ is continuous and nonnegative (\Cref{lem:area}), so $f\equiv0$:
\begin{equation}\label{eq:E-S1zero}
 H\bigl(h(\nu)-\langle x,\nu\rangle\bigr)=0\quad\text{on }\Sigma .
\end{equation}

\emph{The equality chain on $\Sigma$.} By~\eqref{eq:minkowski-formulas}, $2|\Sigma|=\int_\Sigma H\langle x,\nu\rangle\,dA$ and $\int_\Sigma H\nu\,dA=0$. By~\eqref{eq:E-S1zero}, $H\ge0$, $h\le c+\langle a,z\rangle$ and $\Htot^2=16\pi|\Sigma|$,
\[
 2|\Sigma|=\int_\Sigma H\,h(\nu)\,dA\le\int_\Sigma H\,(c+\langle a,\nu\rangle)\,dA=c\,\Htot=\frac{\Htot^2}{8\pi}=2|\Sigma| .
\]
So $\int_\Sigma H\bigl(c+\langle a,\nu\rangle-h(\nu)\bigr)dA=0$ with a continuous nonnegative integrand, which therefore vanishes. On the open set $U=\{H>0\}$ this and~\eqref{eq:E-S1zero} give $\langle x-a,\nu\rangle=h(\nu)-\langle a,\nu\rangle=c$.
With $|x-a|\le c$ from~\eqref{eq:E-ball} and $|\nu|=1$, equality in the Cauchy--Schwarz inequality gives
\begin{equation}\label{eq:E-sphere}
 x-a=c\,\nu(x)\qquad(x\in U).
\end{equation}

\emph{$U=\Sigma$.} Differentiating~\eqref{eq:E-sphere} along $U$ gives $d\nu_x=c^{-1}\mathrm{id}_{T_x\Sigma}$, so $H=2/c$ on $U$. Since $\Htot>0$, $U\ne\emptyset$. If $x\in\overline U$, then $H(x)=2/c>0$ by continuity, so $x\in U$. Thus $U$ is open, closed
and nonempty in the connected surface $\Sigma$, and $U=\Sigma$. By~\eqref{eq:E-sphere}, $\Sigma\subset\partial B_c(a)$. A closed surface embedded in the connected surface $\partial B_c(a)$ is open in it (invariance of domain) and compact, so
$\Sigma=\partial B_c(a)$.
\end{proof}

\begin{remark}\label{rem:E-nouse}
The proof uses no property of the approximating surfaces beyond \Cref{lem:approx}, and it does not use the uniqueness or continuity of circumcenters: the circumcenters $o_k$ enter only through \Cref{prop:deficit} at fixed $k$ and are removed by the
translation $\widetilde V_k=V_k+\langle o_k,\cdot\rangle$. Nor does it use the Euler--Lagrange equation of the obstacle problem, or any information on $Z=\{H=0\}$, which may have interior: the pointwise identities~\eqref{eq:E-S1zero} and~\eqref{eq:E-sphere} on $U$ already force
$H$ to be bounded below on $U$, which closes $U$.
\end{remark}

\begin{proof}[Proof of the equality case of \Cref{thm:main}]
Let $\Htot^2=16\pi|\Sigma|$. By~\eqref{eq:quant}, $0=\Htot^2-16\pi|\Sigma|\ge(\int H^-)^2$, so $H^-\equiv0$, that is, $H\ge0$ for the outward normal, and $\Sigma$ is connected. By \Cref{prop:E-weak}, $\Sigma$ is a round sphere.
\end{proof}

\subsection{\texorpdfstring{$C^{1,1}$}{C1,1} surfaces}

\begin{proposition}[$C^{1,1}$ surfaces]\label{prop:C11}
Let $\Sigma$ be a closed embedded $C^{1,1}$ surface, with $H\in L^\infty$ defined a.e.\ for the outward normal of the interior domain of each component. Then $(\int|H|)^2\ge16\pi|\Sigma|+(\int H^-)^2$. In particular, if $\int|H|=\sqrt{16\pi|\Sigma|}$, then $H\ge0$ a.e.
\end{proposition}

\begin{proof}
It suffices to treat a connected $\Sigma$ and apply the algebra of the disconnected case. The idea is to approximate $\Sigma$ by smooth level sets of a mollified signed distance function, whose mean curvatures converge in $L^1$ on a suitable level.

\emph{The distance function.} A compact embedded $C^{1,1}$ surface has positive reach~\cite{Federer1959}, so its signed distance $d$, positive outside $\Omega$, is
$C^{1,1}$ in a tube $U=\{|d|<r_0\}$, with $|\overline\nabla d|=1$ and $\overline\nabla d=\nu$ on $\Sigma$. For every $p\in\Sigma$ at which $\nu$ is differentiable (a.e., by Rademacher's theorem) and $|t|<r_0$, the map $\Phi(p,t)=p+t\nu(p)$ is bi-Lipschitz and
differentiable at such $(p,t)$ with invertible derivative, so $\overline\nabla d=\nu\circ\pi$ (with $\pi$ the nearest-point projection) is differentiable at $\Phi(p,t)$, with $D^2d=d\nu_p(\mathrm{id}+t\,d\nu_p)^{-1}$ on $T_p\Sigma$ and $D^2d\,\nu(p)=0$;
$\Delta d(p+t\nu(p))=\sum_i\kappa_i/(1+t\kappa_i)$.

\emph{Smooth level sets.} Let $d_\varepsilon=d*\rho_\varepsilon$. Then $d_\varepsilon\to d$ in $C^1$, $|D^2d_\varepsilon|\le C$, and $D^2d_\varepsilon\to D^2d$ in every
$L^p$, $p<\infty$. For small $\varepsilon$ and $|s|<\delta$, $d_\varepsilon$ is strictly increasing along the normal segments $t\mapsto p+t\nu(p)$, so the level set $\Sigma_{\varepsilon,s}=\{d_\varepsilon=s\}$ is a smooth closed embedded surface and a normal graph $p\mapsto p+\tau(p)\nu(p)$ over
$\Sigma$ with $\|\tau\|_\infty,\|d\tau\|_\infty\to0$. As in \Cref{lem:poly-surfaces}(ii), its interior domain is the side where $d_\varepsilon<s$, so its outward normal is $n=\overline\nabla d_\varepsilon/|\overline\nabla d_\varepsilon|$, close to $\nu$; its area tends to $|\Sigma|$, uniformly in $s$.

\emph{Mean curvatures.} The mean curvature of $\Sigma_{\varepsilon,s}$ for $n$ is $G_\varepsilon=(\Delta d_\varepsilon-\overline\nabla^2d_\varepsilon(n,n))/|\overline\nabla d_\varepsilon|$; let $G$ be the representative of $\Delta d$ given by $G(p+t\nu(p))=\sum_i\kappa_i(p)/(1+t\kappa_i(p))$ for the a.e.\ $p$ at which $\nu$ is differentiable and $|t|<r_0$; since normal graphs are bi-Lipschitz images of $\Sigma$, $G$ is defined $\mathcal H^2$-a.e.\ on each of them. By the coarea formula,
$\int_{-\delta}^\delta\int_{\Sigma_{\varepsilon,s}}|G_\varepsilon-G|\,dA\,ds\le C\|G_\varepsilon-G\|_{L^1(U)}=:E_\varepsilon$, and $E_\varepsilon\to0$ because $\Delta d_\varepsilon\to\Delta d$ and $\overline\nabla^2d_\varepsilon(n,n)\to \overline\nabla^2d(\overline\nabla d,\overline\nabla d)=0$ in $L^1$ (differentiate $|\overline\nabla d|^2=1$) while $|\overline\nabla d_\varepsilon|\to1$ uniformly. Choose $\delta=\delta_\varepsilon\to0$ with $E_\varepsilon/\delta_\varepsilon\to0$;
by Chebyshev's inequality there is $s_\varepsilon$ with $\int_{\Sigma_{\varepsilon,s_\varepsilon}}|G_\varepsilon-G|\to0$. On the normal graph, $G(p+\tau\nu)=\sum\kappa_i/(1+\tau\kappa_i)=H(p)+O(\|\tau\|_\infty)$
for a.e.\ $p$, and the area elements converge; since $\phi\in\{|\cdot|,(\cdot)^-\}$ is $1$-Lipschitz, $\int_{\Sigma_{\varepsilon,s_\varepsilon}}\phi(G_\varepsilon)\to\int_\Sigma\phi(H)$. Apply~\eqref{eq:quant} to
$\Sigma_{\varepsilon,s_\varepsilon}$ and let $\varepsilon\to0$.
\end{proof}

We do not claim the rigidity statement for $C^{1,1}$ surfaces; the approximation argument above does not carry the equality case to the limit.

\section{Corollaries}\label{sec:geometry}

Throughout this section $\Sigma$ is a smooth closed embedded surface in $\mathbb R^3$ and $H=\kappa_1+\kappa_2$ is the trace of the second fundamental form, computed as in \Cref{subsec:conventions}
(each component is oriented by the outward normal of its interior domain, so that round spheres have $H>0$).

\subsection{Mean-convex surfaces}\label{subsec:meanconvex}

The mean-convex case, which is the classical form of Minkowski's inequality for non-convex surfaces, is the special case of \Cref{thm:main} in which $H^-=0$.

Chodosh, Eichmair and Koerber~\cite[Conjecture~9]{ChodoshEichmairKoerber2023} conjectured that
every closed surface $\Sigma\subset\mathbb R^3$ with $H\ge0$ with respect to the outward normal satisfies
$\mathscr M(\Sigma):=\int_\Sigma H\,dA-\sqrt{16\pi|\Sigma|}\ge0$, with equality if and only if
$\Sigma$ is a round sphere; this is the case $n=2$ of Problem~1 in Guan's survey~\cite{GuanSantalo2026}. Since $\int_\Sigma H\,dA\ge0$ for surfaces with $H\ge0$,
the inequality $\mathscr M(\Sigma)\ge0$ is equivalent to $\mathscr H^2\ge16\pi|\Sigma|$.

\begin{corollary}[Minkowski's inequality for mean-convex surfaces]\label{cor:meanconvex}
If $H\ge0$, then $\mathscr H^2\ge16\pi|\Sigma|$, with equality if and only if $\Sigma$ is a round sphere. This holds for every genus, for disconnected $\Sigma$ and for nested components;
$H$ may vanish on open sets. In particular it holds for $H>0$.
\end{corollary}

\begin{proof}
If $H\ge0$ then $|H|=H$, $H^-=0$ and $\Htot=\mathscr H$. Hence \Cref{thm:main} gives $\mathscr H^2\ge16\pi|\Sigma|$, and equality holds if and only if $\Sigma$ is a round sphere. No assumption on the
number of components, on the genus, or on the flat points of $\Sigma$ enters \Cref{thm:main}, so none enters here. The equivalence with $\mathscr M\ge0$ was shown above.
\end{proof}

Immersed surfaces that are not embedded are not covered, since the proof of \Cref{thm:main}
uses the interior domain throughout. Before this work the conjecture was known for the classes of the introduction (convex, star-shaped, outward-minimizing, and axially symmetric surfaces of genus zero).

\subsection{Asymptotically flat graphs}\label{subsec:graphs}

Several results on Penrose-type inequalities use the Minkowski inequality for the Euclidean
shadow of a horizon, and are therefore limited by the hypotheses under which the
inequality was known: convexity, star-shapedness or outward minimization.
We state the consequence of \Cref{cor:meanconvex} for the graphical Penrose inequality of Lam and Huang--Wu; the proof is that of the original papers, with \Cref{cor:meanconvex} in place of the Minkowski inequality for convex, star-shaped or outward-minimizing surfaces.

Let $\Omega\subset\mathbb R^3$ be a bounded open set with smooth boundary such that $\mathbb R^3\setminus\overline\Omega$ is connected, and let
$f$ be a function on $\mathbb R^3\setminus\Omega$, $C^2$ up to $\partial\Omega$, asymptotically flat in the sense of
Lam~\cite{Lam2010} and Huang--Wu~\cite{HuangWu2015}, with ADM mass $m$ of its graph. Assume that the scalar curvature
$R$ of the graph is nonnegative, and that each connected component $\Sigma^k$ of $\partial\Omega$ is a
level set of $f$ with $|Df|\to\infty$ at $\Sigma^k$. Let $H_{\Sigma^k}$ be the mean curvature of
$\Sigma^k\subset\mathbb R^3$ (the sum of the principal curvatures) for the unit normal that points out of $\Omega$, into the region where the graph lives, so that round spheres have $H_{\Sigma^k}>0$, as in~\cite{Lam2010}.
Since $\mathbb R^3\setminus\overline\Omega$ is connected, it lies on the unbounded side of $\Sigma^k$, so this normal is the outward normal of the interior domain of $\Sigma^k$, and $H_{\Sigma^k}$ is the mean curvature of \Cref{subsec:conventions}.

The following mass formula is due to Lam~\cite[Theorem~6]{Lam2010}, who proves it in all dimensions. We include a derivation for $n=3$ in order to fix the sign convention of $H_{\Sigma^k}$.

\begin{lemma}[Mass formula]\label{lem:F-mass}
In the setting above,
\[
 16\pi\,m=\int_{\mathbb R^3\setminus\Omega}R\,dx+\sum_k\int_{\Sigma^k}H_{\Sigma^k}\,dA ,
\]
with $R$ evaluated at the point of the graph over $x$.
\end{lemma}

\begin{proof}
Write $w=\sqrt{1+|Df|^2}$. The graph $\{(x,f(x))\}\subset\mathbb R^4$ has the induced metric $g_{ij}=\delta_{ij}+f_if_j$, $g^{ij}=\delta_{ij}-f_if_j/w^2$, and second fundamental form $A_{ij}=f_{ij}/w$.
By the Gauss equation $R=(\operatorname{tr}_gA)^2-|A|_g^2$, which expands to
\[
 R=\frac1{w^2}\Bigl[(\Delta f)^2-|D^2f|^2\Bigr]-\frac{2}{w^4}\Bigl[\Delta f\,D^2f(Df,Df)-|D^2f\,Df|^2\Bigr].
\]
On the other hand, for the vector field $V=w^{-2}\bigl(Df\,\Delta f-D^2f\,Df\bigr)$ we have $\partial_i(f_i\Delta f-f_{ij}f_j)=(\Delta f)^2-|D^2f|^2$, since the third derivatives cancel, and
$\partial_i(w^{-2})=-2w^{-4}f_kf_{ki}$; therefore $\operatorname{div}V$ equals the right-hand side above, that is,
\[
 R=\operatorname{div}V .
\]
Integrate over the region $D_r$ bounded by a large sphere $S_r$ and by the $\Sigma^k$. At infinity $w\to1$ and $V\to Df\,\Delta f-D^2f\,Df$, and the ADM mass of the metric $\delta+df\otimes df$ is
\[
 m=\frac1{16\pi}\lim_{r\to\infty}\int_{S_r}(\partial_jg_{ij}-\partial_ig_{jj})\,\nu^i=\frac1{16\pi}\lim_{r\to\infty}\int_{S_r}\bigl(f_i\Delta f-f_{ij}f_j\bigr)\nu^i=\frac1{16\pi}\lim_{r\to\infty}\int_{S_r}V\cdot\nu ,
\]
using $\partial_jg_{ij}-\partial_ig_{jj}=f_i\Delta f+f_{ij}f_j-2f_jf_{ij}$ (the decay of $f$ in~\cite{Lam2010,HuangWu2015} makes the factor $w^{-2}-1$ negligible). At $\Sigma^k$, write $Df=|Df|\,n$ with $n$ the unit normal of the level sets; then
$\Delta f=f_{nn}+|Df|\operatorname{div}n$ and $V\cdot n=|Df|^2w^{-2}\operatorname{div}n\to\operatorname{div}n$ as $|Df|\to\infty$. If $\nu_\Omega$ denotes the unit normal of $\Sigma^k$ pointing out of $\Omega$, then $n=\pm\nu_\Omega$ and $\operatorname{div}n=\pm\operatorname{div}\nu_\Omega$, so that $V\cdot\nu_\Omega\to\operatorname{div}\nu_\Omega=H_{\Sigma^k}$ whichever sign $n$ has. Since $\nu_\Omega$ points into $D_r$, the divergence theorem gives
$\int_{D_r}R=\int_{S_r}V\cdot\nu-\sum_k\int_{\Sigma^k}V\cdot\nu_\Omega$, and letting $r\to\infty$ (the limit at $\Sigma^k$ being taken through the smooth level sets $\{f=c\}$, $c$ tending to the value of $f$ on $\Sigma^k$, as in~\cite{Lam2010}) yields the formula.
\end{proof}

\begin{theorem}\label{thm:graph}
In this setting, assume $H_{\Sigma^k}\ge0$ for all $k$. Then
\begin{equation}\label{eq:graph-penrose}
 m\ \ge\ \frac1{16\pi}\sum_k\int_{\Sigma^k}H_{\Sigma^k}\,dA\ \ge\ \sum_k\sqrt{\frac{|\Sigma^k|}{16\pi}}\ \ge\ \sqrt{\frac{|\partial\Omega|}{16\pi}} .
\end{equation}
If $m=\sqrt{|\partial\Omega|/16\pi}$, then $R\equiv0$ and $\partial\Omega$ is a single round sphere.
\end{theorem}

\begin{proof}
By \Cref{lem:F-mass}, $m=\frac1{16\pi}\bigl(\int_{\mathbb R^3\setminus\Omega}R\,dx+\sum_k\int_{\Sigma^k}H_{\Sigma^k}\,dA\bigr)$; this gives the first inequality since $R\ge0$. Each $\Sigma^k$ is a
closed connected embedded surface with $H_{\Sigma^k}\ge0$ with respect to the outward normal of
its interior domain, so \Cref{cor:meanconvex} gives $\int_{\Sigma^k}H_{\Sigma^k}\,dA\ge4\sqrt\pi|\Sigma^k|^{1/2}$, which is the second
inequality. The third is the concavity of $t\mapsto\sqrt t$: $\sum_k\sqrt{a_k}\ge\sqrt{\sum_ka_k}$, with equality only if at most one
$a_k$ is nonzero. For the equality case, equality in the first inequality gives $\int R=0$, hence $R\equiv0$ since $R\ge0$ is continuous; equality in the last gives
a single component; equality in the second and \Cref{cor:meanconvex} show that this component is a round sphere.
\end{proof}

\Cref{thm:graph} is the inequality of Lam~\cite[Corollary~7]{Lam2010}, Freire--Schwartz~\cite[Remark~12]{FreireSchwartz2014} and Huang--Wu~\cite[Theorem~1 and Corollary~5.3]{HuangWu2015}
without the assumption that each component of $\Omega$ is convex, respectively that the boundary components are mean-convex and outer-minimizing, respectively that each component is
star-shaped or $\partial\Omega$ is outward-minimizing. In these proofs the assumption is used only to apply the
Minkowski inequality to each $\Sigma^k$ (\cite[Lemma~12]{Lam2010}, \cite[Theorem~2(b)]{FreireSchwartz2014}, \cite[Proposition~5.1]{HuangWu2015}), and \Cref{cor:meanconvex} replaces it. The conclusion also holds
for horizons of any genus and with several components.

\begin{remark}
Other papers use the Euclidean inequality for each component of a horizon through the star-shaped case of Guan and the first author~\cite{GuanLi2009}.
Jauregui~\cite[Theorem~3]{Jauregui} assumes that every component of $\Omega$ is mean-convex and star-shaped, and Mirandola and Vit\'orio~\cite[Theorem~1.7]{MirandolaVitorio2015}
assume that every component of $\Omega$ is star-shaped (the latter in a setting of graphs of higher codimension). In dimension three, \Cref{cor:meanconvex} supplies this
step for mean-convex horizons without star-shapedness.
\end{remark}

\end{document}